\documentclass[12pt]{amsart}
\usepackage[all]{xy}
\usepackage{amssymb}
\usepackage{amsmath}
\usepackage{mathrsfs}
\usepackage{amsfonts}
\usepackage{amsmath,amsfonts,amssymb}
\renewcommand{\det}{\operatorname{det}}
\usepackage{cases}
\usepackage{indentfirst}
\usepackage{ifthen}
\usepackage{amsthm}
\usepackage{graphicx}
\usepackage{epstopdf}
\usepackage{changepage}
\usepackage{geometry}
\usepackage{bbm}
\usepackage{color}
\usepackage{mathdots}
\usepackage{stmaryrd}
\usepackage{hyperref}
\usepackage{tikz-cd} 
\usepackage[framemethod=tikz]{mdframed}
\usepackage{lipsum}
\usepackage{multirow}
\usepackage{multicol}
\usepackage{bm}
\numberwithin{equation}{subsection}
\numberwithin{table}{section}

\newcommand{\RR}{\mathbb R}
\newcommand{\CC}{\mathbb C}

\newcommand{\ZZ}{\mathbb Z}

\newcommand{\bP}{\mathbf P}
\newcommand{\bT}{\mathbf T}
\newcommand{\bB}{\mathbf B}
\newcommand{\bH}{\mathbf H}
\newcommand{\bG}{\mathbf G}
\newcommand{\bL}{\mathbf L}
\newcommand{\bM}{\mathbf M}
\newcommand{\bN}{\mathbf N}
\newcommand{\bQ}{\mathbf Q}
\newcommand{\bS}{\mathbf S}
\newcommand{\bU}{\mathbf U}
\newcommand{\bX}{\mathbf X}
\newcommand{\bZ}{\mathbf Z}

\newcommand{\cF}{\mathcal F}
\newcommand{\cG}{\mathcal G}

\newcommand{\cO}{\mathcal O}

\newcommand{\fg}{\mathfrak g}
\newcommand{\fh}{\mathfrak h}
\newcommand{\fl}{\mathfrak l}
\newcommand{\fm}{\mathfrak m}
\newcommand{\fn}{\mathfrak n}

\newcommand{\ft}{\mathfrak t}

\newcommand{\fp}{\mathfrak p}

\newcommand{\SL}{\mathrm{SL}}

\newcommand{\PGL}{\mathrm{PGL}}
\newcommand{\GL}{\mathrm{GL}}
\newcommand{\PGSO}{\mathrm{PGSO}}

\newcommand{\SO}{\mathrm{SO}}
\newcommand{\Sp}{\mathrm{Sp}}
\newcommand{\Spin}{\mathrm{Spin}}

\newcommand{\rG}{\mathrm{G}}
\newcommand{\rF}{\mathrm{F}}
\newcommand{\rE}{\mathrm{E}}
\newcommand{\rD}{\mathrm{D}}

\newcommand{\GG}{\mathbb G}

\newcommand{\liesl}{\mathfrak {sl}}

\newcommand{\lieso}{\mathfrak {so}}

\newcommand{\Aut}{\operatorname{Aut}}

\newcommand{\Tr}{\operatorname{Tr}}
\newcommand{\diag}{\mathrm{diag}}

\newcommand{\Hom}{\operatorname{Hom}}
\newcommand{\Stab}{\operatorname{Stab}}

\newcommand{\Frob}{\operatorname{Frob}}
\newcommand{\End}{\operatorname{End}}
\newcommand{\der}{\mathrm{der}}
\newcommand{\Ad}{\operatorname{Ad}}
\newcommand{\ad}{\operatorname{ad}}

\newcommand{\Irr}{\mathrm{Irr}}

\DeclareRobustCommand{\revtag}{{\ifmmode\text{\color{red}\normalfont\sffamily\bfseries 【修改】}\else{\color{red}\normalfont\sffamily\bfseries 【修改】}\fi}}
\DeclareRobustCommand{\revnew}[1]{{\color{red}\revtag{}\ifmmode\,\else\ignorespaces\fi#1}}

\newtheorem{theorem}{Theorem}[section]

\newtheorem{proposition}[theorem]{Proposition}
\newtheorem{lemma}[theorem]{Lemma}
\newtheorem{corollary}[theorem]{Corollary}

\newtheorem{example}[theorem]{Example}

\newtheorem*{remark}{Remark}
\theoremstyle{remark}

\usepackage[english]{babel}

\begin{document}

\title{The dual pair $\SL_2^3/\mu_2^\Delta\times \Spin_8$ (1): principal series}
\author{Yiyang Wang}
\address{Department of Mathematics, Kyoto University, Kitashirakawa Oiwake-cho, Sakyo-ku, Kyoto 606-8502, Japan}
\email{wang.yiyang.67u@st.kyoto-u.ac.jp}

\begin{abstract}
\mathversion{normal}
We study the exceptional dual pair
$(\bH , \bG)=(\SL_2^3/\mu_2^\Delta,\Spin_8)$ in the split adjoint $\rE_7$ over a $p$-adic field $F$.
For a Zariski open dense subset of inducing characters, the big theta of a full principal series of $H$ is expressed as a degenerate principal series of $G$. We determine the big theta of each unitary principal series constituent explicitly, in terms of Langlands classification and $\rG_2(F)$-distinction. A byproduct in this study is an example of $\pi \in \Irr(G)$ with 
\[ \dim \Hom_{\rG_2(F)}(\pi,\mathbf{1})=2.\]
\end{abstract}

\maketitle

\addtocontents{toc}{\setcounter{tocdepth}{1}} 
\tableofcontents

\section{Introduction}
\label{sec:introduction}
\subsection{Motivation}
\label{subsec:intro-motivation}

Let $F$ be a non-archimedean local field of characteristic $0$, and let $\bG=\Spin_8$ be the split simply connected
group of type $\rD_4$ over $F$. Fix a pinning of $\bG$ and let $\vartheta$
be a pinned triality (outer) automorphism of order $3$. Its fixed-point subgroup
$\bG^{\vartheta}$ is then isomorphic to the split group $\rG_2$, and
\[
 \bX=\bG^{\vartheta}\backslash\bG=\rG_2\backslash\Spin_8
\]
is a spherical $\bG$-variety. We label the simple roots of the fixed pinning by the diagram
\[\begin{tikzpicture}[scale=1]

    \coordinate (Center) at (0,0);       
    \coordinate (Left)   at (180:1.5);   
    \coordinate (TopR)   at (60:1.5);    
    \coordinate (BotR)   at (-60:1.5);   

    \draw[thick] (Center) -- (Left);
    \draw[thick] (Center) -- (TopR);
    \draw[thick] (Center) -- (BotR);

    \filldraw[black] (Center) circle (2pt) node[yshift=-10pt,xshift = -5pt] {$\alpha_0$};
    \filldraw[black] (Left)   circle (2pt) node[left=5pt]     {$\alpha_1$};
    \filldraw[black] (TopR)   circle (2pt) node[right=5pt]    {$\alpha_3$};
    \filldraw[black] (BotR)   circle (2pt) node[right=5pt]    {$\alpha_2$};
\end{tikzpicture}\]

The dual side of the spherical variety in the sense of Sakellaridis--Venkatesh \cite{sakellaridis-venkatesh} can be specified as follows. First we denote by
 $$\beta_0=2\alpha_0+\alpha_1+\alpha_2+\alpha_3,$$ 
the highest root of
$\bG$, and we identify coroots of $\bG$ with roots of the dual group $\widehat G=\PGSO_8$. The dual group of the $\bG$-spherical variety $\bX$ is
\[
 \widehat G_X=\widehat H=(\SL_2^{(1)}\times \SL_2^{(2)}\times \SL_2^{(3)})/\mu_2^2,\qquad
 \mu_2^2 :=\{(\varepsilon_1I_2,\varepsilon_2I_2,\varepsilon_3I_2)\mid 
       \varepsilon_i\in\{\pm1\},\ \varepsilon_1\varepsilon_2\varepsilon_3=1\},
\]
where the notation $\SL_2^{(i)}$ simply indicates ``the $i$-th factor". The distinguished morphism 
\[
 \iota=\iota_{\bX}:\widehat G_X\times\SL_2^A\longrightarrow\widehat G = \mathrm{PGSO}_8
\]
for $\bX$ is given by sending the Arthur $\SL_2$ to the root $\SL_2$ of $\beta_0^\vee$, and sending $\SL_2^{(i)}$ to the root $\SL_2$ for $\alpha_i^\vee$ (see \S\ref{subsec:spherical-supplements} for the details).

Let $\phi:L_F\longrightarrow \widehat{G}_X$ be a tempered L-parameter. Then we get an Arthur parameter
\[ \iota_*(\phi):L_F\times \SL_2^A\longrightarrow \widehat{G}\]
defined by
\[
(w,h)\longmapsto \iota(\phi(w),h),\qquad w\in L_F,~h\in \SL_2^A.\]
The Sakellaridis--Venkatesh framework suggests that we should study the $\rG_2$-periods of global A-packets (for suitable global forms of $\Spin_8$) with such local A-parameters, and relate them to L-values. It turns out that such (local and global) A-packets can be constructed via the theta lift for an exceptional dual pair $\SL_2^3/\mu_2^{\Delta} \times \Spin_8$ in adjoint $\rE_7$, which is the theme of this paper.

Let $\bG_{J_B}=\rE_7^{\ad}$ be the split adjoint group of type $\rE_7$,
and put $\bH=\SL_2^3/\mu_2^{\Delta}$. There is an exceptional dual pair 
$$\bH\times\bG \longrightarrow \bG_{J_B}, $$ see \S\ref{subsec:dual-pairs} for its construction. We write $H=\bH(F)$, $G=\bG(F)$, and let $\Pi$ be the minimal
representation of $G_{J_B} =\bG_{J_B}(F)$. For an irreducible smooth representation
$\bm{\sigma} \in \Irr(H)$, we denote by
$\Theta(\bm{\sigma})=(\Pi\otimes\bm{\sigma}^\vee)_H$ its big theta lift, and $\theta(\bm{\sigma})$ the small theta lift, i.e. the maximal semisimple quotient of $\Theta(\bm{\sigma})$.

This theta correspondence is expected to realize the relative functoriality for $(\Spin_8,\rG_2)$, but it has been left untouched for some time. Let us briefly summarize the previous work.

\begin{itemize}
      \item In \cite{weissman-d4}, M. Weissman worked in the setting of the dual pair $\SL_2^3\times \Spin_8$ in the simply connected $\rE_7$. 
He studied small theta of irreducible tempered unramified representations of $\SL_2^3$, under the assumption that the inducing character is regular (so that the L-packet is a singleton).
      \item In \cite{gan-gomez}, Gan and Gomez used theta lift to provide an abstract Plancherel decomposition of $L^2(\rG_2(F)\backslash G)$, which dealt with the local $L^2$-problem of Sakellaridis-Venkatesh.
      \item In \cite{gan-savin-triality}, Gan and Savin laid a solid foundation for systematic study of the tower of (quasi-split) $\Spin_8$-dual pairs, and computed the big theta of the trivial representation of $\SL_2^3/\mu_2^{\Delta}$ (in their Appendix A, Theorem~17.6). 
\end{itemize}
We must mention that in \cite{weissman-d4}  Weissman identifies the small theta as tempered, which is not true (we correct some fundamental errors of that paper in \S\ref{subsec:spherical-supplements}). 

The purpose of this paper is 
twofold.
\begin{enumerate}
      \item We study the big theta $\Theta(\bm{\sigma})$ when $\bm{\sigma}\in \Irr(H)$ is a constituent of a principal series of $H$, and determine them explicitly when the principal series is unitary.
      \item We give a counterexample to multiplicity one for split spherical pair $(\bG,\rG_2)=(\Spin_8,\rG_2)$, which motivates further study for the multiplicity of this spherical variety. 
\end{enumerate}
 We next briefly explain the results and the main ideas.

\subsection{Main results on big theta}
\label{subsec:intro-main-results}
Fix a Borel $\bB_H = \bT_H \bU_H$ of $\bH = \SL_2^3/\mu_2^{\Delta}$ with its opposite $\overline{\bB_H} = \bT_H \overline{\bU_H}$. In order to state the results, let $\bP_E = \bM_E \bN_E$ (resp. $\bQ_E = \bL_E \bU_E$) be the standard parabolic of $\bG = \Spin_8$ corresponding to the subset $\{\alpha_1,\alpha_2,\alpha_3\}$ (resp. $\{\alpha_0\}$) of simple roots. We must suitably normalize the following isomorphisms:
\begin{equation}\label{ME isomorphism}
\bM_E\simeq (\GL_2^3)^{\det} := \{(g_1, g_2, g_3)\in \GL_2^3\mid \det(g_1)=\det(g_2)=\det(g_3)\},
\end{equation}
\begin{equation}\label{LE isomorphism}
\bL_E\simeq (\GL_2\times \GG_m^3)^{\det} := \{(g,a_1, a_2, a_3)\in \GL_2\times \GG_m^3\mid \det(g)=a_1a_2a_3\},
\end{equation}
and 
\begin{equation}
      \label{H ME TH isomorphism}
      \bH \simeq \bM_E / \GG_m^\Delta,\qquad \bL_E\twoheadrightarrow \GG_m^3\simeq \bT_H,
\end{equation}
where $\bL_E\twoheadrightarrow \GG_m^3$ is the natural projection. We want to emphasize that the two isomorphisms in \eqref{H ME TH isomorphism} are particularly subtle (see \S\ref{subsec:coordinates} for the details), but play a key role in the computation.

Now let $\bm{\chi}^{\flat}: T_H = \bT_H(F)\longrightarrow \CC^\times$ be a character of $T_H$, and write $I(\bm{\chi}^{\flat}) = I_{\overline{B_H}}^H(\bm{\chi}^{\flat})$. We then have a pullback character
\[ \bm{\chi}^{\natural}:L_E\twoheadrightarrow (F^\times)^3\simeq T_H\overset{\bm{\chi}^{\flat}}{\longrightarrow}\CC^\times\]
of $L_E$. We first clarify the following in Theorem~\ref{thm:full-principal-series-theta}. 

\begin{theorem}\label{thm:intro-full-principal-series}
      For $\bm{\chi}^{\flat}$ in a Zariski-open dense subset (among all characters of $T_H$), including all unitary characters, we have
      \[ \Theta(I(\bm{\chi}^{\flat}))\simeq I_{Q_E}^{G_E}(\bm{\chi}^{\natural}).\]
\end{theorem}
\begin{remark}
The strategy for the computation is parallel to the case of the dual pair $\PGL_2\times \rF_4$ due to Karasiewicz-Savin \cite{karasiewicz-savin}. When $\bm{\chi}^{\flat}$ is unramified unitary, this has essentially been explained by Weissman in \S 4.2 - 4.4 of \cite{weissman-d4}, but there are some fundamental errors due to misunderstanding of \eqref{H ME TH isomorphism} (see \S\ref{subsec:spherical-supplements}). For ``degenerate" $\bm{\chi}^{\flat}$, the boundary terms and connecting maps for $\Theta(I(\bm{\chi}^{\flat}))$ in \S\ref{sec:full-principal-series} can also be computed with homological algebra.
\end{remark}

When $\bm{\chi}^{\flat}$ is unitary, the constituents $\bm{\sigma}_{\kappa}$ of the unitary principal series $I(\bm{\chi}^{\flat})$ form an L-packet $\{\bm{\sigma}_{\kappa}\}_{\kappa}$. We have classified these L-packets in a previous work \cite{wang}, and the order of them can only be 1, 2, or 4. We next want to determine each $\Theta(\bm{\sigma}_\kappa)$ explicitly, in terms of their Langlands classification. 

For an irreducible tempered representation $\bm{\sigma}$ of $M_E\simeq (\GL_2^3)^{\det}(F)$ (via \eqref{ME isomorphism}) and $s>0$, we denote the Langlands quotient of the standard module 
\[ I_{P_E}(\bm{\sigma},s):= I_{P_E}^G(\bm{\sigma}\otimes |\det|^s)\]
by $J_{P_E}(\bm{\sigma},s)$. Let us introduce the following notations: if our unitary principal series L-packet $\{\bm{\sigma}_{\kappa}\}_{\kappa}$ is of order 2, then we use the following two types of labels. 
\begin{itemize}
      \item We denote by $\bm{\sigma}_{\mathbf{1}}$ the $\mathfrak{w}_M$-generic member, and the other one by $\bm{\sigma}_{-\mathbf{1}}$. Here the Whittaker datum $\mathfrak{w}_M = (\overline{U_H},\psi_{\overline{U}})$ of $\bM_E$ is the ``standard" one (see \S\ref{sec:representations-me}).
      \item We denote by $\bm{\sigma}_{\square}$ the $\GL_2^{\Delta}(F)$-distinguished member, and the other one by $\bm{\sigma}_{-\square}$. Here $\GL_2^{\Delta}$ is the diagonal subgroup of $(\GL_2^3)^{\det}$ (also see \S\ref{sec:representations-me}).
\end{itemize}
The relation between these two labels is somewhat surprising, and has been determined in our previous work \cite{wang}. With these notations, we can state the following result.

\begin{theorem}\label{thm:intro-theta}
      Let $\{\bm{\sigma}_{\kappa}\}_{\kappa}$ be a unitary principal series L-packet of $H$. 
      \begin{enumerate}
            \item If the order of the packet $\{\bm{\sigma}_{\kappa}\}_{\kappa}$ is not 2, then 
            \[ \Theta(\bm{\sigma}_{\kappa})\simeq J_{P_E}(\bm{\sigma}_{\kappa},1/2).\]
            \item\label{item:intro-theta-order-two} If the packet $\{\bm{\sigma}_{\kappa}\}_{\kappa}$ is of order 2, then 
            \[ \Theta(\bm{\sigma}_{\mathbf{1}})\simeq J_{P_E}(\bm{\sigma}_{\square},1/2),\qquad \Theta(\bm{\sigma}_{-\mathbf{1}})\simeq J_{P_E}(\bm{\sigma}_{-\square},1/2).\]
      \end{enumerate}
      In particular, $\Theta(\bm{\sigma}_{\kappa})=\theta(\bm{\sigma}_{\kappa})$ is irreducible (and unitarizable by Theorem~\ref{thm:intro-full-principal-series}).
\end{theorem}
\begin{remark}
If the L-parameter $\phi$ of $\{\bm{\sigma}_{\kappa}\}_{\kappa}$ is unramified, then one can check that the above result matches the prediction of Sakellaridis--Venkatesh (Proposition~\ref{prop:spherical-theta-satake}).
\end{remark}

Starting from Theorem~\ref{thm:intro-full-principal-series}, it is not very difficult to compute (using R-groups)
\[ \bigoplus_{\kappa} \Theta(\bm{\sigma}_{\kappa}) = \Theta(I(\bm{\chi}^{\flat}))\simeq I_{Q_E}^{G_E}(\bm{\chi}^{\natural})\simeq \bigoplus_{\kappa} J_{P_E}(\bm{\sigma}_{\kappa},1/2),\]
and deduce $\Theta(\bm{\sigma}_{\kappa})\neq 0$ for each $\kappa$ with the help of Lemma 5.3 of Baki\`c--Gan--Savin \cite{bakic-gan-savin-similitude}. The interesting point is how to match the labels $\kappa$. If the order of $\{\bm{\sigma}_{\kappa}\}_{\kappa}$ is 4, then it turns out that we can use  triality to deduce $\Theta(\bm{\sigma}_{\kappa})\simeq J_{P_E}(\bm{\sigma}_{\kappa},1/2)$. To complete the order 2 case, we establish the following results on $\rG_2(F)$-distinction (see \S\ref{subsec:period-comparison} and \S\ref{sec:g2-distinction}).

\begin{theorem}
      Notations as above.
      \begin{enumerate}
            \item For $\pi \in \Irr(G)$, we have an isomorphism 
      \begin{equation}\label{introduction: period comparison} \Hom_{\rG_2(F)}(\pi^\vee,\mathbf{1})\simeq \Hom_{\overline{U_H}}(\Theta(\pi),\psi_{\overline{U}}).\end{equation}
         \item For the above $\bm{\sigma}_{\kappa}$, we have an isomorphism
      \begin{equation}\label{mackey result} \Hom_{\rG_2(F)}(I_{P_E}(\bm{\sigma}_\kappa,1/2),\mathbf{1})\simeq \Hom_{\GL_2^{\Delta}(F)}(\bm{\sigma}_{\kappa},\mathbf{1}).\end{equation}
      \end{enumerate}
\end{theorem}
These will enable us to deduce that $\Theta(\bm{\sigma}_{\mathbf{1}})$ is $\rG_2$-distinguished, and then complete case~(\ref{item:intro-theta-order-two}) of Theorem~\ref{thm:intro-theta}. The backgrounds of these results are explained below.

\subsection{A counterexample to multiplicity one}
\label{subsec:intro-counterexample}
The isomorphism \eqref{introduction: period comparison} is a comparison between the $\rG_2$-period on $G$ and Whittaker period on $H$ via theta lift (see the beautiful survey \cite[\S 13.6]{gan-ihes} of Gan). For the dual pair $\PGL_2\times \rF_4$ in $\rE_7$, Karasiewicz-Savin \cite[\S 8]{karasiewicz-savin} established 
\[ \Hom_{\Spin_9(F)}(\pi^\vee,\mathbf{1})\simeq \Hom_{U}(\Theta(\pi),\psi_{U}),\qquad \pi \in \Irr(\rF_4(F)),\]
where $(U,\psi_U)$ is the Whittaker datum for $\PGL_2(F)$. They proved further that for $\pi \in \Irr(\rF_4(F))$ the big theta $\Theta(\pi)$ is either 0 or irreducible, and then gave the multiplicity one for the rank 1 symmetric space $(\rF_4,\Spin_9)$. It is natural to test the similar idea for $(\Spin_8,\rG_2)$ based on \eqref{introduction: period comparison}. But somewhat surprising, the multiplicity one for $(\Spin_8,\rG_2)$ fails, and we have the following counterexample.

Let $\bP=\bM\bN$ be the standard parabolic of $\bG$ corresponding to $\{\alpha_0,\alpha_1\}$; we suitably normalize the isomorphism $\bM\simeq\GL_3\times\GL_1$ (see \S\ref{subsec:example-construction}). Let $\chi:F^\times\longrightarrow\CC^1$ be a unitary character, and define 
\[
 \lambda_\chi: M \longrightarrow \CC^1,\qquad \lambda_\chi(m,z)=\chi(\det m),\qquad m \in \GL_3(F),~z\in F^\times.
\]
We set $\pi_\chi=I_P^G(\lambda_\chi)$, then we have the following (Proposition~\ref{prop:ce-irreducible} and Theorem~\ref{thm:ce-period-two}).

\begin{theorem}\label{thm:intro-counterexample}
If $\chi^2\ne\mathbf1$, then $\pi_\chi$ is irreducible and
\[
 \dim\Hom_{\rG_2(F)}(\pi_\chi,\mathbf1)=2.
\]
\end{theorem}

The discovery of this example and its proof are very closely related to \eqref{mackey result}. For $s>0$, we study $\Hom_{\rG_2(F)}(I_{P_E}(\bm{\sigma}_{\kappa},s),\mathbf{1})$ via the Mackey theory (\S\ref{sec:g2-distinction}), and we find that $s=1$ is a very special point. In fact $\pi_\chi\simeq J_{P_E}(\bm{\sigma}_{\chi},1)$ for some irreducible unitary principal series $\bm{\sigma}_{\chi}\in \Irr(M_E)$, and our strategy is to prove 
\[
 \dim\Hom_{\rG_2(F)}(I_{P_E}(\bm{\sigma}_{\chi},1),\mathbf1)=\dim\Hom_{\rG_2(F)}(J_{P_E}(\bm{\sigma}_{\chi},1),\mathbf1)=2
\]
by Mackey filtration and explicit computation of the kernel of the Langlands quotient map. One advantage of the construction $\pi_\chi = I_P^G(\lambda_\chi)$ is that it also extends to the finite field setting (see the final remarks of \S\ref{sec:counterexample}).

\subsection{Outline of the paper and general notations}
\label{subsec:general-notations}
We now give a brief outline of this paper.
\begin{itemize}
      \item \S\ref{sec:exceptional-structures} recollects various exceptional groups. We also recall some basic facts for convenience.
      \item \S\ref{sec:dual-pairs} introduces the dual pairs and parabolics. The normalization of the isomorphisms \eqref{ME isomorphism} \eqref{LE isomorphism} \eqref{H ME TH isomorphism} and the triality model are emphasized.
      \item \S\ref{sec:representations-me} reviews the representation theory of $M_E$ given in \cite{wang}.
      \item \S\ref{sec:jacquet-modules} deals with Jacquet modules and proves the period comparison \eqref{introduction: period comparison}. We then compute the big theta of a full principal series in \S\ref{sec:full-principal-series}.
      \item \S\ref{sec:g2-distinction} establishes the distinction result \eqref{mackey result}, and then \S\ref{sec:main-theta-results} proves Theorem~\ref{thm:intro-theta}. 
      \item \S\ref{sec:counterexample} constructs the example and proves Theorem~\ref{thm:intro-counterexample}.
\end{itemize}
The following general notations are used throughout the paper.
\begin{itemize}
      \item Except for \S\ref{sec:exceptional-structures} (where $F$ is a general field of characteristic 0), $F$ will always be a $p$-adic field, with ring of integers $\cO_F$ and the order $q$ of its residue field. We write $\nu=|\cdot|_F$ for its normalized absolute value and fix a nontrivial additive character $\psi:F\longrightarrow\CC^1$. (But notations like $\nu_i,\nu_1$ are still used for a general character of $F^\times$, see \S\ref{sec:representations-me}.)
      \item We denote by $W_F$ (resp. $L_F = W_F\times \SL_2(\CC)$) the Weil group (resp. the local Langlands group) of $F$. We fix a geometric Frobenius element $\Frob \in W_F$ and a local class field theory isomorphism $W_F^{\mathrm{ab}}\simeq F^\times$, such that $|\Frob|_F = q^{-1}$. 
      \item We denote algebraic groups by boldfaced letters, and their groups of $F$-points by the usual letters, such as $\bG$, $G=\bG(F)$. For a $p$-adic group $G$, we denote by $\delta_G$ its modulus character. For a connected reductive group $\bG$ over $F$, denote by $\widehat{G}$ its complex dual group.
      \item Representations of $p$-adic groups are all smooth complex representations. We denote by $\Irr(G)$ the set of irreducible smooth representations of a group $G$, writing $(-)^*$ (resp. $(-)^\vee$) for the algebraic dual (resp. smooth dual). 
      \item Let $H$ be a closed subgroup of a $p$-adic group $G$. We denote by $I_H^G(-)$ (resp. $\mathrm{ind}_H^G(-)$) the normalized (resp. unnormalized) compact induction functor. We also denote by $\pi \longmapsto \pi_H$ the $H$-coinvariant functor. If $P$ is a parabolic subgroup of a reductive group $G$ with its Levi decomposition $P=MN$, then the normalized Jacquet functor is denoted by 
       $r_P(\pi) = \delta_P^{-1/2}\otimes \pi_N$.
\end{itemize}

\subsection*{Acknowledgements}
This project started from a talk with Prof. W. T. Gan on the Relative Langlands conference in 2026.01. The author must thank his suggestions and encouragement. The counterexample in \S\ref{sec:counterexample} was motivated by some stimulating discussion with Colin Jia Sheng Loh in 2026.10 at the Hokkaido conference. The author also thanks his advisor A. Ichino for constant support. Finally, during the proofreading of this paper, ChatGPT suggested the simplified pleasant proof of $\Hom_{\rG_2(F)}(K_0(\chi),\mathbf{1})=0$ in the proof of Theorem~\ref{thm:ce-period-two}, via the isomorphism $K_0(\chi)\simeq K_1(\chi^{-1})$.

This work is supported by JSPS KAKENHI Grant Number JP25KJ1457.

\section{Exceptional algebraic structures}
\label{sec:exceptional-structures}
Only in this section, we let $F$ be a general field of characteristic zero, since the structure theory of exceptional algebraic structures is valid in such generality.

\subsection{Composition algebras}
\label{subsec:composition-algebras}
We begin by fixing the notation for composition algebras used throughout the paper.For a composition algebra $C$ over $F$, we denote its involution by $x\longmapsto \overline{x}$. Identifying $F$ with the subalgebra $F\cdot 1_C$ of $C$, the trace and norm of $C$ as two functions $C\longrightarrow F$  will be denoted by 
\[
\mathcal{T}_C(x)=x+\overline{x},\qquad \mathcal{N}_C(x) = x \overline{x} = \overline{x} x,\qquad x\in C,
\]
and 
\[
b_C(x,y):=\mathcal{N}_C(x+y) - \mathcal{N}_C(x) - \mathcal{N}_C(y) = \mathcal{T}_C(x\overline{y}),\qquad x,y\in C
\]
the symmetric bilinear form associated to $\mathcal{N}_C$. We denote the automorphism group of $C$ by $\Aut(C)$.

The cyclic symmetry of the trilinear form $(x,y,z)\longmapsto \mathcal{T}_C(xyz)$ on $C$ plays a crucial role in the structure theory. A more heuristic form for us (following \cite{knus}) is to first introduce the symmetric composition $x*y:=\overline{x} \cdot \overline{y}$ on $C$, then set the trilinear form
\[
\lambda_C(x,y,z):=b_C(x*y,z)=\mathcal{T}_C(\overline{x}\cdot \overline{y}\cdot \overline{z}),\qquad x,y,z\in C.
\]
Then the cyclic symmetry of $\lambda_C$ reads
\[
\lambda_C(x,y,z)=\lambda_C(y,z,x)=\lambda_C(z,x,y),
\]
whose proof is plainly a direct computation.

This paper mainly uses two examples of composition algebras. One is the split quaternion $B=M_2(F)$, i.e. the $2\times 2$ matrix algebra with involution 
\[
    \begin{bmatrix} a & b \\ c & d \end{bmatrix} = x \longmapsto \overline{x} = \begin{bmatrix} d & -b \\ -c & a \end{bmatrix}.
\]
The other is the split octonion $\mathbb{O}$.

\subsection{Cubic norm structures}
\label{subsec:cubic-norm-structures}

By a ``cubic norm structure" over $F$, we follow the definition in \S~4.2 of \cite{pollack} and \S~38 of \cite{knus}: it means a finite-dimensional $F$-vector space $J$ equipped with the following data:
    \begin{enumerate}
        \item a cubic polynomial map $\mathcal{N}_J:J\longrightarrow F$, called the cubic norm,
        \item a quadratic polynomial map $\#:J\longrightarrow J$, called the adjoint map,
        \item a unit element $1_J\in J$, and 
        \item a non-degenerate symmetric bilinear form $(-,-):J\otimes J\longrightarrow F$,
    \end{enumerate}
    with the following axioms.

For $x,y\in J$, we define the Freudenthal cross product
    \[
    x\times y:=(x+y)^\#-x^\#-y^\#,
    \]
    and denote by $(-,-,-):J\otimes J\otimes J\longrightarrow F$ the symmetric trilinear form characterized by 
    \[
    (x,x,x)=6 \mathcal{N}_J(x),\quad x\in J.
    \]
    Then the defining axioms are
    \begin{enumerate}
        \item $\mathcal{N}_J(1_J)=1$, $1_J^\#=1_J$ and 
$1_J\times x=(1_J,x)1_J-x$ for $x\in J$.
        \item $(x^\#)^\#=\mathcal{N}_J(x)x$ for $x\in J$.
        \item $(x,y)=\frac{1}{4}(1_J,1_J,x)(1_J,1_J,y)-(1_J,x,y)$.
        \item $\mathcal{N}_J(x+y)=\mathcal{N}_J(x)+(x^\#,y)+(x,y^\#)+\mathcal{N}_J(y)$ for $x,y\in J$.
    \end{enumerate}
These data then provide a Jordan multiplication 
$$x \circ y = \frac{1}{2} \big( x \times y + (1_J, x)y + (1_J, y)x - \big((1_J,x)(1_J,y)-(x,y)\big)1_J \big),$$
which turns $J$ into a cubic Jordan algebra.

Given a cubic norm structure $J$, its associated Freudenthal triple system is the $F$-vector space
\[
W_J:= F\oplus J \oplus J^* \oplus F^* ,
\]
equipped with the canonical symplectic form $\langle -,-\rangle_{W_J}$ and the Freudenthal quartic form $q$. We identify the linear dual $J^*$ with $J$ via the bilinear form $(-,-)$, and identify $F^*$ with $F$ via the multiplication $(\alpha,\beta)\longmapsto \alpha\beta$, then the formula for $q$ reads
\[
q(\alpha, x, y, \beta) = (\alpha \beta - (x, y))^2 + 4 \big( \alpha \mathcal{N}_J(y) + \beta \mathcal{N}_J(x) - (y^\#, x^\#) \big),\qquad \alpha,\beta\in F,~x,y\in J.
\]

There is also a notion of rank for both $J$ and $W_J$, and only the former is needed in this paper. For an element $x\in J$, its rank is defined to be 
\begin{enumerate}
    \item[(1)] If $x=0$, then $\operatorname{rank}(x):=0$.
    \item[(2)] If $x\neq 0$ but $x^{\#}=0$, then $\operatorname{rank}(x):=1$.
    \item[(3)] If $x^{\#}\neq 0$ but $\mathcal{N}_J(x)=0$, then $\operatorname{rank}(x):=2$.
    \item[(4)] If $\mathcal{N}_J(x)\neq 0$, then $\operatorname{rank}(x):=3$.
\end{enumerate}

    \subsection{The Freudenthal magic square}
\label{subsec:freudenthal-magic-square}
    Now let $J$ be a cubic norm structure over $F$, with notations as above. We define the similitude group 
    \[
    \bL_J:= \{(g,\lambda)\in \GL(J)\times \mathbb{G}_m\mid \mathcal{N}_J(gx)=\lambda \mathcal{N}_J(x),~x\in J\},
    \]
    with its similitude character 
    \[
    \lambda: \bL_J \ni (g,\lambda)\longmapsto \lambda\in \GG_m.
    \]
    Then $\bL_J^1:=\ker(\lambda)$ is the isometry group of the cubic norm $\mathcal{N}_J$.
    
    We denote by $\mathfrak{l}_J,\mathfrak{l}_J^0$ their Lie algebras. We also have the automorphism group 
    \[ \bH_J = \Aut(J) =\Stab_{\mathbf{L}_J^1}(1_J)\]
    of $J$ as a cubic Jordan algebra, with its Lie algebra $\fh_J$. We then define the similitude group
\[
\begin{aligned}
    \bM_J:=\{(g,\nu)\in \GL(W_J)\times\GG_m\mid~&\langle gv,gw\rangle_{W_J}=\nu\langle v,w\rangle_{W_J},\\
    &q(gv)=\nu^2q(v)\text{ for }v,w\in W_J\}.
\end{aligned}
\]

Its similitude character is
\[
\nu:\bM_J\ni(g,\nu)\longmapsto\nu\in\GG_m,
\]
and $\bM_J^1:=\ker(\nu)$. Denote by $\fm_J,\fm_J^0$ their Lie algebras.  Finally, we have the Freudenthal construction of the semisimple Lie algebra 
\begin{equation}\label{g_J}
    \fg_J : = (\liesl_3 \oplus \mathfrak{l}_J^0) \oplus (V_3 \otimes J) \oplus (V_3^* \otimes J^*),
\end{equation}
where $V_3$ is the standard representation of $\liesl_3$ and $V_3^*$ its contragredient. The source of the full formulae for the Lie bracket on $\fg_J$ is \S~2.3 of \cite{rumelhart}, and \S~4.4 of \cite{pollack} is a more convenient reference. For our purposes here it suffices to recollect the ``easy" part: $[\liesl_3, \mathfrak{l}_J^0]=0$, and for $X\in \liesl_3$, $\eta \in \mathfrak{l}_J^0$, $v\in V_3,v^*\in V_3^*$, $Z\in J,Z^* \in J^*$, 
\begin{equation}\label{rumelhart}
\begin{aligned}
    \relax [X+\eta, v\otimes Z]
    &= X(v)\otimes Z + v\otimes \eta(Z),\\
    [X+\eta, v^*\otimes Z^*]
    &= X(v^*)\otimes Z^* + v^*\otimes \eta(Z^*).
\end{aligned}
\end{equation}

\begin{remark}
    The notations $\mathbf{L}_J,\bM_J,\bG_J,\bH_J$ (and their variants) here follow the convention of \cite{magaard-savin}\cite{gan-savin-triality} in the context of exceptional theta correspondence. They are inconsistent with \cite{pollack} or \cite{rumelhart}.
\end{remark}

Let $C$ be a composition algebra over $F$, with norm $\mathcal{N}_C$, trace $\mathcal{T}_C$ and canonical involution $x\longmapsto \overline{x}$, so that $\mathcal{N}_C(x) = x \overline{x}= \overline{x} x$ and $\mathcal{T}_C(x) = x + \overline{x}$ for $x\in C$. We denote by $J_C = H_3(C)$ the set of $3\times 3$ Hermitian matrices with $C$-entries, i.e. 
\[
    J_C=H_3(C):=\left\{X=\begin{bmatrix}
        c_1 & x_3 & \overline{x}_2 \\ \overline{x}_3 & c_2 & x_1 \\ x_2 & \overline{x}_1 & c_3
    \end{bmatrix}\mid  c_1,c_2,c_3\in F,~x_1,x_2,x_3\in C\right\}.
    \]
    
    Recall that $J_C$ is a (Freudenthal) cubic Jordan algebra, with the following structures:
    \begin{itemize}
        \item The cubic norm $\det: J_C \longrightarrow F$,
        \begin{align*}
        \det (X)&=\det \begin{bmatrix}
        c_1 & x_3 & \overline{x}_2 \\ \overline{x}_3 & c_2 & x_1 \\ x_2 & \overline{x}_1 & c_3
    \end{bmatrix}\\
    &:=c_1c_2c_3+(x_3x_1)x_2+\overline{x}_2(\overline{x}_1\overline{x}_3)
    -(\overline{x}_2c_2x_2+c_1x_1\overline{x}_1+c_3x_3\overline{x}_3)\\
    &=c_1c_2c_3-c_1\mathcal{N}_C(x_1)-c_2\mathcal{N}_C(x_2)-c_3\mathcal{N}_C(x_3)
    +\mathcal{T}_C((x_1x_2)x_3),
    \end{align*}
    
    usually called the determinant form. We then denote its associated symmetric trilinear form by $(-,-,-)_{J_C}: J_C \times J_C \times J_C \longrightarrow F$, characterized by $(X,X,X)_{J_C} = 6\det(X)$ for $X\in J_C$.
    \item The adjoint map $\#: J_C \longrightarrow J_C$, 
    \[
    X^\# = \begin{bmatrix}
        c_1 & x_3 & \overline{x}_2 \\ \overline{x}_3 & c_2 & x_1 \\ x_2 & \overline{x}_1 & c_3
    \end{bmatrix}^\#:=\begin{bmatrix}
        c_2 c_3 -\mathcal{N}_C(x_1) & \overline{x}_2 \overline{x}_1 -c_3 x_3 & x_3 x_1 -c_2 \overline{x}_2\\ x_1 x_2 -c_3 \overline{x}_3 & c_1 c_3 -\mathcal{N}_C(x_2) & \overline{x}_3 \overline{x}_2 -c_1 x_1 \\ \overline{x}_1 \overline{x}_3 - c_2 x_2 & x_2 x_3 -c_1 \overline{x}_1 & c_1 c_2 - \mathcal{N}_C(x_3).
    \end{bmatrix}
    \]
    \item The non-degenerate symmetric bilinear form $(-,-)_{J_C}: J_C \times J_C \longrightarrow F$, 
    \[
    (X,Y)_{J_C}:= \frac{1}{2}\Tr(XY+YX),
    \]
    
    where $XY,YX$ are just the usual matrix multiplication and $\Tr: J_C = H_3(C)\longrightarrow F$ is the usual matrix trace.
    \item The unit $1_J : = \diag(1,1,1) \in J_C$.
    \end{itemize}
Then the Jordan multiplication $\circ: J_C \times J_C \longrightarrow J_C$ is just
    \[
    X\circ Y:=\frac{1}{2}(XY + YX).
    \]
If we take $J=J_C$ and let $C$ run through 
    \begin{itemize}
        \item the base field $F$ itself, a quadratic \'etale algebra $K$ over $F$, a quaternion algebra $B$ over $F$, or an octonion $\mathbb{O}$ over $F$, 
    \end{itemize}
    then the Dynkin types of the $\overline{F}$-Lie algebras $\fg_J,\fm_J^0,\mathfrak{l}_J^0,\fh_J$ give the Freudenthal-Tits magic square (Table~\ref{tab:magic-square}). For these $J=J_C$, we take the group $\bG_J$ to be the automorphism group $\Aut(\fg_J)$ of the Lie algebra $\fg_J$, which has two connected components when $\fg_J$ is of type $\rE_6$. 

\begin{table}[htbp]
\centering
\normalfont\small
\renewcommand{\arraystretch}{1.3}
\begin{tabular}{|c||c|c|c|c|} 
\hline
$J=J_{C}$ & $\mathfrak{g}_J$ & $\mathfrak{m}^0_J$ & $\mathfrak{l}^0_J$ & $\mathfrak{h}_J$ \\
\hline
$J_F$ & $\mathrm{F}_4$ & $C_3$ & $A_2$ & $A_1$ \\
$J_K$ & $\mathrm{E}_6$ & $A_5$ & $A_2^2$ & $A_2$ \\
$J_B$ & $\mathrm{E}_7$ & $D_6$ & $A_5$ & $C_3$ \\
$J_\mathbb{O}$ & $\mathrm{E}_8$ & $\mathrm{E}_7$ & $\mathrm{E}_6$ & $\mathrm{F}_4$ \\
\hline
\end{tabular}
\par\vspace{6pt}
\caption{Freudenthal--Tits magic square.}
\label{tab:magic-square}
\end{table}

Besides the four $J_C$ above, cubic \'etale algebras over $F$ also provide important examples of cubic norm structures.

We briefly recall this and fix the related notations. Let $E$ be a cubic \'etale algebra over $F$, with $\mathcal{N}_E:E\longrightarrow F$ its norm, i.e. $\mathcal{N}_E(x)\in F$ is the determinant of the $F$-linear map $E\longrightarrow E$, $y\longmapsto xy$. We then have the adjoint quadratic map $\#: E\longrightarrow E$ characterized by $$x \cdot x^\# = \mathcal{N}_E(x)\in F\cdot 1_E\subset E,\qquad x\in E.$$ The linear trace $\mathcal{T}_E:E\longrightarrow F$ is the $F$-linear map defined by the generic characteristic polynomial 
\[
\mathcal{N}_E(1_E X - x) = X^3 - \mathcal{T}_E(x) X^2 + \mathcal{S}_E(x) X -\mathcal{N}_E(x),\qquad x\in E. 
\]
Then the trace form $(-,-)_E:E\times E\longrightarrow F$ is given by 
\[
(x,y)_E = \mathcal{T}_E(x)\mathcal{T}_E(y)-\mathcal{T}_E(x\times y),
\]
where $x\times y = (x+y)^\# - x^\# - y^\#$ is the Freudenthal cross product.

If we take $J = E=F^3$ to be the split cubic \'etale algebra over $F$, then $\mathbf{L}_E^1 \simeq E^1\rtimes S_3$, and 
\begin{equation}\label{g_E}
    \fg_E = (\liesl_3 \oplus \mathfrak{l}_E^0) \oplus (V_3\otimes E) \oplus (V_3^* \otimes E^*)\simeq \lieso_8.
\end{equation}

In this case we take the group $\bG_J$ to be $\bG_E = \Spin_8$, i.e. the split simply connected group of type $\rD_4$. For general cubic \'etale algebra $E$, we in fact get quasi-split forms of the split $\fg_E,\bG_E$, but we do not need them in the sequel since we focus on the split case in this paper.

\subsection{Heisenberg and Siegel parabolics}
\label{subsec:heisenberg-siegel-parabolics}

Now let $C$ be a composition algebra over $F$ and put $J=J_C$. The group $\bM_J$ is a Heisenberg Levi of $\bG_J$, while $\mathbf{L}_J$ is a Siegel Levi of $\bM_J^1$. We briefly recall the relevant details.

Let $\ft$ be the standard diagonal Cartan subalgebra of $\liesl_3$, and let $h = \diag(1,0,-1)\in \ft$. For $k\in \ZZ$, denote by 
\[ \fg(k):=\{x\in \fg_J \mid [h,x] = kx\},\]
then the $h$-weight space decomposition of $\fg_J$ is of the form
\[
\fg_J = \fg(-2) \oplus \fg(-1) \oplus \fg(0) \oplus \fg(1) \oplus \fg(2).
\]
Denote by $v_i~(1\leq i\leq 3)$ the standard basis for $V_3$, $v_i^*~(1\leq i \leq 3)$ its dual basis for $V_3^*$, and $X_{ij}\in \liesl_3~(1\leq i,j\leq 3,i\neq j)$ the matrix with $1$ on its $(i,j)$-entry and $0$ otherwise. Then
\[
\mathfrak g(2)=F X_{13},\qquad
\mathfrak g(-2)=F X_{31},
\]
\[
\mathfrak g(1)=F X_{12}\oplus (Fv_1\otimes J)\oplus(Fv_3^\ast\otimes J^\ast)
\oplus F X_{23},
\]
\[
\mathfrak g(-1)=F X_{21}\oplus (Fv_3\otimes J)\oplus(Fv_1^\ast\otimes J^\ast)
\oplus F X_{32},
\]
and
\[
\mathfrak g(0)=(\mathfrak t\oplus\mathfrak l_J^0)
\oplus(Fv_2\otimes J)\oplus(Fv_2^\ast\otimes J^\ast).
\]

The Jacobson--Morozov parabolic associated to the distinguished semisimple element $h$ is then
\[
\mathfrak p_J:=\mathfrak g(0)\oplus\mathfrak g(1)\oplus\mathfrak g(2),
\]
with nilpotent radical 
\[
\mathfrak{n}_J:=\mathfrak g(1)\oplus\mathfrak g(2).
\]
 The Lie bracket
\[
[-,-]:\mathfrak g(1)\times\mathfrak g(1)\longrightarrow \mathfrak g(2) =FX_{13}\simeq F
\]
 
 defines a symplectic form on \(\mathfrak g(1)\), and $\mathfrak{n}_J$ is the Heisenberg Lie algebra associated to the symplectic space $(\mathfrak{g}(1),[-,-])$.

The decomposition
\[
\mathfrak g(1)
=
F X_{12}\oplus (Fv_1\otimes J)\oplus(Fv_3^\ast\otimes J^\ast)
\oplus F X_{23}
\]
enables us to identify
\[
\mathfrak g(1)\simeq W_J=F\oplus J\oplus J^\ast\oplus F^\ast,
\]
and then the above symplectic form becomes the canonical symplectic form on
the Freudenthal triple system \(W_J\). With the Lie bracket normalization in \S~4.4 of \cite{pollack}, the Freudenthal quartic $q$ fixed above satisfies
\[
(\operatorname{ad}x)^4(X_{31})=6q(x)X_{13},\qquad x\in\mathfrak g(1).
\]
It is a theorem of Freudenthal that the adjoint action of $\fg(0)$ on $\fg(1)\simeq W_J$ then gives an isomorphism $\mathfrak g(0)\simeq\mathfrak{m}_J$. On the group level, we denote by \(\bP_J=\bM_J\bN_J\)
 the corresponding Heisenberg parabolic of \(\bG_J\). Its unipotent radical \(\bN_J\) has Lie algebra \(\mathfrak{n}_J\), with center \(\mathfrak g(2)\).

For the Siegel parabolic of \(\bM_J^1\), we first put
\[
h':=\operatorname{diag}(-1,2,-1)\in\mathfrak t,
\]
so that
\[
\mathfrak m_J^0
=
(Fh'\oplus\mathfrak l_J^0)
\oplus(Fv_2\otimes J)\oplus(Fv_2^\ast\otimes J^\ast).
\]
Then the subalgebra $\mathfrak{l}_J:=Fh'\oplus\mathfrak l_J^0$ realizes the Lie algebra of $\bL_J$ and
\[
\mathfrak q_J:=\mathfrak l_J\oplus(Fv_2\otimes J)
\]
becomes a Siegel parabolic of \(\mathfrak m_J^0\), with unipotent radical
\(\mathfrak{u}_J= Fv_2\otimes J\).

\begin{remark}
    There is an unfortunate overlap of the notations: later in \S\ref{subsec:spin8-parabolics} we write $\bQ_E = \bL_E \bU_E$ for the three step parabolic of $\bG_E$, while for the cubic algebra $J=E$ we have also introduced the group $\bL_J = \bL_E$. In this paper we shall only use $\bQ_E = \bL_E \bU_E$ for the three step parabolic of $\bG_E$ (NOT the Siegel parabolic, of course). The Lie subalgebra $\mathfrak{l}_E^0\subset \fg_E$ is still needed for discussion, but it has nothing to do with the Levi $\bL_E$ of $\bG_E$. We shall never need a Siegel parabolic of $\bG_E$. 
\end{remark}

\subsection{Twisted compositions and their automorphism groups}
\label{subsec:twisted-compositions}
Let $E$ be an \'etale cubic algebra, with its cubic norm structure $(E,\mathcal{N}_E, \#, (-,-)_E, 1_E)$ reviewed above. An $E$-twisted composition is by definition a free $E$-module (of finite rank) $\mathfrak{C}$ equipped with:
\begin{itemize}
    \item a non-degenerate $E$-quadratic form $Q: \mathfrak{C} \longrightarrow E$, and
    \item an $F$-quadratic map $\beta: \mathfrak{C} \longrightarrow \mathfrak{C}$,
\end{itemize}
such that
\[
    \beta(e \cdot x) = e^\# \beta(x), \quad Q(\beta(x)) = Q(x)^\#, \quad N_{\mathfrak{C}}(x) := b_Q(x, \beta(x)) \in F\cdot 1_E\subset E
\]
for all $e \in E$ and $x \in \mathfrak{C}$, where
\[
    b_Q(x, y) := Q(x+y) - Q(x) - Q(y)
\]
is the bilinear form associated to $Q$. A morphism between two twisted compositions $(\mathfrak{C},Q,\beta)$ and $(\mathfrak{C}',Q',\beta')$ is an $E$-linear map $\varphi: \mathfrak{C}\longrightarrow \mathfrak{C}'$ such that 
\[
Q'\circ \varphi = Q,\quad \varphi\circ \beta = \beta'\circ \varphi.
\]
We then have the automorphism group $\Aut_E(\mathfrak{C})$ for an $E$-twisted composition $(\mathfrak{C},Q,\beta)$. If we want to emphasize that the base cubic algebra is $E$, we shall also write $\mathfrak{C}=\mathfrak{C}^E$. 
\begin{example}
The prototype of this structure is the split case $E=F^3$ and 
$\mathfrak{C}=\mathfrak{C}^E_C:= C\oplus C \oplus C$ for some 
composition algebra $C$ over $F$, with 
\begin{align*}
    Q(x_1, x_2, x_3) 
    &= (\mathcal{N}_C(x_1), \mathcal{N}_C(x_2), \mathcal{N}_C(x_3)), \qquad
    \beta(x_1, x_2, x_3) 
    = (\overline{x}_2 \overline{x}_3, 
        \overline{x}_3 \overline{x}_1, 
        \overline{x}_1 \overline{x}_2), \\
    N_{\mathfrak{C}}(x_1, x_2, x_3) 
    &= \mathcal{T}_C(x_3 x_2 x_1),\qquad x_1,x_2,x_3\in C.
\end{align*} 

The involutions in the formula for $\beta$ ensure that $N_{\mathfrak{C}}(x)$ lies in the diagonal copy $F\cdot 1_E\subset E$.

In this case, we denote the automorphism group by $H_C=\Aut_E(\mathfrak{C}_C^E)$, and write 
\[
1_{\mathfrak{C}}:=(1_C,1_C,1_C)\in C\oplus C\oplus C = \mathfrak{C}_C^E.
\]
\end{example}

This example is the only twisted composition used in this paper. For the reader's convenience, we recall the following fact.

\begin{lemma}
    
    Let $C$ be either the split quaternion algebra $B=M_2(F)$ or the split octonion algebra $\mathbb O$, and put $\mathfrak{C}=\mathfrak{C}_C^E$. Then
    \begin{equation}
        \label{triality HC} H_C=\Aut_E(\mathfrak{C}_C^E) =\{(g_1,g_2,g_3)\in \SO(C,\mathcal{N}_C)^3\mid g_1(x*y) = g_2(x) * g_3(y)\text{ for }x,y\in C\}
    \end{equation}   and 
    \[
    \Stab_{H_C}(1_{\mathfrak{C}}):=\{g\in \Aut_E(\mathfrak{C}_C^E)\mid g(1_{\mathfrak{C}}) = 1_{\mathfrak{C}}\}=\Aut(C)^\Delta \subset \SO(C,\mathcal{N}_C)^3.
    \]
\end{lemma}

\begin{proof}
    
    The $E$-linearity and $Q$-isometry conditions first imply that $g\in \Aut_E(\mathfrak{C}_C^E)$ is of the form
    \[
    g = (g_1,g_2,g_3)\in \mathrm{O}(C,\mathcal{N}_C)^3.
    \]
    
    The condition $g\circ \beta = \beta \circ g$ is by definition equivalent to three equations:
\begin{align}
        g_1(x_2* x_3)&=g_2(x_2) * g_3(x_3), \label{eq:triality-1}\\
        g_2(x_3*x_1) &= g_3(x_3) * g_1(x_1), \label{eq:triality-2}\\
        g_3(x_1*x_2) &= g_1(x_1) * g_2(x_2). \label{eq:triality-3}
\end{align}
The implication \eqref{eq:triality-1}$\Longrightarrow$\eqref{eq:triality-2} and \eqref{eq:triality-3} is a classical fact for composition algebras: from \eqref{eq:triality-1} we get 
\begin{align*}
    \lambda_C(g_2(x), g_3(y),g_1(z)) & = b_C(g_2(x) * g_3(y), g_1(z)) = b_C(g_1(x*y) , g_1(z)) \\ &= b_C(x*y,z) = \lambda_C(x,y,z).
\end{align*}
To prove \eqref{eq:triality-2} it suffices to show 
\[
b_C(g_2(y*z) , g_2(x)) = b_C(g_3(y) * g_1(z), g_2(x))
\]
for all $x,y,z\in C$. The left hand side is just $\lambda_C(y,z,x)$, and by cyclic symmetry of $\lambda_C$ the right hand side is 
\[
\lambda_C(g_3(y),g_1(z),g_2(x)) = \lambda_C(g_2(x),g_3(y),g_1(z)) = \lambda_C(x,y,z) = \lambda_C(y,z,x),
\]
hence \eqref{eq:triality-2} holds. The verification of \eqref{eq:triality-3} is similar. 
For the two cases in the statement, the triality relation also forces $g_i\in\SO(C,\mathcal{N}_C)$ for $1\leq i\leq3$; see Appendix~A.1 of \cite{gan-savin-triality} for the quaternionic model and \S~35.C of \cite{knus} for octonionic triality.

Finally, for $g=(g_1,g_2,g_3)\in \Stab_{H_C}(1_{\mathfrak{C}})$, we have $g_i(1_C)=1_C$ for $1\leq i\leq3$. Taking $y=1_C$ (respectively, $x=1_C$) in \eqref{eq:triality-1}, we get $g_1 = g_2$ (resp. $g_1 =g_3$), and $g_1 = g_2 = g_3 =:g\in \SO(C,\mathcal{N}_C)$ preserves the symmetric composition $(C,*)$, hence lies in $\Aut(C)$ (see \S\ref{subsec:composition-algebras}).

\end{proof}

We mainly care about two examples: $C=B=M_2(F)$ the split quaternion, and $C=\mathbb{O}$ the split octonion. For $C=B=M_2(F)$, first recall that the group $\SO(B,\mathcal{N}_B)$ is isomorphic to the split group $\SO_4$, and we can realize it as 
\[
\SO_4 = \SL_2^2/\mu_2^\Delta\simeq (\GL_2^2)^{\det}/\mathbb{G}_m^\Delta = \{(g,h)\in \GL_2^2\mid \det(g)= \det(h)\}/\mathbb{G}_m^\Delta,
\]
which acts on $B=M_2(F)$ by 
\[
(g,h) \cdot x = gxh^{-1},\qquad (g,h) \in (\GL_2^2)^{\det},~x\in B.
\]
The triality realization \eqref{triality HC} eventually gives an isomorphism 
\[
\bH_B  \simeq  \SL_2^3/\mu_2^\Delta \simeq (\GL_2^3)^{\det}/\mathbb{G}_m^\Delta=\{(g_1,g_2,g_3)\in \GL_2^3\mid \det(g_1)=\det(g_2)=\det(g_3)\}/\mathbb{G}_m^\Delta,
\]
which acts on $\mathfrak{C}_B^E = B\oplus B\oplus B$ by
\begin{equation}\label{action of HB on CB}
(g_1,g_2,g_3)\cdot (x_1,x_2,x_3)
= (g_3x_1g_2^{-1},g_1x_2g_3^{-1},g_2x_3g_1^{-1}).
\end{equation}
Thus the embedding $\bH_B\hookrightarrow \SO(B,\mathcal{N}_B)^3$ is given by 
\[
(g_1,g_2,g_3)\cdot \mathbb{G}_m^\Delta
\longmapsto (g_3,g_2;g_1,g_3;g_2,g_1)
\]
if we use the model $(\GL_2^2)^{\det}/\mathbb{G}_m^\Delta$ for each $\SO(B,\mathcal{N}_B)$.

For $C= \mathbb{O}$ the split octonion, it is a classical triality construction that $\bH_{\mathbb{O}}\simeq \Spin_8$ (see for example \S~35.C of \cite{knus}), with 
\[
\Stab_{\bH_{\mathbb{O}}}(1_{\mathfrak{C}}) = \Aut(\mathbb{O})^\Delta \simeq \rG_2
\]
in this realization. We thus have two models for $\Spin_8$: one is the simply connected group $\bG_E$ with Lie algebra $\fg_E$, the other is the triality model $\bH_{\mathbb{O}}$. We shall clarify their relation in the next section, as it is crucial for the later computations.

\section{Dual pairs and related groups}
\label{sec:dual-pairs}
From now on, $F$ will be a $p$-adic field.

\subsection{The dual pairs $\Aut_E(\mathfrak{C}^E_C)\times \Spin_8$}
\label{subsec:dual-pairs}
Our purpose is to compute part of the theta correspondence for the commuting dual pair $(\SL_2^3/\mu_2^\Delta,\Spin_8)$ in $\rE_7^{\ad}$, which is related to a family of $\Spin_8$-dual pairs in $\bG_J = \rE_6\rtimes \mu_2,\rE_7,\rE_8$. There is a very systematic construction of them (in fact for all quasi-split $\Spin_8$ uniformly), based on the Springer decomposition of Freudenthal cubic Jordan algebras. Since we only focus on the split case in this paper, we shall content ourselves with stating the results for $J=H_3(C)$ and $E=F^3$. The general theory is explained in \S~6.2 of \cite{gan-savin-triality} and \S~38.A of \cite{knus}.

The required facts about twisted compositions were reviewed in the previous section. Now let $C$ be a composition algebra over $F$ and $J= J_C :=H_3(C)$. We take $E=F^3$ split and $\mathfrak{C}^E_C = C\oplus C \oplus C$ the associated twisted composition, and identify $J = E \oplus \mathfrak{C}^E_C$ as an $F$-vector space by the formula 
\[
E\oplus \mathfrak{C}^E_C \ni (e,x) \longleftrightarrow \begin{bmatrix}
        a_1 & \overline{x}_3 & x_2 \\ x_3 & a_2 & \overline{x}_1 \\ \overline{x}_2 & x_1 & a_3
    \end{bmatrix} \in J_C,
\]
for $e=(a_1, a_2,a_3)\in E$ and $x = (x_1, x_2, x_3)\in \mathfrak{C}^E_C$. We remark that it is this formula that gives the compatible relations
\[
\begin{aligned}
\mathcal{N}_J(e,x)&=\mathcal{N}_E(e)-\mathcal{T}_E(eQ(x))+N_{\mathfrak C}(x),\\
(e,x)^\#&=(e^\#-Q(x),\beta(x)-ex).
\end{aligned}
\]
For $\alpha\in E^\times$, we define 
\[
c_\alpha:J_C\longrightarrow J_C,\quad (e,x)\longmapsto (\alpha^\#/\alpha\cdot e, \alpha\cdot x),
\]
then a direct computation shows that $c_\alpha\in \mathbf{L}_{J_C}^1$ if $\alpha\in E^1$. Since $\operatorname{Isom}(E,\mathcal{N}_E)\simeq E^1\rtimes S_3$ (see the end of \S\ref{subsec:freudenthal-magic-square}), this gives a Lie algebra embedding $\mathfrak{l}_E^0\hookrightarrow \mathfrak{l}_{J_C}^0$. Combined with the above diagonal embedding $E\hookrightarrow J_C$, we get a Lie algebra embedding 
\[
\fg_E \hookrightarrow \fg_{J_C}.
\]
It is not quite trivial to verify that this really preserves the Lie bracket, see Proposition~6.2 in \cite{gan-savin-triality} for the proof.  From the formulae \eqref{g_J}\eqref{rumelhart} for $\fg_J$ and \eqref{g_E} for $\fg_E$, it is easy to see that 
\[
Z_{\fg_{J_C}}(\fg_E) = \{X \in \fl_{J_C}^0\mid Xe = 0\text{ for }e\in E\},
\]
and more precisely on the group level we have 
\[
    Z_{\bG_{J_C}}(\bG_E) = \{m \in \bL_{J_C}\mid me = e\text{ for }e\in E\}.
\]

The twisted composition structure then provides a nice model for $Z_{\bG_{J_C}}(\bG_E)$. We extend an automorphism  $\varphi\in \Aut_E(\mathfrak{C}^E_C)$ to 
$$\widetilde{\varphi} = \mathrm{Id}_{E}\oplus \varphi:J_C = E\oplus \mathfrak{C}^E_C \longrightarrow E \oplus \mathfrak{C}^E_C = J_C$$ by adding an identity map on the $E$-factor, then $\varphi\longmapsto \widetilde{\varphi}$ gives an embedding
\[
\Aut_E(\mathfrak{C}^E_C)\hookrightarrow \mathbf{L}^1_{J_C},
\]
whose image is exactly the pointwise stabilizer $Z_{\bG_{J_C}}(\bG_E)$ of $E$. Thus $\Aut_E(\mathfrak{C}^E_C)$ and $\bG_E\simeq\Spin_8$ form a commuting dual pair in $\bG_{J_C}$. For the four types of split composition algebras, the resulting dual pairs are listed in Table~\ref{tab:split-spin8-dual-pairs}.

\begin{table}[htbp]
\centering
\normalfont\small
\renewcommand{\arraystretch}{1.3}
\begin{tabular}{|c||c|c|c|c|}
        \hline $C$ & $F$ & $K=F^2$ & $B=M_2(F)$ & $\mathbb{O}$ split \\ \hline
        $\Aut_E(\mathfrak{C}^E_C)$ & $\mu_2\times \mu_2$ & $E^1\rtimes \mu_2$ & $\SL_2^3/\mu_2^\Delta$ & $\Spin_8$ \\ 
        $\bG_{J_C}$ & $\rF_4$ & $\rE_6^{\ad}\rtimes \mu_2$ & $\rE_7^{\ad}$ & $\rE_8^{\ad}$ \\ \hline
    \end{tabular}
\par\vspace{6pt}
\caption{Split $\Spin_8$ dual pairs.}
\label{tab:split-spin8-dual-pairs}
\end{table}

\subsection{Parabolics of $\Spin_8$}
\label{subsec:spin8-parabolics}
In this subsection we recall two parabolics of $\Spin_8$ and fix the related notations. We first fix the simple roots of $\Spin_8$ in the model $\bG_E$. Recall the Lie algebra $\fg_E$ is constructed as 
\[
\fg_E = (\fl_E^0\oplus \liesl_3)\oplus (V_3\otimes E)\oplus (V_3^*\otimes E^*)
\]
with 
\[
\fl_E^0=\{e= (e_1,e_2,e_3)\in F^3\mid e_i \in F,~e_1+e_2+e_3=0\},
\]
and we have denoted by $\ft$ the standard Cartan of $\liesl_3$ in \S\ref{subsec:heisenberg-siegel-parabolics}. We then denote by $\delta_i\in \ft^*$ and $\varepsilon_i \in (\fl_E^0)^*$ ($1\leq i\leq 3$) the coordinate functionals
\[
\varepsilon_i:\fl_E^0\ni e=(e_1,e_2,e_3)\longmapsto e_i \in F,\qquad \delta_i: \ft\ni \diag(t_1,t_2,t_3)\longmapsto t_i \in F,
\]
hence $\delta_1+\delta_2+\delta_3=0$, $\varepsilon_1+\varepsilon_2+\varepsilon_3=0$. We choose the set $\Delta_{\bG_E}=\{ \alpha_0,\alpha_1,\alpha_2,\alpha_3\}$ of simple roots for $(\fg_E,\fl_E^0\oplus \ft)$ given by 
\[
    \alpha_0 := \delta_1-\delta_2,\qquad \alpha_i:=\delta_2 - 2\varepsilon_i\quad (1\leq i\leq 3),
\]
    with the interior vertex of the $\mathrm{D}_4$-Dynkin diagram given by $\alpha_0$, then the set of positive roots is given by
\[
\Phi^+(\fg_E,\fl_E^0\oplus \ft)
=\{\delta_i-\delta_j\mid 1\leq i<j\leq3\}\sqcup\{\delta_1-2\varepsilon_i,\delta_2-2\varepsilon_i,-\delta_3+2\varepsilon_i\mid1\leq i\leq3\}.
\]
We fix a pinning of $\bG_E$ compatible with the natural coordinate permutations of $E=F^3$, in the sense that each $\tau\in S_3$ acts on the simple root homomorphisms $x_\alpha:\GG_a\xrightarrow{\sim}\bU_\alpha$ (here $\bU_\alpha\subset \bG_E$ is the root subgroup for $\alpha$) by
\[
 \tau\circ x_{\alpha_0}=x_{\alpha_0},\qquad
 \tau\circ x_{\alpha_i}=x_{\alpha_{\tau(i)}}\quad(1\leq i\leq3).
\]
This natural compatibility is used in the proof of Lemma~\ref{lem:maximal-ambient-triality}.

The Heisenberg parabolic is the standard maximal parabolic $\bP_E = \bM_E\bN_E$ of $\bG_E$ corresponding to the subset $\{\alpha_1,\alpha_2,\alpha_3\}$ of $\Delta_{\bG_E}$. Its standard Levi $\bM_E$ is isomorphic to
\[
(\GL_2^3)^{\det} = \{g=(g_1, g_2,g_3)\mid g_i \in \GL_2(F),\det(g_1)=\det(g_2) = \det(g_3)\}.
\]
The unipotent radical $\bN_E$ is a Heisenberg group, with center $\bZ_E = [\bN_E,\bN_E]$ the root subgroup of the highest root $\beta_0$. We normalize the isomorphism $\bM_E\simeq (\GL_2^3)^{\det}$ by the following two conditions:
\begin{itemize}
\item the isomorphism preserves the standard maximal tori, and gives 
\[ \bG_E\ni x_{\alpha_i}(t)\longmapsto \text{the $i$-th }\begin{bmatrix}
    1 & t \\ & 1
    \end{bmatrix}\in (\GL_2^3)^{\det},\qquad 1\leq i\leq 3;\]
\item the adjoint action of $\bM_E$ on the quotient $\bN_E/\bZ_E$ can be identified with the twisted action 
\begin{equation}
    \label{Heisenberg action}(g_1,g_2,g_3) \cdot (v_1\otimes v_2\otimes v_3)=\det(g)^{-1}\cdot (g_1 v_1)\otimes (g_2 v_2)\otimes (g_3 v_3),\qquad v_i \in F^2.
\end{equation}
of $(\GL_2^3)^{\det}(F)$ on $F^2\otimes F^2 \otimes F^2$. 
\end{itemize}
For $g=(g_1, g_2,g_3)\in (\GL_2^3)^{\det}$ we denote the value $\det(g_i)$ simply by $\det(g)$ and hence a character 
\[
\det:\bM_E\simeq (\GL_2^3)^{\det}\longrightarrow \mathbb{G}_m,\qquad g=(g_1, g_2,g_3)\longmapsto \det(g)
\]
of $\bM_E$. It then follows that the modulus character of $\bP_E$ is given by (see \S 2.9 and \S 11.1 of \cite{gan-savin-triality})
\begin{equation}
    \label{modulus character of PE} \delta_{P_E} = |\det|^5.
\end{equation}

The 3-step parabolic $\mathbf{Q}_E= \bL_E\bU_E$ is the standard parabolic corresponding to the subset $\{\alpha_0\}$ of $\Delta_{\bG_E}$. 
The derived subgroup $\bL_E^{\der} = \SL_{2,\alpha_0}$ of the standard Levi $\bL_E$ is the root $\SL_2$ of $\alpha_0$, and $\bL_E$ is isomorphic to the group
\[
\left(\operatorname{GL}_2\times \mathrm{Res}_{E/F}\mathbb{G}_m\right)^{\det}
:=
\left\{
(g,e)\in \operatorname{GL}_2(F)\times E^\times\ \middle|\ 
\det(g)=\mathcal{N}_{E/F}(e)
\right\},
\]
or more explicitly in our split case \(E=F^3\), 
\[
(\GL_2\times \mathbb{G}_m^3)^{\det}:=\left\{
(g,a_1,a_2,a_3)\in \operatorname{GL}_2(F)\times(F^\times)^3\ \middle|\ 
\det(g)=a_1a_2a_3
\right\}.
\]
We normalize the isomorphism $\bL_E\simeq \left(\operatorname{GL}_2\times \mathrm{Res}_{E/F}\mathbb{G}_m\right)^{\det}$ by the following condition:
\begin{itemize}
    \item the isomorphism preserves the standard maximal tori, and gives 
    \[ \bL_E\ni x_{\alpha_0}(t)\longmapsto \left(\begin{bmatrix}
        1 & t \\ & 1
    \end{bmatrix},1,1,1\right)\in (\GL_2\times \mathbb{G}_m^3)^{\det};\]
    \item the induced isomorphism $\bL_E/\bL_E^{\der}\overset{\sim}{\longrightarrow} \GG_m^3$ is given by $(\omega_1,\omega_2,\omega_3)$, where $\omega_i$ is the $i$-th fundamental weight.
\end{itemize}
With this normalization we have
\begin{equation}
    \label{modulus character of QE} \delta_{Q_E} = |\mathcal{N}_{E/F}|^3
\end{equation}
for the modulus character of $\bQ_E$, as explained in \S~11.2 of \cite{gan-savin-triality}. 

The above normalizations uniquely determine the isomorphisms $\bM_E\simeq (\GL_2^3)^{\det}$ and $\bL_E\simeq (\GL_2\times \mathrm{Res}_{E/F}\GG_m)^{\det}$. We shall use them repeatedly in the computations. (Note: there is a typo in the final formula of \S~2.10 of \cite{gan-savin-triality}, the condition for $\left(\operatorname{GL}_2\times \mathrm{Res}_{E/F}\mathbb{G}_m \right)^{\det}$ is given as $\det(g)\cdot \mathcal{N}_{E/F}(e)=1$, which is inconsistent with \S 11.2.)

\subsection{Coordinates and character formulae}
\label{subsec:coordinates}
For later use in the computation, we introduce some notations. First we emphasize that our isomorphism $\bH_B\simeq (\GL_2^3)^{\det}/\mathbb{G}_m^\Delta$ (resp. $\bM_E\simeq (\GL_2^3)^{\det}$) is specified by acting on $\mathfrak{C}_B^E = B^{\oplus 3}=M_2(F)^{\oplus 3}$ (resp. $(F^2)^{\otimes 3}$), with action described by \eqref{action of HB on CB} (resp. \eqref{Heisenberg action}). The natural map
\begin{equation}\label{ME HB isomorphism} \bM_E\simeq (\GL_2^3)^{\det}\twoheadrightarrow (\GL_2^3)^{\det}/\mathbb{G}_m^\Delta\simeq \bH_B\end{equation}
induces an isomorphism $\bM_E/\GG_m^\Delta\simeq \bH_B$. From now on, for convenience we shall fix these isomorphisms and simply write
\[ \bM_E=(\GL_2^3)^{\det},\qquad \bH_B = (\GL_2^3)^{\det}/\mathbb{G}_m^\Delta= \bM_E/\GG_m^\Delta .\]
This enables us to carry out explicit computations with matrices.
\begin{remark}
The explicit information of these identifications encoded in \eqref{action of HB on CB} and \eqref{Heisenberg action} is very crucial and will be repeatedly used in later computations. Also, in the next subsection we will give another explicit triality model of $\bG_{J_B}$ for some explicit computations, and it will be clear that the identification $\bM_E/\GG_m^\Delta= \bH_B$ given by \eqref{ME HB isomorphism} is reasonable.
\end{remark}

We put $\bM_E^{\#}:=\GL_2^3$, and denote by $\bB_{M}^{\#} =\bT_{M}^{\#}\bU_M^{\#}$ its standard upper triangular Borel. We then regard $\bM_E$ as a subgroup of $\bM_E^{\#}$ via the above identification $\bM_E = (\GL_2^3)^{\det} $ as a subgroup of $\bM_E^{\#}$. We write $\bB_M = \bT_M \bU_M$ for the Borel $\bB_M^{\#}\cap \bM_E$ of $\bM_E$, then $\bB_H= \bT_H \bU_H$ the Borel $\bB_H = \bB_M/\GG_m^\Delta$ of $\bH_B=\bM_E/\GG_m^\Delta$. 

We want to explicate the isomorphism $\bT_H\simeq \mathbb{G}_m^3$ in terms of coordinates, which is needed in the later computation of $T_H\times G_E$-action on minimal orbits. We write
\[
\bT_M^\#
=\left\{\left(\begin{bmatrix}a_1& \\ &b_1\end{bmatrix},
\begin{bmatrix}a_2& \\ &b_2\end{bmatrix},
\begin{bmatrix}a_3& \\ &b_3\end{bmatrix}
\right)
\right\},
\]
then an element \(t\in \bT_M=\bT_M^\#\cap \bM_E\) can be written uniquely as
\begin{equation}\label{coordinate of t}
t=t(a_1,a_2,a_3,c):=
\left(
\begin{bmatrix}a_1& \\ &ca_1^{-1}\end{bmatrix},
\begin{bmatrix}a_2& \\ &ca_2^{-1}\end{bmatrix},
\begin{bmatrix}a_3& \\ &ca_3^{-1}\end{bmatrix}
\right).
\end{equation}
Using these coordinates, the four simple roots in $\Delta_{\bG_E} = \{\alpha_0,\alpha_1,\alpha_2,\alpha_3\}$ can be written as
\begin{equation}
    \label{simple root coordinate} \alpha_0(t)=(a_1a_2a_3)^{-1}c^2\qquad \text{and}\qquad \alpha_i(t) = a_i^2 c^{-1}\quad (1\leq i\leq 3),
\end{equation}
and the fundamental weights are
\begin{equation}
    \label{fundamental weights} 
    \omega_0(t)=c\qquad\text{and}\qquad \omega_i(t)=a_i\quad(1\leq i\leq 3).
\end{equation}
Now the morphism
\begin{equation}
    \label{gamma}\gamma = (\gamma_1, \gamma_2, \gamma_3): \bT_M\longrightarrow \mathbb{G}_m^3
\end{equation}
given by
\begin{equation}
    \label{gammai} \gamma_1(t):=a_2a_3c^{-1},\qquad
\gamma_2(t):=a_3a_1c^{-1},\qquad
\gamma_3(t):=a_1a_2c^{-1}
\end{equation}
induces an isomorphism \(\gamma:\bT_H=\bT_M/\mathbb{G}_m^{\Delta}\overset{\sim}{\longrightarrow} \mathbb{G}_m^3\).

Given characters $\mu_i,\nu_i:F^\times\longrightarrow \CC^\times$ ($1\leq i\leq 3$) of $F^\times$, let us denote by
\begin{equation}\label{Lambda*}
    \bm{\chi}^{\#}=(\mu_1,\nu_1;\mu_2,\nu_2;\mu_3,\nu_3)
\end{equation}
the corresponding character of $T_M^{\#}\simeq (F^\times)^6$ in the usual sense, i.e. 
\[ \bm{\chi}^{\#}:(\diag(a_1,b_1),\diag(a_2,b_2),\diag(a_3,b_3))\longmapsto \prod_{i=1}^3 \mu_i(a_i)\nu_i(b_i),\]
and let \(\bm{\chi}:=\bm{\chi}^{\#}|_{T_M}\) be its restriction to $T_M \simeq (F^\times)^4$. If $\bm{\chi}|_{\Delta F^\times}=1$, i.e. 
\begin{equation}
    \label{descent condition}\prod_{i=1}^3 \mu_i \nu_i = 1,
\end{equation}
then $\bm{\chi}:T_M\longrightarrow \CC^\times$ descends to a character of $T_H = T_M/\Delta F^\times$, which we will usually denote by $\bm{\chi}^{\flat}:T_H\longrightarrow \CC^\times$. 

Given three characters $\chi_i:F^\times\longrightarrow \CC^\times~(1\leq i\leq 3)$, we shall denote the character
\begin{equation}\label{notation for TH character}
 (\chi_1\boxtimes \chi_2\boxtimes \chi_3)\circ \gamma: T_H\overset{\sim}{\longrightarrow} (F^\times)^3 \longrightarrow\CC^\times
\end{equation}
of $T_H$ simply by $\chi_1\boxtimes \chi_2\boxtimes \chi_3$. In particular, when the above character $\bm{\chi}^{\#}=(\mu_1,\nu_1;\mu_2,\nu_2;\mu_3,\nu_3)$ of $T_M^{\#}$ satisfies the condition \eqref{descent condition}, we then have  
\begin{equation}
    \label{overline Lambda coordinate} \bm{\chi}^{\flat} = (\mu_2\mu_3\nu_1)\boxtimes (\mu_3\mu_1\nu_2)\boxtimes (\mu_1\mu_2\nu_3)
\end{equation}
in terms of these coordinates of $\bT_H$, and the modulus character $\delta_{B_H}:T_H\longrightarrow \RR^{\times}_+$ for $B_H = T_H U_H$ can be written as 
\begin{equation}
    \label{delta-B-H} 
\delta_{B_H} = |\alpha_1\alpha_2\alpha_3| = |\gamma_1 \gamma_2 \gamma_3|= |\cdot|\boxtimes|\cdot|\boxtimes|\cdot|.
\end{equation}

Let us also remark another subtlety related to the construction in the next subsection. For $1\leq i\leq 3$ we put $W_i:= F^2$ and let $\bM_E$ act on $W_1\otimes W_2\otimes W_3$ by the twisted action \eqref{Heisenberg action}, i.e. the standard representation twisted by $\det^{-1}$. This action does not descend to a representation of $\bH_B = \bM_E / \mathbb{G}_m^{\Delta}$, but for any $1\leq i<j\leq 3$ the twisted action 
\[
g\cdot (v_i\otimes v_j) = \det(g)^{-1}\cdot (g_iv_i)\otimes (g_j v_j),\qquad g=(g_1,g_2,g_3)\in \bM_E,~v_i\in W_i,v_j \in W_j
\]
of $\bM_E$ on $W_i\otimes W_j$ descends to a representation of $\bH_B$. The correct identification of the Lie algebra $\fh_B$ (of $\bH_B$) with $\liesl(W_1)\oplus \liesl(W_2)\oplus \liesl(W_3)$ is characterized by: 
\begin{itemize}
\item the differentiated action of $\fh_B$ on $W_i\otimes W_j$ gives the tensor product of the standard representations of $\liesl(W_i)$ and $\liesl(W_j)$.
\end{itemize}

\subsection{The triality model of $\rE_7$}
\label{subsec:triality-model}
 We take the diagonal subgroup $\PGL_2^{\Delta}$ of our $\bH_B = (\GL_2^3)^{\det}/\mathbb{G}_m^{\Delta}$, and denote by $\bS$ the standard split torus of this $\PGL_2^\Delta(F)$. Then $\bS$ gives a weight space decomposition
\[
\fg_{J_B} = \fg(h^{\Delta}, -2)\oplus \fg(h^{\Delta}, 0)\oplus \fg(h^{\Delta}, 2):=\overline{\fn}\oplus \fm \oplus \fn,
\]
and $\fp = \fm\oplus \fn$ is an $\rE_6$-type Siegel parabolic of $\fg_{J_B}$ (see \S~A.4 of \cite{gan-savin-triality}). Now let $\bP = \bM \bN$ be the corresponding Siegel parabolic of $\bG_{J_B}$, then the Siegel Levi $\bM = Z_{\bG_{J_B}}(\bS)$ contains the commuting subgroups $\bT_H\simeq\mathbb G_m^3$ and $\bG_E\simeq\Spin_8$. We are thus working in the context of two models:
\begin{enumerate}
    \item Our dual pair is realized in the model $\bG_{J_B}$ for $\rE_7^{\ad}$, and $\bG_E$ is realized as $\bG_E\subset \bG_{J_B}$. It is also very convenient to realize the Heisenberg parabolic (of type $\mathrm{D}_6$) of $\rE_7^{\ad}$ in this model $\bG_{J_B}$.
    \item At the Lie algebra level, the Siegel parabolic subalgebra is first realized in the model $\fm_{J_{\mathbb O}}^0\simeq\mathfrak e_7$. At the group level, $\bP = \bM \bN$ is the quotient of the corresponding Siegel parabolic in the simply-connected $\bM_{J_{\mathbb O}}^1\simeq\rE_7^{\mathrm{sc}}$ under the central isogeny to $\bG_{J_B}\simeq\rE_7^{\mathrm{ad}}$. The adjoint action of $\bG_E$ (as a subgroup of $\bM$) on $\bN\simeq J_{\mathbb O}$ is best understood through the triality model $\bH_{\mathbb O}=\Aut_E(\mathfrak C_{\mathbb O}^E)$.
\end{enumerate}
 For explicit understanding of the $T_H\times G_E$-action on the minimal $M$-orbit in $N$, we now want to clarify the relation between the two models.

In fact this can be understood via another beautiful triality construction of the Freudenthal magic square, due to Landsberg-Manivel (\S~2 of \cite{landsberg-manivel}) and Loke (\S~3 of \cite{loke}) independently. Without entering into full details, let us sketch this construction in our language (which is closer to the algebraic context of \cite{loke}). Let $A,C$ be two composition algebras over $F$, with 
\[
\mathfrak{C}_A^E = A_1\oplus A_2\oplus A_3,\qquad \mathfrak{C}_C^E = C_1\oplus C_2\oplus C_3
\]
the associated twisted composition over the split cubic algebra $E=F^3$, and denote by $\bH_A=\Aut_E(\mathfrak{C}_A^E)$, $\bH_C=\Aut_E(\mathfrak{C}_C^E)$ their automorphism groups with Lie algebras $\fh_A,\fh_C$. Then one can define a Lie bracket on
\[
\fg(A,C):=(\fh_A\oplus \fh_C)\oplus (A_1\otimes C_1)\oplus (A_2\otimes C_2)\oplus (A_3\otimes C_3),
\]
and when $A,C$ run through the four types of composition algebras, the Dynkin type of $\fg(A,C)$ recovers the Freudenthal magic square. 
\begin{remark}
    For precise formulae of the Lie bracket, see \S~3 of \cite{loke}. We also remark that in \cite{landsberg-manivel}, the authors work in the context $F=\RR$ and the four real division algebras, and our notation $\fh_A$ corresponds to $\ft(A)$ there.
\end{remark}

If we take $A=\mathbb{O}$, then $\bH_{\mathbb{O}}\simeq \bG_E = \Spin_8$, and this model captures how $\fg_{J_C}$ decomposes under the adjoint action of the dual pair $\bH_{C}\times \bG_E=\bH_C\times \Spin_8$. Our purpose here is to write down the explicit form of the case $(A,C)=(\mathbb{O},B) = (\mathbb{O},M_2(F))$, and realize the above Siegel parabolic $\bP = \bM\bN$ in this model. 

Recall that 
\[
J_B=H_3(B)=E\oplus \mathfrak C_B^E.
\]
Following the last paragraph of \S\ref{subsec:coordinates}, let  $W_1 = W_2 = W_3 = F^2$ be three copies of $F^2$ such that $\bM_E = (\GL_2^3)^{\det}$ acts on it by \eqref{Heisenberg action}. We denote the standard basis of $W_i = F^2$ by $w_i^+ = (1,0)$, $w_i^-= (0,1)$, and put
\[
W=W_1\oplus W_2\oplus W_3.
\]
We identify \(\bigwedge^2 W_i\simeq F\) by $w_i^+\wedge w_i^- \longmapsto 1$, and identify
\(W_i\simeq W_i^*\) via the standard alternating form
\begin{equation}\label{std bilinear form} \epsilon_i(u,v)=\det(u,v),\qquad \epsilon_i(w_i^+,w_i^-)=1.\end{equation}
Then we have an isomorphism
\begin{equation}\label{identification of JB and wedge 2 W}
\bigwedge^2 W\simeq \bigwedge^2 W_1\oplus \bigwedge^2 W_2\oplus \bigwedge^2 W_3
\oplus (W_2\otimes W_3)\oplus (W_3\otimes W_1)\oplus (W_1\otimes W_2).
\end{equation}
We identify the first three summands with the split cubic
étale algebra $E=F^3$, and the last three summands with the split \(E\)-twisted composition
\[
\mathfrak C_B^E=B_1\oplus B_2\oplus B_3,
\]
where
\begin{equation}\label{Bi}
    B_1\simeq W_2\otimes W_3,\qquad
B_2\simeq W_3\otimes W_1,\qquad
B_3\simeq W_1\otimes W_2.
\end{equation}
\begin{itemize}
    \item More precisely, for each cyclic permutation \((i,j,k)\) of \((1,2,3)\), we identify 
    \[W_j\otimes W_k \simeq \Hom(W_j,W_k)\simeq M_2(F) = B_i\] 
    by sending $u\otimes v$ to $w\mapsto\epsilon_j(u,w)v$ and taking its matrix in the standard bases.
\end{itemize}
Then up to constant, the cubic norm $\mathcal{N}_{J_B}$ on \(J_B\) can be recovered by the Pfaffian on \(\bigwedge^2 W\), i.e. we can choose a suitable volume form $\omega\in \bigwedge^6 W$ such that
\begin{equation}\label{volume form} x\wedge x \wedge x = \mathcal{N}_{J_B}(x) \omega,\qquad x\in \bigwedge^2 W.\end{equation}
\begin{remark}
    The reader can immediately find that this is just a variant of the construction in \S~9 of \cite{gan-savin-howe}: the group $\bH_{J_B}\simeq \mathrm{PGSp}_6$ can be realized as the stabilizer in $\PGL(W)$ of the projective class of a nondegenerate symplectic form on $W$. The direct sum  decomposition $W= W_1\oplus W_2 \oplus W_3$ enables us to realize the dual pair $\bH_B\times \bG_E \simeq \SL_2^3/\mu_2^{\Delta} \times \Spin_8$.
\end{remark}

Let $b:W\to W^*$ be the identification specified by the form $\epsilon_1\oplus\epsilon_2\oplus\epsilon_3$. The exterior square action $g\mapsto\bigwedge^2(b^{-1}g^{-\mathsf t}b)$ then induces a central isogeny $\GL(W)\twoheadrightarrow\mathbf L_{J_B}$ with kernel $\mu_2$; thus $\mathbf L_{J_B}\simeq\GL(W)/\mu_2$. Consequently,
\[
\mathfrak{l}_{J_B}^0\simeq \mathfrak{sl}(W)\simeq \mathfrak{sl}_6.
\]
The direct sum decomposition \(W=W_1\oplus W_2\oplus W_3\) then gives a decomposition
\begin{equation} \label{sl(W)-model}
\mathfrak{l}_{J_B}^0\simeq\mathfrak{sl}(W)
\simeq \mathfrak l_E^0
\oplus\mathfrak{sl}(W_1)\oplus\mathfrak{sl}(W_2)\oplus\mathfrak{sl}(W_3)
\oplus 
\bigoplus_{i\neq j}\operatorname{Hom}(W_i,W_j),
\end{equation}
where \[\mathfrak l_E^0 = \{x=(x_1, x_2,x_3)\in F^3\mid x_1 + x_2 +x_3 = 0\}\] acts on $W= W_1 \oplus W_2\oplus W_3$ by the weight $\varepsilon_i(x):=x_i$ on the component $W_i$ ($1\leq i\leq 3$). Recall that the Freudenthal construction realizes 
\[
\mathfrak g_E =(\mathfrak{sl}_3\oplus\mathfrak l_E^0)
\oplus (V_3\otimes E)\oplus (V_3^\ast\otimes E^\ast)\simeq \mathfrak{so}_8
\]
as a subalgebra of
\[
\mathfrak g_{J_B} =(\mathfrak{sl}_3\oplus\mathfrak l_{J_B}^0)
\oplus (V_3\otimes J_B)\oplus (V_3^\ast\otimes J_B^\ast),
\]
and the centralizer 
\[
Z_{\mathfrak l_{J_B}^0}(\mathfrak l_E^0)=\mathfrak l_E^0\oplus\fh_B,
\quad \fh_B:=Z_{\fg_{J_B}}(\fg_E)
\]
gives our dual pair. Then in the current model $J_B= \bigwedge^2 W$, the decomposition \eqref{sl(W)-model} enables us to write
\[
\mathfrak h_B=
\mathfrak{sl}(W_1)\oplus\mathfrak{sl}(W_2)\oplus\mathfrak{sl}(W_3),
\]
and the triality construction provides us with the following decomposition.

\begin{proposition}
    The adjoint action of 
    \[
\mathfrak h_B\oplus\mathfrak g_E \simeq  (\mathfrak{sl}(W_1)\oplus\mathfrak{sl}(W_2)\oplus\mathfrak{sl}(W_3))\oplus\mathfrak{so}_8,
\]
on $\fg_{J_B}$ decomposes as 
\begin{equation}
    \label{Vinberg decomposition}\mathfrak g_{J_B}\simeq (\mathfrak h_B\oplus\mathfrak g_E)
\oplus(B_1\otimes \mathbb{O}_1)
\oplus(B_2\otimes \mathbb{O}_2)
\oplus(B_3\otimes \mathbb{O}_3),
\end{equation}
where $\mathbb{O}_1,\mathbb{O}_2,\mathbb{O}_3$ are the three non-isomorphic 8-dimensional irreducible representations of $\lieso_8$ (recall $B_i = W_j\otimes W_k$ as an $\fh_B$-module).
\end{proposition}

The representations $\mathbb{O}_i$ of $\fg_E\simeq \lieso_8$ are now realized in the Freudenthal Lie algebra $\fg_{J_B}$ as follows. For a permutation $(i,j,k)$ of $1,2,3$ with $j<k$, the summand $B_i\otimes \mathbb{O}_i= W_j\otimes W_k\otimes \mathbb{O}_i$ is a recombination of the four pieces
\[
\operatorname{Hom}(W_j,W_k)
\oplus (V_3\otimes B_i)
\oplus (V_3^\ast\otimes B_i^\ast)
\oplus \operatorname{Hom}(W_k,W_j).
\]
Via the identifications $W_j\simeq W_j^*$ and $W_k\simeq W_k^*$, both $\Hom(W_j,W_k),\Hom(W_k,W_j)$ can be identified with $W_j\otimes W_k$; factoring out this common tensor factor, the four-term space becomes
\[
W_j\otimes W_k\otimes
\left(F\oplus V_3\oplus V_3^\ast\oplus F^*\right),
\]
and then as $\liesl_3$-modules we have
\[
\mathbb{O}_i=F\oplus V_3\oplus V_3^\ast\oplus F^*.
\]
To distinguish them as representations of $\fg_E$, we can label the $\mathfrak{l}_E^0$-weights on each factor, which reads
\[
\mathbb{O}_i|_{\mathfrak{l}_E^0\oplus \liesl_3} \simeq F_{\varepsilon_k-\varepsilon_j}\oplus (V_3)_{\varepsilon_i} \oplus (V_3^*)_{-\varepsilon_i}\oplus F^*_{\varepsilon_j-\varepsilon_k}.
\]

Let $\{h_i,e_i,f_i\}$ be the standard $\liesl_2$-triple in $\liesl(W_i)$, so that
\[
W_i= F^2 = F w_i^+\oplus F w_i^-,
\]
is the weight decomposition for $h_i$. Let
\[
h^\Delta=h_1+h_2+h_3 \in \liesl_2^\Delta \subset \mathfrak h_B,
\]
and denote by $$\fg(h^{\Delta}, k):=\{X\in \fg_{J_B}\mid [h^\Delta,X] = kX\},\qquad k\in \ZZ$$ the $k$-th weight space of $h^\Delta$. By \eqref{Vinberg decomposition} the \(h^\Delta\)-weight decomposition of
\(\mathfrak g_{J_B}\) reads
\[
\mathfrak g_{J_B}=\fg(h^{\Delta}, -2)\oplus\fg(h^{\Delta}, 0)\oplus\fg(h^{\Delta}, 2),
\]
and the Jacobson-Morozov parabolic
\[
\mathfrak p=\fg(h^{\Delta}, 0)\oplus\fg(h^{\Delta}, 2) = \fm\oplus \fn
\]
gives an \(\rE_6\)-type Siegel parabolic of \(\mathfrak g_{J_B}\) with nilpotent radical
\[
\begin{aligned}
\mathfrak{n}=\fg(h^{\Delta}, 2)
={}& (F e_1\oplus F e_2\oplus F e_3) \\ & \oplus(F w_2^+\otimes F w_3^+\otimes \mathbb{O}_1)\oplus(F w_3^+\otimes F w_1^+\otimes \mathbb{O}_2)\oplus(F w_1^+\otimes F w_2^+\otimes \mathbb{O}_3).
\end{aligned}
\]
In terms of the coordinates $\gamma = (\gamma_1,\gamma_2,\gamma_3)$ of $\bT_H$ given in \eqref{gamma}\eqref{gammai}, the action of $\bT_H$ on $\mathfrak g(h^\Delta,2)$ can be recorded as follows.
\begin{lemma}\label{lem:siegel-torus-weights}
    The torus $T_H\simeq (F^\times)^3=E^\times $ acts on 
    \[
    F e_1\oplus F e_2\oplus F e_3\simeq F^3=E
    \]
    by $(\gamma_1^{-1}\gamma_2\gamma_3)\boxtimes( \gamma_1\gamma_2^{-1}\gamma_3)\boxtimes(\gamma_1\gamma_2\gamma_3^{-1})$, and acts on the piece $Fw_i^+\otimes Fw_j^+\otimes \mathbb{O}_k$ by $\gamma_k$.
\end{lemma}
\begin{proof}
    Since $W_i$ is the standard representation of the $i$-th $\GL_2$ in $M_E = \GL_2^3(F)^{\det}$, an element 
    \[
t=t(a_1,a_2,a_3,c):=
\left(
\begin{bmatrix}a_1& \\ &ca_1^{-1}\end{bmatrix},
\begin{bmatrix}a_2& \\ &ca_2^{-1}\end{bmatrix},
\begin{bmatrix}a_3& \\ &ca_3^{-1}\end{bmatrix}
\right)
\]
in $T_M$ acts on $e_i$ by $\alpha_i(t) = a_i^{2}c^{-1}$, and acts on the highest-weight line $Fw_i^+\otimes Fw_j^+$ by $a_i a_jc^{-1}$, which are exactly $(\gamma_j \gamma_k \gamma_i^{-1})(t)$ and $\gamma_k(t)$ by the formulae \eqref{gammai}.
\end{proof}

Let $\bP = \bM \bN$ be the corresponding Siegel parabolic of $\bG_{J_B}$ with Lie algebra $\fp = \fm\oplus \fn$ obtained above. 
We denote by $\det_{\overline{\mathfrak{n}}}$ the determinant of the adjoint action of $\bM$ on $\overline{\mathfrak{n}}$. We can now evaluate its restriction to $\bT_H\subset \bM$.

\begin{lemma}\label{lem:siegel-determinant-restriction}
We have $\det_{\overline{\mathfrak{n}}}|_{\bT_H} = (\gamma_1 \gamma_2\gamma_3)^{-9}$, so that the restriction of $|\det_{\overline{\mathfrak{n}}}|$ to $T_H$ is $\delta_{B_H}^{-9}$.
\end{lemma}

\begin{proof}
It suffices to sum all the weights of $\bT_H$ on 
\[
\mathfrak n=\fg(h^{\Delta}, 2)
=
F e_1\oplus F e_2\oplus F e_3
\oplus (Fw_2^+\otimes Fw_3^+\otimes \mathbb{O}_1)
\oplus (Fw_3^+\otimes Fw_1^+\otimes \mathbb{O}_2)
\oplus (Fw_1^+\otimes Fw_2^+\otimes \mathbb{O}_3)
\]
including multiplicities. By Lemma~\ref{lem:siegel-torus-weights}, this gives 
\[
(\alpha_1 \alpha_2 \alpha_3)\cdot (\gamma_1 \gamma_2 \gamma_3)^{8} = (\gamma_1 \gamma_2 \gamma_3)^{9},
\]
and the reciprocal is due to the $\overline{\fn}$ used in the definition of $\det_{\overline{\mathfrak{n}}}$.
\end{proof}

The triality model given in this subsection also provides us with the following result, which will be an ingredient used in the computation of the big theta.

\begin{lemma}
\label{lem:maximal-ambient-triality}
There exists an embedding (of groups)
\[
 S_3\longrightarrow
 N_{G_{J_B}}(H_B)\cap N_{G_{J_B}}(G_E),
 \qquad \tau\longmapsto\dot\tau,
\]
such that
\begin{equation}\label{eq:maximal-simultaneous-normalizer}
 \dot\tau h\dot\tau^{-1}=\tau(h),\qquad
 \dot\tau g\dot\tau^{-1}=\tau(g),
 \qquad h\in H_B,\ g\in G_E.
\end{equation}
Here the first is the $S_3$-action on $H_B=M_E/\Delta F^\times$ recalled above, and the second is the outer triality action
on $G_E$.
\end{lemma}
\begin{proof}
For $\tau\in S_3$, let $p_\tau\in\Sp(W)(F)$ be the block permutation $w_i^\pm\mapsto w_{\tau(i)}^\pm$ and put $\dot\tau=\bigwedge^2p_\tau\in\Aut(J_B)(F)\subset G_{J_B}$. Since $w_i^+\wedge w_i^-$ gives the $i$-th coordinate idempotent of $E$, the restriction of $\dot\tau$ to $G_E$ gives the pinned outer automorphism $\tau$ fixed in \S\ref{subsec:spin8-parabolics} (since we require that the pinning is compatible with this permutation). The homomorphism $S_3\longrightarrow G_{J_B}$, $\tau\longmapsto \dot{\tau}$ is injective, since it permutes the three lines $\bigwedge^2W_i\subset E$ faithfully.

Recall that a triple $(g_1,g_2,g_3)\in M_E$ with common determinant
$c$ acts on $J_B$ by
\[
 c^{-1}\bigwedge^2\operatorname{diag}(g_1,g_2,g_3).
\]
Then conjugating by $\bigwedge^2p_\tau$ replaces the triple $(g_1,g_2,g_3)$ by $(g_{\tau^{-1}(1)},g_{\tau^{-1}(2)},g_{\tau^{-1}(3)})$, and thus $\dot\tau$ acts on $H_B=M_E/\Delta F^\times$ by the usual permutation. On the other hand, in the Freudenthal realization the element $\dot\tau$ fixes $\mathfrak{sl}_3$, normalizes $\mathfrak l_E^0$ and permutes $\bigwedge^2W_i\subset E$, hence it normalizes the subgroup $G_E$. With the
compatible simple root vectors
\[
 X_{\alpha_0}=X_{12},\qquad
 X_{\alpha_i}=v_2\otimes(w_i^+\wedge w_i^-)
 \quad(1\leq i\leq3),
\]
the action of $\dot\tau$ fixes $X_{\alpha_0}$ and sends $X_{\alpha_i}$ to $X_{\alpha_{\tau(i)}}$. Thus the action of $\dot{\tau}$ on $G_E$ is the pinned triality action.
\end{proof}

\section{Representations of $M_E$}
\label{sec:representations-me}
In this section, we briefly recall some facts on the representation theory of $M_E$, of which the detail can be found in \cite{wang}. The emphasis is the explicit description of the L-packets. We first fix the notations 
\[
 \bM_E^{\#}=\GL_2^3,
 \qquad
 \bM_E=(\GL_2^3)^{\det}.
\]
There is an exact sequence
\[
 1\longrightarrow \bM_E\longrightarrow \bM_E^{\#}
 \overset{\delta}{\longrightarrow}\mathbb G_m^2\longrightarrow1,
 \qquad
 \delta(g_1,g_2,g_3)
 =\bigl(\det(g_1g_2^{-1}),\det(g_2g_3^{-1})\bigr),
\]
which remains exact on the level of $F$-points. On the dual group side, we have an exact sequence
\[
 1\longrightarrow Z'\longrightarrow \widehat{M}_E^{\#}
 \longrightarrow\widehat{M}_E\longrightarrow1,
 \qquad
 Z'=\left\{(z_1I_2,z_2I_2,z_3I_2)\mid z_1z_2z_3=1\right\}.
\]

\subsection{Unitary principal series L-packets}
\label{subsec:unitary-packets}

Let $\bm{\sigma}^{\#}\in\Irr(M_E^{\#})$, then by Tadi\'c's results in Theorem~1.2 and \S~2 of \cite{tadic}, the restriction $\bm{\sigma}^{\#}|_{M_E}$ admits a semisimple decomposition 
\[ \bm{\sigma}^{\#}|_{M_E}\simeq \bm{\sigma}_1\oplus \bm{\sigma}_2 \oplus \cdots \oplus \bm{\sigma}_m,\qquad \bm{\sigma}_i \in \Irr(M_E),\]
which is of finite length and multiplicity free. Moreover, each L-packet of $M_E$ is of the form $\{\bm{\sigma}_i\}_{i=1}^m$ for some $\bm{\sigma}^{\#}\in \Irr(M_E^{\#})$. Let $\phi^{\#}: L_F\longrightarrow \widehat{M}_E^{\#}$ be the L-parameter of $\bm{\sigma}^{\#}$, then the L-parameter of the packet $\{\bm{\sigma}_i\}$ is the composite
\[ \phi: L_F\xrightarrow{\phi^{\#}} \widehat{M}_E^{\#} \twoheadrightarrow \widehat{M}_E.\]
(We can also explicate the component group $\mathcal{S}_{\phi}$ of $\phi$ used in LLC, see \S~2 of \cite{wang}.)

Here we only prepare the needed results for the unitary principal series. Given a character $\bm{\chi}^{\#}$ (resp. $\bm{\chi}$) of $T_M^{\#}$ (resp. $T_M$), we use the simplified notations 
\[ I(\bm{\chi}^{\#}):=I_{\overline{B_M^{\#}}}^{M_E^{\#}}(\bm{\chi}^{\#}),\qquad I(\bm{\chi}):=I_{\overline{B_M}}^{M_E}(\bm{\chi})\]
Denote by 
\[
 W=W(M_E,T_M)=\langle w_1,w_2,w_3\rangle
 \simeq(\mathbb Z/2\mathbb Z)^3
\]
the Weyl group of the pair $(M_E,T_M)$, where $w_i$ is the element nontrivial only at the $i$-th place. For a subset $S\subset \{1,2,3\}$ we then write $w_S:=\prod_{i\in S}w_i$ (so that $w_{\varnothing}:=1$). 

Now let $\mu_i,\nu_i:F^\times \longrightarrow \CC^1~(1\leq i\leq 3)$ be unitary characters. We put
\[
 \bm\chi^{\#}
 =(\mu_1,\nu_1;\mu_2,\nu_2;\mu_3,\nu_3): T_M^{\#}\longrightarrow \CC^1,
\]
with $\bm{\chi}:=\bm{\chi}^{\#}|_{T_M}$ its restriction to $T_M$. In this context we first write $\xi_i:=\mu_i\nu_i^{-1}$, and define 
\begin{equation}\label{R-group for chi}
 W_{\bm\chi}:=\operatorname{Stab}_W(\bm\chi),
 \qquad
 W_{\bm\chi}^0:=\langle w_i\mid 1\leq i\leq 3,~\xi_i=\mathbf1\rangle,
 \qquad
 R_{\bm\chi}:=W_{\bm\chi}/W_{\bm\chi}^0.
\end{equation}
In Proposition~2.1 of \cite{wang} we have computed 
\begin{equation}
    \label{formula of W chi} W_{\bm{\chi}}=\{w_S\mid \xi_i^2 = \mathbf{1}\text{ for }i\in S \text{ and }\prod_{i\in S}\xi_i = \mathbf{1}\}.
\end{equation}
Using the fixed nontrivial additive character $\psi: F\longrightarrow \CC^1$, put
\[
 \psi_{\overline{U}}: \overline{U_M}\longrightarrow \CC^1,\qquad \overline u(x_1,x_2,x_3)\longmapsto \psi(x_1+x_2+x_3).
\]
We use the Whittaker datum 
\[\mathfrak{w}_M:=(\overline{U_M},\psi_{\overline{U}})\]
for the labeling of our packets. By the theory of R-groups (see \S~2 of \cite{wang} for detail), there is a canonical bijection from $\Irr(R_{\bm{\chi}})$ to the set of constituents of the unitary principal series $I(\bm{\chi})$, which maps the trivial character $\mathbf{1}$ (of $R_{\bm{\chi}}$) to the unique $\mathfrak{w}_M$-generic constituent of $I(\bm{\chi})$. We then denote the decomposition of $I(\bm{\chi})$ by 
  \[ I(\bm{\chi}) = \bigoplus_{\kappa\in \Irr(R_{\bm{\chi}})} \bm{\sigma}_{\kappa},\]
  so that $\bm{\sigma}_{\bm{1}}$ is the unique $\mathfrak{w}_M$-generic member. 

\begin{remark}
    Here $\mathfrak{w}_M$ is by definition the $M_E$-conjugacy class of the pair $(\overline{U_M},\psi_{\overline{U}})$, and it is also given by $\mathfrak{w}_M = (U_M,\psi_{U})$, where 
\[\psi_U: U_M \longrightarrow \CC^1,\qquad u(x_1,x_2,x_3)\longmapsto \psi(x_1+x_2+x_3).\]
We also note that since $\bm{\chi}$ is unitary, $I(\bm{\chi})$ is isomorphic to $I_{B_M}^{M_E}(\bm{\chi})$. Thus everything matches the upper triangular convention in \cite{wang}. 
\end{remark}

  In \S~2 of \cite{wang} we have computed that 
\begin{itemize}
    \item if the central character of $I(\bm{\chi})$ is trivial on $\Delta F^\times$, or equivalently $\bm{\chi}|_{\Delta F^\times} = \mathbf{1}$ (i.e. $\prod_{i=1}^3\mu_i \nu_i = \mathbf{1}$, see \eqref{descent condition}), then each $\bm{\sigma}_{\kappa}$ is self-dual, and the R-group $R_{\bm{\chi}}$ is of order 1,2 or 4.
\end{itemize}
In this case, we have the following explicit classification when $|R_{\bm{\chi}}|>1$.

  \begin{proposition}
\label{prop:unitary-packet-classification}
    Notations and settings as above, and assume $\bm{\chi}|_{\Delta F^\times } = \mathbf{1}$.
    \begin{itemize}
        \item If $|R_{\bm{\chi}}|=4$, then $\xi_1=\xi_2=\xi_3=\xi$ for some nontrivial quadratic character $\xi$, and 
        \[
  R_{\bm\chi}
  =\{1,w_{12},w_{23},w_{13}\}
  \simeq(\mathbb Z/2\mathbb Z)^2.
 \]
 \item If $|R_{\bm{\chi}}|=2$, then we have two cases. 
\begin{enumerate}
    \item There is a nontrivial quadratic character $\xi$ such that up to permutation $\xi_1 = \xi_2 = \xi$ but $\xi_3\neq \xi$. We call this the order 2, type I case.
    \item The three characters $\xi_1,\xi_2,\xi_3$ are distinct from each other and all of order 2, with $\xi_1\xi_2\xi_3 = \mathbf{1}$. We call this the order 2, type II case.
 \end{enumerate}
    \end{itemize}
  \end{proposition}

\subsection{The trilinear distinction and $S_3$-action}
\label{subsec:trilinear-triality}

The pinned triality action of $S_3$ on $\bG_E$ (\S\ref{subsec:spin8-parabolics}) permutes the three factors of $\bM_E\simeq(\GL_2^3)^{\det}$ by 
\[
 \tau(g_1,g_2,g_3)
 :=(g_{\tau^{-1}(1)},g_{\tau^{-1}(2)},g_{\tau^{-1}(3)}),\qquad \tau \in S_3.
\]
Then the $S_3$ action on the group $G_E$ (resp. $M_E$) of $F$-points induces an action on smooth representations of $G_E$ (resp. $M_E$) by 
\[ {}^\tau\! \pi(g):=\pi(\tau^{-1}g)\qquad (\text{resp. }{}^\tau\bm{\sigma}(m):=\bm{\sigma}(\tau^{-1}m))\]
where $\pi$ (resp. $\bm{\sigma}$) is a representation of $G_E$ (resp. $M_E$) and $g\in G_E$ (resp. $m\in M_E$). It is clear that this $S_3$ action on representations commutes with contragredient, i.e. ${}^\tau\!(\pi^\vee)\simeq ({}^\tau\! \pi)^{\vee}$. Also note that for a representation $\bm{\sigma}$ of $M_E$, we have 
\[
 {}^\tau\!\left( I_{P_E}^{G_E}(\bm{\sigma})\right)
 \simeq I_{\tau(P_E)}^{G_E}({}^\tau\bm{\sigma}),
\]
since the action on $M_E$ is restricted from that on $G_E$. In the case of unitary principal series, we can easily check that 
\begin{itemize}
    \item 
the L-packet $\{\bm{\sigma}_{\kappa}\}_{\kappa\in \Irr(R_{\bm{\chi}})}$ is $S_3$-stable if $|R_{\bm{\chi}}|=4$.
\end{itemize}
If $|R_{\bm{\chi}}|=4$, then $S_3$ also acts naturally on 
\[ R_{\bm{\chi}} = \{1, w_{12}, w_{23},w_{13}\}\qquad \text{and}\qquad \Irr(R_{\bm{\chi}})\]
by permutation, i.e. 
\begin{equation}\label{eq:order-four-s3-action}
 \tau(w_{ij})=w_{\tau(i)\tau(j)},
 \qquad
 \tau(\kappa)(r):=\kappa(\tau^{-1}(r))
\end{equation}
for $\tau\in S_3$, $1\leq i<j\leq 3$ and $\kappa\in \Irr(R_{\bm{\chi}})$. Then we have the following natural result \cite[Proposition 3.2]{wang}.
\begin{lemma}\label{prop:order-four-source-triality}
For $|R_{\bm\chi}|=4$, one has
\[
 {}^\tau\!(\bm{\sigma}_\kappa)\simeq\bm{\sigma}_{\tau(\kappa)},
 \qquad
 \tau\in S_3,
 \quad \kappa\in\Irr(R_{\bm\chi}).
\]
\end{lemma}

Finally we recall the $\GL_2^{\Delta}(F)$-distinction result for these unitary principal series L-packets \cite[\S 3]{wang}. 
\begin{theorem}
\label{thm:trilinear-distinguished-member}
    Notations as above.
    \begin{enumerate}
        \item In the order 4 case, the $\GL_2^{\Delta}(F)$-distinguished member is $\bm{\sigma}_{\bm{1}}$. 
        \item In the order 2, type I case, up to permutation suppose $\xi_1 = \xi_2 = \xi$ and $\xi_3 \neq \xi$, then the $\GL_2^{\Delta}(F)$-distinguished member is $\bm{\sigma}_{\xi(-1)}$.
        \item In the order 2, type II case, we put 
        \[ s:= \prod_{i=1}^3 \varepsilon(\frac{1}{2}, \xi_i,\psi)\in \{\pm 1\},\]
        then the $\GL_2^{\Delta}(F)$-distinguished member is $\bm{\sigma}_{s}$.
    \end{enumerate}
\end{theorem}

\section{Jacquet modules and period comparison}
\label{sec:jacquet-modules}
In this section, we prepare needed results of Jacquet modules, and establish the local period comparison between $(\bG_E,\rG_2)$ and the (``standard") Whittaker period of $\bH_B$.

\subsection{The Magaard-Savin filtration}
\label{subsec:magaard-savin}
Let $\Pi$ be the minimal representation of $G_{J_B}$. Recall that we have fixed a nontrivial additive character $\psi:F\longrightarrow\CC^\times$. Now let $P = MN$ be a Siegel parabolic of $G_{J_B}$ with $\overline{P} = M\overline{N}$ its opposite. Under the identifications \(N\simeq J_{\mathbb O}\) and \(\overline N\simeq J_{\mathbb O}^*\), we denote by 
$$\langle -, - \rangle: N\times \overline{N}\longrightarrow F$$
the pairing transported from the trace form $(X,Y)_{J_{\mathbb{O}}} = \mathrm{Tr}(X\circ Y)$ on $J_{\mathbb O}\times J_{\mathbb O}$ (see \S\ref{subsec:freudenthal-magic-square} and also \cite[\S\S~A.4--A.5]{gan-savin-triality}), and let 
 \[\Omega=\{X\in J_{\mathbb O}:X\ne0,\ X^\#=0\}\]
  be the rank-one orbit, i.e. the minimal nontrivial orbit for the adjoint action of $M$ on $N\simeq J_{\mathbb{O}}$.

\begin{theorem}[Magaard-Savin]
\label{thm:magaard-savin-filtration}
 The minimal representation $\Pi$ of $G_{J_B}$ has a $\overline{P}$-module filtration
$$ 0 \longrightarrow C_c^\infty(\Omega)\otimes|\det_{\overline{\mathfrak{n}}} |^{2/9} \longrightarrow \Pi \longrightarrow \Pi_{\overline{N}} \longrightarrow 0. $$
\begin{enumerate}
\item The action of $\overline{P}$ on the module $C_c^\infty(\Omega)$ is given by: for $f \in C_c^\infty(\Omega)$,
\begin{align*}
\overline n\cdot f(x) &= \psi(\langle x, \overline{n} \rangle) f(x), \quad \overline{n} \in \overline{N}, \\
m\cdot f(x) &= f(m^{-1} x m), \quad m \in M.
\end{align*}
\item We have
$$ \Pi_{\overline{N}} \simeq \Pi(M) \otimes |\det_{\overline{\mathfrak{n}}}|^{1/9} \oplus |\det_{\overline{\mathfrak{n}}}|^{2/9}, $$
where $\Pi(M)$ is the minimal representation of $M$ (with trivial action of the center).
\end{enumerate}
\end{theorem}

Here we separate the character twist \(|\det_{\overline{\mathfrak{n}}}|^{2/9}\) from the space
\(C_c^\infty(\Omega)\) in the statement of the above result. Throughout this paper,
the \(M\)-action on \(C_c^\infty(\Omega)\) will always be the standard one
\[
m\cdot f(x)=f(m^{-1}xm),\qquad m\in M,
\]
and the actual subrepresentation of \(\Pi\) is $C_c^\infty(\Omega)\otimes |\det_{\overline{\mathfrak{n}}}|^{2/9}$. Note that the restriction of
\(|\det_{\overline{\mathfrak{n}}}|^{2/9}\) to \(T_H\simeq E^\times\) is \(|\mathcal{N}_E|^{-2}\).

\begin{remark}
In \cite{magaard-savin}\cite{gan-savin-triality}, this character twist is  incorporated directly into the
\(M\)-action on \(C_c^\infty(\Omega)\). We keep it separated here in order to make later restrictions to subgroups
of \(M\), especially to \(T_H\times G_E\), more transparent. 
\end{remark}

\subsection{Orbits in $\Omega^\perp$ and strata of $C_c^\infty(\Omega^\perp)$}
\label{subsec:orbit-strata}
Recall the subset
\[
\Omega^\perp:=\{x=(0,v)\in E \oplus \mathfrak{C}_{\mathbb{O}}^E\mid v\neq 0\text{ and }x^\#:=(-Q(v),\beta(v))=0\}
\]
of our minimal orbit $\Omega$ is the set of rank 1 elements perpendicular to $E$. For convenience, we identify $\Omega^\perp$ as a subset of $\mathfrak{C}_{\mathbb{O}}^E$ and write $x=(0,v)$ simply as $v\in \Omega^\perp$. In our split case, $E=F^3$ and for $v = (v_1, v_2, v_3) \in \mathfrak{C}_{\mathbb{O}}^E$, the condition $v\in \Omega^\perp$ means $v\neq 0$ and 
\begin{equation}\label{rank 1 minimal orbit condition}
\mathcal{N}_{\mathbb O}(v_i)=0~~(1\leq i\leq 3),\qquad
v_3v_2=v_1v_3=v_2v_1=0.
\end{equation}
Restricting the $M$-action on $\Omega$ along the commuting multiplication map $T_H\times G_E\longrightarrow M$, the subset $\Omega^\perp$ is $T_H\times G_E$-stable, hence $C_c^\infty(\Omega^\perp)$ has a $T_H\times G_E$-module structure.

Recall that we have the opposite Siegel parabolic
\(\overline{P}\)-module
\(C_c^\infty(\Omega)\otimes|\det_{\overline{\mathfrak{n}}}|^{2/9}\) used in the
Magaard--Savin filtration, and our convention is that the \(M\)-module
structure on \(C_c^\infty(\Omega)\) has no determinant twist (see the
remark above).
\begin{lemma}[Gan--Savin]\label{Jacquet module minimal orbit gan-savin 17.5}
The restriction map induces an isomorphism (see \S~17.5 in \cite{gan-savin-triality})
\[
C_c^\infty(\Omega)_{\overline{U_H}}
\xrightarrow{\ \sim\ }C_c^\infty(\Omega^\perp).
\]
The left side inherits an action of
$N_M(\overline{U_H})$. Restriction along the commuting multiplication map
$T_H\times G_E\longrightarrow N_M(\overline{U_H})$ gives the natural
$T_H\times G_E$-action described above.
\end{lemma}

 To understand the $T_H\times G_E$-module structure of $C_c^\infty(\Omega^\perp)$, we have to clarify the $T_H\times G_E$-orbits in $\Omega^\perp$. For $v=(v_1,v_2,v_3)\in \mathfrak C_{\mathbb{O}}^E$, we introduce the ``support''
\[
\mathrm{supp}(v):= \{1\leq i\leq 3\mid v_i\neq 0\}\subset \{1,2,3\}
\]
of $v$, and for each non-empty subset $S\subset \{1,2,3\}$ set
\[
\Omega^\perp_S :=\{v\in \Omega^\perp\mid \mathrm{supp}(v)=S\}.
\]
In fact the map \(v\mapsto(Fv_i)_{i\in S}\) makes \(\Omega_S^\perp\) an \((F^\times)^S\)-torsor over the ``Tits flag variety" \(\cF_S\), which we now briefly recall.

For a non-empty subset $S\subset \{1,2,3\}$, let $\bP_S$ be the standard parabolic of $\bG_E$ corresponding to the subset 
\[\{\alpha_0\}\cup \{\alpha_i \mid i\notin S\}\]
of simple roots (i.e. the roots ``appearing'' in the Levi quotient of $\bP_S$). We define
\[
\cF_S:=\{(\ell_i)_{i\in S}\mid{}\ell_i\subset\mathbb O\text{ an isotropic line, }\ell_j\ell_i=0\text{ for }(i,j)\in\{(1,2),(2,3),(3,1)\}\cap(S\times S)\},
\]
where the order of these $i,j$ follows that of \eqref{rank 1 minimal orbit condition}. Then the following result is part of Tits' triality model for $\mathrm{D}_4$-flag varieties, reformulated in \cite{weissman-d4} (see also \S~A.3 in \cite{gan-savin-triality}). 

\begin{proposition}[Tits, Weissman]
\label{prop:tits-orbits}
    The natural action of $G_E$ on $\cF_S$ induces a bijection 
    \[ G_E/P_S\overset{\sim}{\longrightarrow} \cF_S,\]
    after choosing a suitable base point with stabilizer $P_S$. 
\end{proposition}

\begin{remark}
    More precisely, the quotient scheme $\bG_E/\bP_S$ is isomorphic to the associated scheme $\cF_S^{\mathrm{sch}}$ of the Tits flag variety. Since $\bG_E$ is a simply connected $p$-adic group, the $H^1(F,-)$ of its parabolics vanish, and we state the result directly for $F$-points.
\end{remark}

We can easily paraphrase this result to our context. We first have the natural surjection
\[\Omega_S^{\perp}\longrightarrow \cF_S,\qquad v = (v_i)_i \longmapsto (Fv_i)_{i\in S}.\]
Choose a base point $v_S^{\circ}=(v_{S,1}^{\circ},v_{S,2}^{\circ},v_{S,3}^{\circ})\in \Omega_S^{\perp}$ so that the stabilizer of the element $(Fv_{S,i}^{\circ})_{i\in S}\in \cF_S$ in $G_E$ is $P_S$. For $i\in S$, we define a character $\alpha_{S,i}: P_S\longrightarrow F^\times$ by 
\[ p\cdot v_{S,i}^{\circ}= \alpha_{S,i}(p)v_{S,i}^{\circ},\]
and set 
\begin{equation}\label{definition of alpha S}
\alpha_S: P_S\longrightarrow F_S^\times=\prod_{i\in S}F^\times \subset (F^\times)^3,\qquad p\longmapsto (\alpha_{S,i}(p))_{i\in S}.
\end{equation}
We also set 
\begin{equation}\label{definition of beta S}
\beta_S:T_H\xrightarrow[\sim]{\gamma} (F^\times)^3\longrightarrow F_S^\times,
\end{equation}
where the second arrow is the natural projection. Then the action of $T_H\times G_E$ on $\Omega_S^{\perp}\subset \mathfrak{C}_{\mathbb{O}}^E$ reads
\[
(t,g)\cdot(v_i)_{i\in S}
=\bigl(\beta_{S,i}(t)\,g(v_i)\bigr)_{i\in S},\qquad (v_i)_{i\in S}\in \Omega_S^{\perp},~(t,g)\in T_H\times G_E,
\]
and the stabilizer of $v_S^{\circ}$ in $T_H\times G_E$ is given by 
\begin{equation}
    \label{definition of R S} R_S:=\mathrm{Stab}_{T_H\times G_E}(v_S^{\circ}) = \{(t,p)\in T_H\times P_S\mid \beta_S(t)\alpha_S(p)=1\}.
\end{equation}

\begin{proposition}\label{Ccinfty(Omega S perp) as TH x GE module}
For a non-empty subset \(S\subset\{1,2,3\}\), we have a $T_H\times G_E$-module isomorphism
\[
C_c^\infty(\Omega_S^\perp)
\simeq
\mathrm{ind}_{R_S}^{T_H\times G_E}(\mathbf1
)\simeq
\operatorname{Ind}_{P_S}^{G_E} C_c^\infty(F_S^\times),
\]
where the $T_H\times P_S$-module structure on $C_c^\infty(F_S^\times)$ is specified by 
\[
(p\varphi)(a)=\varphi(\alpha_S(p)^{-1}a),\qquad 
(t\varphi)(a)=\varphi(\beta_S(t)^{-1}a)
\]
for $p\in P_S$, $t\in T_H$, $\varphi \in C_c^\infty(F_S^\times)$ and $a\in F_S^\times$.
\end{proposition}

\begin{proof}
    From the orbit result $\Omega_S^{\perp}\simeq (T_H\times G_E)/R_S$ we get the isomorphism $C_c^\infty(\Omega_S^\perp)\simeq \mathrm{ind}_{R_S}^{T_H\times G_E}(\mathbf{1})$. Now we have a $T_H\times P_S$-module isomorphism $\mathrm{ind}_{R_S}^{T_H\times P_S}(\mathbf{1})\simeq C_c^\infty(F_S^\times)$, with the action of $T_H\times P_S$ on $C_c^\infty(F_S^\times)$ is specified above, hence the statement.
\end{proof}

We then get a $T_H\times G_E$-module filtration
for \(C_c^\infty(\Omega^\perp)\). For $r\in \{1,2,3\}$, put
\[
\Omega_{\geq r}^\perp
:=
\{v\in \Omega^\perp\mid |\operatorname{supp}(v)|\geq r\}=
\coprod_{\substack{\varnothing\neq S\subset \{1,2,3\}\\ |S|\geq r}}
\Omega_S^\perp.
\]
Each \(\Omega_{\geq r}^\perp\)
is an open \(T_H\times G_E\)-stable subset of \(\Omega^\perp\), thus we get
a \(T_H\times G_E\)-module filtration 
\[
\{0\}=:C_c^\infty(\Omega_{\geq4}^\perp)
\subset
C_c^\infty(\Omega_{\geq 3}^\perp)
\subset
C_c^\infty(\Omega_{\geq 2}^\perp)
\subset
C_c^\infty(\Omega_{\geq 1}^\perp)
=
C_c^\infty(\Omega^\perp),
\]
where the inclusion morphisms are extension by zero. We thus have
\(T_H\times G_E\)-module isomorphisms
\[
C_c^\infty(\Omega_{\geq r}^\perp)/
C_c^\infty(\Omega_{\geq r+1}^\perp)
\simeq
\bigoplus_{|S|=r} C_c^\infty(\Omega_S^\perp)\simeq \bigoplus_{|S|=r}\mathrm{Ind}_{P_S}^{G_E}C_c^\infty(F_S^{\times}),\qquad 1\leq r\leq 3
\]
for these subquotients. 

\subsection{Twisted Jacquet module}
\label{subsec:twisted-jacquet}

\begin{lemma}\label{lem:lower-root-compatibility}
We have
\begin{equation}\label{eq:lower-root-compatibility}
\bigl[\Pi(\overline u)f\bigr](1_E,x)=\psi_{\overline{U}}(\overline{u})f(1_E,x),
\qquad f\in C_c^\infty(\Omega),~\overline{u}\in \overline{U_H},\ (1_E,x)\in\Omega.
\end{equation}
\end{lemma}

\begin{proof}
   Recall that $N,\overline{N}$ are identified with the Jordan algebra $J_{\mathbb{O}}$ so that the Killing form $N\times \overline{N}\longrightarrow F$ is realized as the trace pairing 
    $$J_{\mathbb{O}}\times J_{\mathbb{O}}\ni (X,Y)\longmapsto \mathrm{Tr}(X\circ Y) \in F.$$
    Moreover, under this identification $U_H\subset N$ or $\overline{U_H}\subset \overline{N}$ is the (split) cubic subalgebra $E\subset J_{\mathbb{O}}$, and the restriction of $\mathrm{Tr}$ to $E$ is just the cubic trace $\mathcal{T}_E$. Since the decomposition $J_{\mathbb{O}} = E \oplus \mathfrak{C}_{\mathbb{O}}^E$ is orthogonal with respect to the above trace pairing, we get 
    \begin{equation}\label{Pi(bar u) on general Omega} 
        \bigl[\Pi(\overline u(y))f\bigr](e,x)=\psi(\mathcal{T}_E(ey))f(e,x),\qquad y\in E,~f\in C_c^\infty(\Omega),\ (e,x)\in\Omega.
\end{equation}
Taking $e$ to be $1_E = (1,1,1)$ and recall $\psi_{\overline{U}}(\overline{u}(y_1,y_2,y_3)):=\psi(y_1+y_2+y_3)$, we get the claim.
\end{proof}

Now we take $(\overline{U_H},\psi_{\overline{U}})$-coinvariants along the exact sequence
\[
0\rightarrow C_c^\infty(\Omega)\otimes |\det_{\overline{\mathfrak{n}}}|^{2/9}\rightarrow \Pi\rightarrow \Pi_{\overline{N}}\rightarrow 0.
\]
From $\overline{U_H}\subset \overline{N}$ and the fact that $\psi_{\overline{U}}$ is nontrivial, we get $(\Pi_{\overline N})_{\overline{U_H},\psi_{\overline{U}}}=0$, and hence an isomorphism
\begin{equation}\label{twisted Jacquet module isomorphism}
\Pi_{\overline{U_H},\psi_{\overline{U}}}\simeq C_c^\infty(\Omega)_{\overline{U_H},\psi_{\overline{U}}}
\end{equation}
of $G_E$-modules. To understand $C_c^\infty(\Omega)_{\overline{U_H},\psi_{\overline{U}}}$, we put
\[
    \Omega_\psi
    :=
    \{(e,x)\in \Omega\subset E\oplus \mathfrak C_{\mathbb O}^E
        \mid e=1_E\}.
\]
By the formula
\[
    (e,x)^\#=(e^\#-Q(x),\beta(x)-ex),
\]
we have
\[
    \Omega_\psi
    =
    \{(1_E,x)\mid Q(x)=1_E,\ \beta(x)=x\},
\]
so that $(1_E,1_{\mathfrak{C}})\in \Omega_\psi$. Let us denote by
\[
    \operatorname{res}_\psi:C_c^\infty(\Omega)\longrightarrow
    C_c^\infty(\Omega_\psi)
\]
the restriction morphism.

\begin{lemma}\label{lem:whittaker-fiber-restriction}
The restriction morphism \(\operatorname{res}_\psi\) induces an isomorphism
\[
    C_c^\infty(\Omega)_{\overline{U_H},\psi_{\overline{U}}}
    \xrightarrow{\ \sim\ }
    C_c^\infty(\Omega_\psi)
\]
of \(G_E\)-modules.
\end{lemma}

\begin{proof}
Denote by
\[
p_1:\Omega\subset E\oplus \mathfrak{C}_{\mathbb{O}}^E\longrightarrow E,\qquad (e,x)\mapsto e
\]
the projection onto the \(E\)-coordinate, so that \(\Omega_\psi=p_1^{-1}(1_E)\). For $e\in E$, \eqref{Pi(bar u) on general Omega} shows that $\overline{U_H}$ acts on $p_1^{-1}(e)$ by the character $\overline u(y)\longmapsto\psi(\mathcal{T}_E(ey))$, $y\in E$. Since the bilinear form $(x,y)\longmapsto \mathcal{T}_E(xy)$ is nondegenerate, the above character equals $\psi_{\overline{U}}$ if and only if $e=1_E$, hence $\operatorname{res}_\psi:C_c^\infty(\Omega)\longrightarrow C_c^\infty(\Omega_\psi)$ factors through the $(\overline{U_H},\psi_{\overline{U}})$-coinvariants. 

The restriction $\mathrm{res}_\psi$ is surjective since \(\Omega_\psi\) is a closed subset of \(\Omega\), and one then uses the compact open subgroup argument in the proof of Lemma 2.2 in \cite{magaard-savin} to conclude the isomorphism.
\end{proof}

\begin{lemma} \label{Omega psi and G2 GE}
The action of \(G_E\) on \(\Omega_\psi\) is transitive.  More precisely, choosing the base point $(1_E,1_{\mathfrak{C}_{\mathbb{O}}})\in \Omega_\psi$ gives an isomorphism 
\[
G_2\backslash \Spin_8\simeq \Aut(\mathbb{O})^\Delta\backslash \Aut_E(\mathfrak{C}_{\mathbb{O}}^E)\xrightarrow{\sim }\Omega_\psi ,\qquad \overline{g}\mapsto g^{-1}\cdot (1_E,1_{\mathfrak{C}_{\mathbb{O}}})
\]
of \(G_E\)-homogeneous spaces, hence a $G_E$-module isomorphism 
\[
C_c^\infty(\Omega_\psi)\simeq C_c^\infty(\rG_2\backslash G_E) = \mathrm{ind}_{\rG_2}^{G_E}(\mathbf{1}).
\]
\end{lemma}

\begin{proof}
   The transitivity is a quite general result for triality construction, as explained in \cite{alsaody-gille}. More precisely, for any composition algebra $C$, the group scheme $\bH_C=\Aut_E(\mathfrak{C}_C^E)$ acts on $\mathfrak{C}_C^E$, and the scheme theoretic orbit of $(1_E,1_{\mathfrak{C}})$ is exactly 
    \[
    \{x\in \mathfrak{C}_C^E\mid Q(x) = 1_E,\beta(x) =x\}
    \]
   by Theorem 4.1 (2) of \cite{alsaody-gille}. In our case $C=\mathbb{O}$ and both $\Aut(\mathbb{O})\simeq \rG_2$,  $\Aut_E(\mathfrak{C}_{\mathbb{O}}^E)\simeq \Spin_8$ are simply connected, thus the transitivity is preserved on the level of $F$-points. The stabilizer of $(1_E,1_{\mathfrak{C}})$ in $\Aut_E(\mathfrak{C}_{\mathbb{O}}^E)$ is exactly $\Aut(\mathbb{O})$ by Theorem~4.1(1) of \cite{alsaody-gille}, hence $\rG_2\backslash G_E\simeq \Omega_\psi$. The rest of the statement is then routine.
\end{proof}

Combining the isomorphism \eqref{twisted Jacquet module isomorphism} with the previous two Lemmas, we get the following.

\begin{proposition} \label{twisted jacquet module G2 GE}
    We have a $G_E$-module isomorphism
    \[\Pi_{\overline{U_H},\psi_{\overline{U}}}\simeq \mathrm{ind}_{\rG_2}^{G_E}(\mathbf{1}).\]
\end{proposition}

The above computation explains why the Whittaker datum $\mathfrak{w}_M = (\overline{U_H}, \psi_{\overline{U}})$ is the correct one for comparison between the $\rG_2$-period for $G_E$ and the Whittaker period for $H_B$. We restrict the $M$-action on $\Omega$ to $T_H\times G_E$, and the decomposition $N\simeq J_{\mathbb{O}} = E\oplus \mathfrak{C}_{\mathbb{O}}^E$ realizes the $T_H$-action (resp. $G_E$-action) on the direct summand $E$ (resp. $\mathfrak{C}_{\mathbb{O}}^E$). Now the correct base point in $J_{\mathbb{O}}$ for the realization of the $G_E$-homogeneous space $\rG_2(F)\backslash G_E$ is $(1_E,1_{\mathfrak{C}_{\mathbb{O}}^E})$ by Lemma~\ref{Omega psi and G2 GE}, and Lemma~\ref{lem:lower-root-compatibility} then indicates that we should take coinvariants along $\mathfrak{w}_M = (\overline{U_H}, \psi_{\overline{U}})$.

\subsection{Local period comparison}
\label{subsec:period-comparison}
Let $\cG$ be a $p$-adic reductive group with a fixed minimal representation $\Pi$, and let $H\times G\longrightarrow \cG$ be a reductive dual pair.
Recall that for $\sigma\in \Irr(H)$, the big theta lift is defined to be the $H$-coinvariant $\Theta(\sigma):=(\Pi\otimes \sigma^\vee)_H$, so that there is a natural $H\times G$-equivariant surjection
\[ \Pi\longrightarrow \sigma\boxtimes \Theta(\sigma)\]
onto the maximal $\sigma$-isotypic quotient of $\Pi$. The small theta lift $\theta(\sigma)$ is then defined to be the cosocle of $\Theta(\sigma)$ as a representation of $G$, i.e. the maximal semisimple quotient of $\Theta(\sigma)$. Note that the coinvariant definition of $\Theta(\sigma)$ and thus $\theta(\sigma)$ works equally well for a smooth admissible representation $\sigma$ of $H$, and we shall use them for a general admissible $\sigma$.

Let $U\subset G$ be a unipotent subgroup, and $\Psi:U\longrightarrow \CC^\times$ be a smooth character, with the stabilizer
  \[
  S=\mathrm{Stab}_G(U,\Psi) :=\{ s\in G\mid sUs^{-1}=U,~\Psi(sus^{-1})=\Psi(u)\text{ for all }u\in U\}.
  \]
  The following is the Lemma 2.8 of \cite{karasiewicz-savin}, stated for an irreducible $\sigma\in \Irr(H)$.

\begin{lemma}[Karasiewicz-Savin]\label{lem:karasiewicz-savin-period-comparison}
  Let $\sigma$ be a smooth admissible representation of $H$. Then there is an $S$-equivariant isomorphism
\begin{equation}\label{karasiewicz-savin lemma general} [\Theta(\sigma)_{U,\Psi}]^*\simeq \Hom_H(\Pi_{U,\Psi},\sigma)\end{equation}
of vector spaces, where $S$ acts on $\Hom_H(\Pi_{U,\Psi},\sigma)$ by 
\[(sf)(v):=f(s^{-1}v),\qquad s\in S,~f\in \Hom_H(\Pi_{U,\Psi},\sigma),~v\in \Pi_{U,\Psi}.\]
In particular, taking $U=\{1\}$ with $S=G$, we get a $G$-module isomorphism 
\begin{equation}\label{karasiewicz-savin lemma U=1}\Theta(\sigma)^* \simeq \Hom_H(\Pi,\sigma).\end{equation}
\end{lemma}

\begin{proof}
  The proof is exactly the same as \cite{karasiewicz-savin}, and the only thing to note is that $(\sigma^\vee)^{\vee}\simeq \sigma$ holds for any admissible $\sigma$. By definition $\Theta(\sigma)\simeq (\Pi\otimes \sigma^\vee)_H$ as $G$-modules. Taking $(U,\Psi)$-coinvariants and using the commutativity of the dual pair $H\times G$, we have 
  \[\Theta(\sigma)_{U,\Psi}\simeq [(\Pi\otimes \sigma^\vee)_H]_{U,\Psi}\simeq (\Pi_{U,\Psi}\otimes \sigma^\vee)_H\]
  as $S$-modules. Taking $\Hom(-,\CC)$ and applying the $\otimes$-$\Hom$ adjunction, we get an $S$-module isomorphism 
  \[ [\Theta(\sigma)_{U,\Psi}]^*\simeq \Hom((\Pi_{U,\Psi}\otimes \sigma^\vee)_H,\CC)\simeq \Hom_H(\Pi_{U,\Psi},(\sigma^\vee)^*).\]
  Since $\Pi_{U,\Psi}$ is smooth, the last Hom-space is isomorphic to $\Hom_H(\Pi_{U,\Psi},(\sigma^\vee)^\vee)$. Now the canonical isomorphism $(\sigma^\vee)^{\vee}\simeq \sigma$ holds for any admissible $\sigma$, hence the claim.
\end{proof}

Now we go back to our dual pair 
\[ \bH_B\times \bG_E \longrightarrow \bG_{J_B}.\]
Based on Proposition~\ref{twisted jacquet module G2 GE}, applying the preceding lemma to $(U,\Psi)=(\overline{U_H},\psi_{\overline{U}})$ gives the following comparison between the local $\rG_2$-period on $G_E$ and the Whittaker period on $H_B$.

\begin{theorem}
\label{thm:local-period-comparison}
    For $\pi\in\Irr(G_E)$, we have an isomorphism
    \[
    \Hom_{\overline{U_H}}(\Theta(\pi),\psi_{\overline{U}})\simeq \Hom_{\rG_2}(\pi^\vee,\mathbf{1}).
    \]
\end{theorem}

\begin{proof}
    By Karasiewicz-Savin's Lemma~\ref{lem:karasiewicz-savin-period-comparison} and Proposition~\ref{twisted jacquet module G2 GE}, we get  
    \[
    \left[\Theta(\pi)_{\overline{U_H},\psi_{\overline{U}}}\right]^* \simeq \Hom_{G_E}(\Pi_{\overline{U_H},\psi_{\overline{U}}},\pi)\simeq \Hom_{G_E}(\mathrm{ind}_{\rG_2}^{G_E}(\mathbf{1}),\pi).
    \]
   The last Hom-space is canonically isomorphic to $\Hom_{\rG_2}(\pi^\vee,\mathbf{1})$.
\end{proof}

So far we do not have further results on big theta or Howe duality, but the following corollary is immediate.

\begin{corollary}\label{cor:generic-theta-g2-distinction}
    Let $\bm{\sigma}\in \Irr(H_B)$ and suppose $\Theta(\bm{\sigma})\neq 0$. Let $\pi \in \Irr(G_E)$ be an irreducible quotient of the big theta $\Theta(\bm{\sigma})$. Then we have
    \[
    \Hom_{\overline{U_H}}(\bm{\sigma},\psi_{\overline{U}})\neq 0\Longrightarrow \Hom_{\rG_2}(\pi^\vee,\mathbf{1})\neq 0.
    \]
\end{corollary}

\begin{proof}
    Let $\varphi: \Theta(\bm{\sigma})\twoheadrightarrow \pi$ be the quotient map. From the adjunction isomorphism
    \[\Hom_{G_E}(\Theta(\bm{\sigma}),\pi)\simeq \Hom_{G_E\times H_B}(\Pi, \pi\boxtimes \bm{\sigma})\simeq \Hom_{H_B}(\Theta(\pi),\bm{\sigma})\]
    for big theta, we get a nonzero $H_B$-morphism $\varphi^\natural: \Theta(\pi)\longrightarrow \bm{\sigma}$, which is surjective since $\bm{\sigma}$ is irreducible. Pullback along $\varphi^\natural$ then gives an embedding
    \[\Hom_{\overline{U_H}}(\bm{\sigma},\psi_{\overline{U}})\hookrightarrow \Hom_{\overline{U_H}}(\Theta(\pi),\psi_{\overline{U}}),\] and the implication follows from the preceding theorem.
\end{proof}

\section{Big theta of full principal series}
\label{sec:full-principal-series}

Now let $\bm{\chi}^{\flat}:T_H\longrightarrow \CC^\times$ be a character, and let $\bm{\Sigma}^{\flat}=I(\bm{\chi}^{\flat})=I_{\overline{B_H}}^{H_B}(\bm{\chi}^{\flat})$ be the principal series induced along the opposite Borel $\overline{B_H}$. Applying Lemma~\ref{lem:karasiewicz-savin-period-comparison} with $U=\{1\}\subset G_E$ to the representation $\bm{\Sigma}^{\flat}$ of $H_B$, we get
\[ \Theta(\bm{\Sigma}^{\flat})^*\simeq \Hom_{H_B}(\Pi,\bm{\Sigma}^{\flat})\simeq \Hom_{T_H}(r_{\overline{B_H}}(\Pi),\bm{\chi}^{\flat})= \Hom_{T_H}(\delta_{B_H}^{1/2} \Pi_{\overline{U_H}},\bm{\chi}^{\flat}).\]
We then apply the normalized Jacquet functor $r_{\overline{B_H}}$ to the Magaard-Savin filtration
\[
0\longrightarrow C_c^\infty(\Omega) \otimes|\det_{\overline{\mathfrak{n}}}|^{2/9}\longrightarrow \Pi \longrightarrow \Pi_{\overline{N}}\longrightarrow 0.
\]
Recall that 
\begin{itemize}
\item the restriction of $|\det_{\overline{\mathfrak{n}}}|$ to $T_H$ is $\delta_{B_H}^{-9}$, as computed in Section~\ref{subsec:triality-model};
\item the Siegel parabolic $\bP=\bM\bN$ constructed in Section~\ref{subsec:triality-model} satisfies $P\cap H_B=B_H$ and $\overline{P}\cap H_B=\overline{B_H}$, so $\overline{U_H}$ acts trivially on $\Pi_{\overline{N}}$;
\item the restriction map induces an isomorphism $C_c^\infty(\Omega)_{\overline{U_H}}\overset{\sim}{\longrightarrow}C_c^\infty(\Omega^\perp)$ (Lemma~\ref{Jacquet module minimal orbit gan-savin 17.5}).
\end{itemize}
We thus get an exact sequence 
\[
0\longrightarrow \delta_{B_H}^{-3/2}\otimes C_c^\infty(\Omega^\perp) \longrightarrow r_{\overline{B_H}}(\Pi) \longrightarrow  \delta_{B_H}^{1/2}\otimes \Pi_{\overline{N}}\longrightarrow 0
\]
of $T_H\times G_E$-modules. Taking $\Hom_{T_H} (-,\bm{\chi}^{\flat})$, we get an exact sequence
\begin{align*}
  0\longrightarrow~& \Hom_{T_H} (\delta_{B_H}^{1/2}\otimes \Pi_{\overline{N}},\bm{\chi}^{\flat})\longrightarrow \Hom_{T_H} (r_{\overline{B_H}}(\Pi) ,\bm{\chi}^{\flat})\\ &\longrightarrow \Hom_{T_H} (\delta_{B_H}^{-3/2}\otimes C_c^\infty(\Omega^\perp) ,\bm{\chi}^{\flat})\longrightarrow \mathrm{Ext}^1_{T_H}(\delta_{B_H}^{1/2}\otimes \Pi_{\overline{N}} ,\bm{\chi}^{\flat})
\end{align*}
of $G_E$-modules (where the $G_E$ action on each Hom space can be specified as $(g\ell)(v):=\ell(g^{-1}v)$).

\subsection{Big theta of a full principal series}
\label{subsec:Big theta of a full principal series}
Our starting point is the following elementary observation: if some $t\in T_H$ acts on smooth $T_H$-modules $X$ and $Y$ by distinct scalars, then functoriality forces $\operatorname{Ext}_{T_H}^n(X,Y)=0$ for every $n\geq0$.

\begin{lemma}
\label{lem:full-lower-ext-vanishing}
Let $\bm{\chi}^{\flat}:T_H\longrightarrow\CC^\times$ be a character of $T_H$. 
\begin{enumerate}
\item If $\bm{\chi}^{\flat}|_{Z(M)^\circ}$ is different from both $\delta_{B_H}^{-1/2}|_{Z(M)^\circ}$ and $\delta_{B_H}^{-3/2}|_{Z(M)^\circ}$, then
\[
\operatorname{Ext}_{T_H}^n
\left(\Pi(M)\otimes\delta_{B_H}^{-1/2},\bm{\chi}^{\flat}\right)=0,\qquad
\operatorname{Ext}_{T_H}^n
\left(\delta_{B_H}^{-3/2},\bm{\chi}^{\flat}\right)=0,\qquad n\in \ZZ_{\geq 0}.
\]
\item If $\bm{\chi}^{\flat}=\chi_1\boxtimes\chi_2\boxtimes\chi_3$ and $\chi_i\neq|\cdot|^{-3/2}$ for $1\leq i\leq3$, then
\[
\operatorname{Ext}_{T_H}^n
\left(\delta_{B_H}^{-3/2}\otimes C_c^\infty(\Omega_S^\perp),\bm{\chi}^{\flat}\right)=0,\qquad 1\leq |S|\leq 2,~n\in \ZZ_{\geq 0}.
\]
\end{enumerate}
\end{lemma}
\begin{proof}
The elements \(s(a)=[(\operatorname{diag}(a,1))^3]\in H_B\), \(a\in F^\times\), parametrize \(Z(\bM)^\circ(F)\). In the \(\gamma\)-coordinates we have \(s(a)=(a,a,a)\), so that \(\delta_{B_H}(s(a))=|a|^3\). The torus $Z(M)^\circ$ acts trivially on $\Pi(M)$. The first assertion now follows from the preceding central-scalar observation.

Write
$t=(t_1,t_2,t_3)$ in the coordinates
$T_H\simeq(F^\times)^3$.  The subgroup
$Z_S=\ker\beta_S$ acts trivially on $\Omega_S^\perp$, so $Z_S$ acts on 
$\delta_{B_H}^{-3/2}\otimes C_c^\infty(\Omega_S^\perp)$ by the character
$\delta_{B_H}^{-3/2}|_{Z_S}$.  The six cases are listed in Table~\ref{tab:boundary-character-restrictions}.
\begin{table}[htbp]
\centering
\normalfont\small
\renewcommand{\arraystretch}{1.3}
\(
\begin{array}{|c||c|c|c|}\hline
 S&Z_S& \delta_{B_H}^{-3/2}|_{Z_S} &\bm\chi^\flat|_{Z_S}\\ \hline
1&\{1\}\times F^\times\times F^\times
  &|t_2t_3|^{-3/2}&\chi_2(t_2)\chi_3(t_3)\\
2&F^\times\times\{1\}\times F^\times
  &|t_1t_3|^{-3/2}&\chi_1(t_1)\chi_3(t_3)\\
3&F^\times\times F^\times\times\{1\}
  &|t_1t_2|^{-3/2}&\chi_1(t_1)\chi_2(t_2)\\
12&\{1\}\times\{1\}\times F^\times
  &|t_3|^{-3/2}&\chi_3(t_3)\\
23&F^\times\times\{1\}\times\{1\}
  &|t_1|^{-3/2}&\chi_1(t_1)\\
31&\{1\}\times F^\times\times\{1\}
  &|t_2|^{-3/2}&\chi_2(t_2) \\ \hline
\end{array}
\)
\par\vspace{6pt}
\caption{Character restrictions to $Z_S$.}
\label{tab:boundary-character-restrictions}
\end{table}
For every $1\leq|S|\leq2$, the second hypothesis makes the source and target characters distinct on at least one factor of $Z_S$; the same central-scalar observation proves the second assertion.
\end{proof}

Recall that we have obtained the filtration of the $T_H\times G_E$-module $C_c^\infty(\Omega^\perp)$, in terms of the exact sequences
\begin{equation}\label{filtration sequence}
0\longrightarrow C_c^\infty(\Omega_{\geq r+1}^\perp)\longrightarrow C_c^\infty(\Omega_{\geq r}^\perp)
\longrightarrow
\bigoplus_{|S|=r}C_c^\infty(\Omega_S^\perp)
\longrightarrow0
\qquad(1\leq r\leq3)
\end{equation}
where $C_c^\infty(\Omega_{\geq 4}^\perp):=\{0\}$. Now the following Lemma follows immediately.

\begin{lemma}
\label{prop:boundary-hom-ext}
Let \(\bm{\xi}^{\flat}:T_H\longrightarrow\CC^\times \) be a character of $T_H$. If
\[
\operatorname{Ext}_{T_H}^n
\left(C_c^\infty(\Omega_S^\perp),
\bm{\xi}^{\flat}\right)=0,\qquad 1\leq|S|\leq2,~n=0,1,
\]
then the restriction to the open support induces a 
\(G_E\)-module isomorphism
\[
\operatorname{Hom}_{T_H}
\left(C_c^\infty(\Omega^\perp),\bm{\xi}^{\flat}\right)^{\infty}
\xrightarrow{\ \sim\ }
\operatorname{Hom}_{T_H}
\left(C_c^\infty(\Omega_{123}^\perp),\bm{\xi}^{\flat}\right)^{\infty}.
\]
\end{lemma}

\begin{proof}
Put
\[
A_r:=\bigoplus_{|S|=r}C_c^\infty(\Omega_S^\perp),\qquad r=1,2,
\]
then the assumption gives
\[
\operatorname{Hom}_{T_H}(A_r,\bm{\xi}^{\flat})=0,\qquad
\operatorname{Ext}_{T_H}^1(A_r,\bm{\xi}^{\flat})=0
\qquad r=1,2.
\]
Applying the functor $\operatorname{Hom}_{T_H}(-,\bm{\xi}^{\flat})$ to \eqref{filtration sequence} for $r=1,2$, we obtain an exact sequence
\[
0\longrightarrow \operatorname{Hom}_{T_H}(A_r,\bm{\xi}^{\flat})
\longrightarrow \operatorname{Hom}_{T_H}\left(C_c^\infty(\Omega_{\geq r}^\perp),\bm{\xi}^{\flat}\right)
\longrightarrow \operatorname{Hom}_{T_H}\left(C_c^\infty(\Omega_{\geq r+1}^\perp),\bm{\xi}^{\flat}\right)
\longrightarrow \operatorname{Ext}_{T_H}^1(A_r,\bm{\xi}^{\flat}).
\]
It then follows that restriction induces $G_E$-equivariant isomorphisms
\[
\operatorname{Hom}_{T_H}\left(C_c^\infty(\Omega_{\geq r}^\perp),\bm{\xi}^{\flat}\right)
\xrightarrow{\ \sim\ }
\operatorname{Hom}_{T_H}\left(C_c^\infty(\Omega_{\geq r+1}^\perp),\bm{\xi}^{\flat}\right)
\qquad(r=1,2).
\]
Composing these two isomorphisms and using $\Omega_{\geq 1}^\perp=\Omega^\perp$ and $\Omega_{\geq 3}^\perp=\Omega_{123}^\perp$ gives the asserted isomorphism. 
\end{proof}

Recall that by Proposition~\ref{Ccinfty(Omega S perp) as TH x GE module} the open orbit $\Omega_{123}^\perp$ in $\Omega^\perp$ can be identified with
\[
\Omega_{123}^\perp\simeq (T_H\times G_E)/R_{123},\qquad
R_{123}=\{(t,q)\mid \beta_{123}(t)\alpha_{123}(q)=1\},
\]
so that
\[
C_c^\infty(\Omega_{123}^\perp)
\simeq \operatorname{Ind}_{Q_E}^{G_E}\left(C_c^\infty((F^\times)^3)\right)
\]
as $T_H\times G_E$-modules, where the induction is unnormalized and the $T_H\times Q_E = T_H\times P_{123}$-module structure on $C_c^\infty((F^\times)^3)$ is given by
\[
(q\varphi)(a)=\varphi(\alpha_{123}(q)^{-1}a),\qquad
(t\varphi)(a)=\varphi(\beta_{123}(t)^{-1}a)
\]
for $q\in Q_E$, $t\in T_H$, $\varphi \in C_c^\infty((F^\times)^3)$ and $a\in (F^\times)^3$. Now we introduce the following  notation:
\begin{itemize}
\item For a character \begin{equation}\label{bm eta flat}\bm\eta^\flat=\eta_1\boxtimes\eta_2\boxtimes\eta_3:T_H\xrightarrow[\sim]{\gamma} (F^\times)^3\longrightarrow\CC^\times \end{equation}
  of $T_H$, we define a character $\bm\eta^\natural:L_E\longrightarrow\CC^\times$of $L_E$ by
  \begin{equation}\label{bm eta natural}
  \bm\eta^\natural(g,a_1,a_2,a_3):=\prod_{i=1}^3\eta_i(a_i),
  \qquad g\in \GL_2(F),~a_i\in F^\times,~\det(g)=a_1a_2a_3,
  \end{equation}
where our isomorphism $L_E\simeq(\GL_2(F)\times(F^\times)^3)^{\det}$ is normalized in \S\ref{subsec:spin8-parabolics}.
\end{itemize}
The following is then a consequence of Gan-Gurevich's Lemma~9.4 in \cite{gan-gurevich-amj}.

\begin{lemma}
\label{lem:open-orbit-mellin}
  Let $\bm{\xi}^{\flat}:T_H\longrightarrow\CC^\times$ be a character. Then there is a $G_E$-module isomorphism
  \[
  \operatorname{Hom}_{T_H}
  \left(C_c^\infty(\Omega_{123}^\perp),\bm{\xi}^{\flat} \right)^{\infty}
  \xrightarrow{\ \sim\ }
  \operatorname{Ind}_{Q_E}^{G_E}
  \left(\delta_{Q_E}(\bm\xi^\natural)^{-1}\right).
  \]
\end{lemma}

\begin{proof}
We first note the following basic fact: if $A\simeq (F^\times)^k$ for some $k\in \ZZ_{\geq 1}$, acting on $C_c^\infty(A)$ in the usual way, and $\eta: A\longrightarrow \CC^\times$ a smooth character of $A$, then $\Hom_A(C_c^\infty(A),\eta)\simeq \CC$ with a basis element given by 
\[C_c^\infty(A)\longrightarrow \CC,\qquad f\longmapsto \int_Af(a)\eta(a)da.\]
(Here $da$ is any Haar measure on $A$.) Applying this to $A=T_H$ via our isomorphism $\gamma:T_H\overset{\sim}{\longrightarrow} (F^\times)^3$, we find that the maximal $\bm{\xi}^{\flat}$-isotypic quotient of the $T_H\times L_E$-module $C_c^\infty((F^\times)^3)$ is exactly the character $\bm{\xi}^{\flat}\boxtimes \bm{\xi}^{\natural}$.

To match the normalized induction convention in Lemma~9.4 of \cite{gan-gurevich-amj}, we rewrite 
\[C_c^\infty(\Omega_{123}^{\perp})\simeq \mathrm{Ind}_{Q_E}^{G_E}(C_c^\infty((F^\times)^3))\simeq I_{Q_E}^{G_E}(\delta_{Q_E}^{-1/2}\otimes C_c^\infty((F^\times)^3)),\]
then the maximal $\bm{\xi}^{\flat}$-isotypic quotient of the $T_H\times L_E$-module $\delta_{Q_E}^{-1/2}\otimes C_c^\infty((F^\times)^3)$ is $\bm{\xi}^{\flat}\boxtimes (\delta_{Q_E}^{-1/2}\bm{\xi}^{\natural})$. We then conclude by Lemma~9.4 of \cite{gan-gurevich-amj} that the maximal $\bm{\xi}^{\flat}$-isotypic quotient of $C_c^\infty(\Omega_{123}^\perp)$ is 
\[
\bm{\xi}^{\flat}\boxtimes
I_{Q_E}^{G_E}\left(\delta_{Q_E}^{-1/2}\bm{\xi}^{\natural}\right)
=
\bm{\xi}^{\flat}\boxtimes
\operatorname{Ind}_{Q_E}^{G_E}\left(\bm{\xi}^{\natural}\right),
\]
and it follows that
\[
\operatorname{Hom}_{T_H}\left(C_c^\infty(\Omega_{123}^\perp),\bm{\xi}^{\flat}\right)^{\infty}
\simeq
\operatorname{Ind}_{Q_E}^{G_E}\left(\bm{\xi}^{\natural}\right)^{\vee}\simeq \operatorname{Ind}_{Q_E}^{G_E}\left(\delta_{Q_E}(\bm\xi^\natural)^{-1}\right)
\]
as $G_E$-modules.
\end{proof}

Now a crucial computational fact is 
\begin{equation}\label{BH QE modulus character relation}
  \delta_{B_H}^{\natural} = \delta_{Q_E}^{1/3}.
\end{equation}
Indeed, by \eqref{delta-B-H}, under the coordinates $\gamma:T_H\xrightarrow{\sim}(F^\times)^3$ we have
\[
\delta_{B_H}=|\cdot|\boxtimes|\cdot|\boxtimes|\cdot|.
\]
It follows from the definition of $(-)^\natural$ that
\[
\delta_{B_H}^{\natural}(g,a_1,a_2,a_3)=|a_1a_2a_3|.
\]
On the other hand, by \eqref{modulus character of QE},
\[
\delta_{Q_E}(g,a_1,a_2,a_3)=|a_1a_2a_3|^3,
\]
hence \eqref{BH QE modulus character relation}. Thus the above Lemma gives
\[
\begin{aligned}
\Hom_{T_H}\left(
C_c^\infty(\Omega_{123}^\perp),
\bm{\chi}^{\flat}\delta_{B_H}^{3/2}\right)^{\infty}
&\simeq
\operatorname{Ind}_{Q_E}^{G_E}
\left(
\delta_{Q_E}
\bigl((\bm\chi^\flat\delta_{B_H}^{3/2})^\natural\bigr)^{-1}
\right) \\
&=
\operatorname{Ind}_{Q_E}^{G_E}
\left(\delta_{Q_E}^{1/2}(\bm\chi^\natural)^{-1}\right) =I_{Q_E}^{G_E}\left((\bm\chi^\natural)^{-1}\right).
\end{aligned}
\]
Combining the above three Lemmas, we get the following theorem. 

\begin{theorem}
\label{thm:full-principal-series-theta}
Let \(\bm{\chi}^{\flat}:T_H\longrightarrow \CC^\times\) be a character satisfying the two conditions in Lemma~\ref{lem:full-lower-ext-vanishing}. Then we have a \(G_E\)-module isomorphism
\[
\operatorname{Hom}_{H_B}
\left(\Pi,I(\bm{\chi}^{\flat})\right)^{\infty}
\simeq I_{Q_E}^{G_E}\left((\bm\chi^\natural)^{-1}\right),
\]
or equivalently,
\[
\Theta\left(I(\bm{\chi}^{\flat})\right)
\simeq I_{Q_E}^{G_E}(\bm{\chi}^{\natural}).
\]
In particular, these isomorphisms hold if $\bm\chi^\flat$ is unitary.
\end{theorem}

\begin{proof}
Applying normalized Frobenius reciprocity and then taking the smooth part for the commuting $G_E$-action, we get
\[
\operatorname{Hom}_{H_B}\left(\Pi,I(\bm{\chi}^{\flat})\right)^{\infty}
\simeq
\operatorname{Hom}_{T_H}\left(r_{\overline{B_H}}(\Pi),\bm{\chi}^{\flat}\right)^{\infty}.
\]
Recall from the beginning of this section that there is an exact sequence
\[
0\longrightarrow \delta_{B_H}^{-3/2}\otimes C_c^\infty(\Omega^\perp)
\longrightarrow r_{\overline{B_H}}(\Pi)
\longrightarrow \delta_{B_H}^{1/2}\otimes \Pi_{\overline{N}}
\longrightarrow0.
\]
By $|\det_{\overline{\mathfrak{n}}}|^{2/9}|_{T_H}=\delta_{B_H}^{-2}$, the Magaard--Savin description of $\Pi_{\overline{N}}$ gives
\[
\delta_{B_H}^{1/2}\otimes \Pi_{\overline{N}}
\simeq
\left(\Pi(M)\otimes\delta_{B_H}^{-1/2}\right)
\oplus\delta_{B_H}^{-3/2}.
\]
The first condition in Lemma~\ref{lem:full-lower-ext-vanishing} gives
\[
\operatorname{Hom}_{T_H}\left(\delta_{B_H}^{1/2}\otimes \Pi_{\overline{N}},\bm{\chi}^{\flat}\right)=0,
\qquad
\operatorname{Ext}_{T_H}^1\left(\delta_{B_H}^{1/2}\otimes \Pi_{\overline{N}},\bm{\chi}^{\flat}\right)=0,
\]
and consequently a $G_E$-equivariant isomorphism
\[
\operatorname{Hom}_{T_H}\left(r_{\overline{B_H}}(\Pi),\bm{\chi}^{\flat}\right)^\infty
\simeq
\operatorname{Hom}_{T_H}\left(\delta_{B_H}^{-3/2}\otimes C_c^\infty(\Omega^\perp),\bm{\chi}^{\flat}\right)^\infty=
\operatorname{Hom}_{T_H}\left(C_c^\infty(\Omega^\perp),\bm{\chi}^{\flat}\delta_{B_H}^{3/2}\right)^\infty.
\]
The second condition in Lemma~\ref{lem:full-lower-ext-vanishing} gives, for $1\leq|S|\leq2$ and $n\in\ZZ_{\geq0}$,
\[
\operatorname{Ext}_{T_H}^n\left(C_c^\infty(\Omega_S^\perp),\bm{\chi}^{\flat}\delta_{B_H}^{3/2}\right)
\simeq
\operatorname{Ext}_{T_H}^n\left(\delta_{B_H}^{-3/2}\otimes C_c^\infty(\Omega_S^\perp),\bm{\chi}^{\flat}\right)=0.
\]
Lemma~\ref{prop:boundary-hom-ext} therefore reduces the last space to the open orbit. The preceding computation then gives
\[
\operatorname{Hom}_{T_H}\left(C_c^\infty(\Omega^\perp),\bm{\chi}^{\flat}\delta_{B_H}^{3/2}\right)^\infty
\simeq I_{Q_E}^{G_E}\left((\bm\chi^\natural)^{-1}\right).
\]
Combining these isomorphisms proves the first assertion.

Finally, taking smooth vectors in \eqref{karasiewicz-savin lemma U=1} and using the first assertion, we obtain an isomorphism
\[
\Theta\left(I(\bm{\chi}^{\flat})\right)^{\vee}
\simeq
\operatorname{Hom}_{H_B}\left(\Pi,I(\bm{\chi}^{\flat})\right)^{\infty}
\simeq I_{Q_E}^{G_E}\left((\bm\chi^\natural)^{-1}\right).
\]
This identifies the contragredient of $\Theta(I(\bm\chi^\flat))$ with an admissible module, so that $\Theta(I(\bm\chi^\flat))$ is itself admissible and 
\[
\Theta\left(I(\bm{\chi}^{\flat})\right)
\simeq
\left(I_{Q_E}^{G_E}\left((\bm\chi^\natural)^{-1}\right)\right)^\vee
\simeq I_{Q_E}^{G_E}(\bm{\chi}^{\natural}).
\]
\end{proof}

Now assume that \(\bm\chi^\flat:T_H\longrightarrow\CC^1\) is unitary, with \(\bm\chi:T_M\longrightarrow \CC^1\) its pullback to $T_M$ (see \S\ref{subsec:coordinates}). We have the decomposition 
\[
I(\bm\chi^\flat)\simeq
\bigoplus_{\kappa\in\Irr(R_{{\bm{\chi}}})}\bm{\sigma}_\kappa
\]
as explained in \S\ref{subsec:unitary-packets}, so that
\[
\Theta\!\left(I(\bm\chi^\flat)\right)
\simeq
\bigoplus_{\kappa\in\Irr(R_{{\bm{\chi}}})}
\Theta(\bm{\sigma}_\kappa).
\]
We can prove the following non-vanishing result with the help of a Clifford argument due to Baki\'c--Gan--Savin (Lemma~5.3 of \cite{bakic-gan-savin-similitude}).
\begin{proposition}
\label{prop:full-theta-packet-consequences}
In the above setting, $\Theta(\bm{\sigma}_\kappa)\ne0$ for each $\kappa\in \Irr(R_{\bm{\chi}})$.
\end{proposition}

For the proof, we first recall that the corresponding similitude group for our $H_B$ constructed in Section~6.4 of \cite{bakic-gan-savin-similitude} is given by
\[
\widetilde H_B
=\left(\mathrm{GL}_2(E)\times E^\times\right)/\iota(E^\times),
\qquad
\iota(t):=\left(t,(t^{-1})^\#\right),
\]
where $E=F^3$ is the split cubic algebra and $t^{\#}\in E$ is the adjoint of $t\in E$ (see \S\ref{subsec:cubic-norm-structures}). For $(g,x)\in \GL_2(E)\times E^\times$, we denote by $[g,x]$ its image in $\widetilde{H}_B$, and note that 
\[ 
\GL_2(E)^{\det}:=\{m\in \GL_2(E)\mid \det(m)\in F^\times\}\]
is just an intrinsic way to write our group $M_E\simeq (\GL_2^3)^{\det}(F)$. The similitude character of $\widetilde H_B$ is 
\[\operatorname{sim}_{\widetilde H_B}([g,x]):=\det(g)\cdot x^\#/x,\]
and the map 
\[ \GL_2(E)^{\det}\longrightarrow \widetilde{H}_B,\qquad m\longmapsto [m,\det(m)^{-1}]\]
descends to an embedding
\[ H_B \simeq \GL_2(E)^{\det}/\Delta F^\times \hookrightarrow \widetilde{H}_B,\]
whose image is in fact the similitude-one subgroup. We note that since \(F\) is non-archimedean, the similitude map on the
\(\operatorname{Spin}_8\) side is surjective, so that the group $\widetilde{H}_{B+}$ defined in Section~2.5 of \cite{bakic-gan-savin-similitude} is just \(\widetilde{H}_B\) itself.

We choose a unitary extension 
\[\bm\chi^\# = (\mu_1,\nu_1;\mu_2,\nu_2;\mu_3,\nu_3):T_M^{\#}\longrightarrow \CC^1\]
 of \(\bm\chi\) (see
\S\ref{subsec:unitary-packets}), and write $\bm{\Sigma}^{\#}:=I(\bm{\chi}^{\#})$, which is an (irreducible) unitary principal series of $\GL_2^3(F)$. Denote by $\zeta_i:=\mu_i \nu_i$ the central character of the $i$-th component, then the descent condition (as a representation of $M_E$ to that of $H_B$) is \(\prod_i\zeta_i=\mathbf1\). For \(x=(x_1,x_2,x_3)\in E^\times = (F^\times)^3\), let us put \(\bm{\omega}(x):=\prod_i\zeta_i(x_i)\) and define a representation $\bm{\sigma}^{\dagger} \in \Irr(\widetilde{H}_B)$ by
\[
\bm{\sigma}^{\dagger}([g,x])
:=\bm{\omega}(x)^{-1}\,\bm{\Sigma}^\#(g),
\]
which is well-defined. For \(m\in M_E\) with determinant \(c\in F^\times\subset E^\times\), by the descent condition the extra scalar in
\(\bm{\sigma}^{\dagger}([m,c^{-1}])\) is
\(\bm{\omega}(c^{-1},c^{-1},c^{-1})^{-1}=\prod_i\zeta_i(c)=1\).
Thus after identifying \(H_B\) as the similitude-one subgroup of $\widetilde{H}_B$, we have an isomorphism
\[
\bm{\sigma}^{\dagger}|_{H_B}
\simeq I(\bm\chi^\flat) = \bigoplus_{\kappa\in\Irr(R_{\bm\chi})}\bm{\sigma}_\kappa.
\]
With these preparations, the above non-vanishing now follows from the Clifford argument in Lemma~5.3 of \cite{bakic-gan-savin-similitude}.

\begin{proof}[Proof of Proposition~\ref{prop:full-theta-packet-consequences}]
Let \(\Theta_{\mathrm{sim}}(\bm{\sigma}^{\dagger})\) be the similitude
big theta lift to \(\widetilde G_E\) (for the construction of this similitude group see Section~6.4 of \cite{bakic-gan-savin-similitude}). Applying
Lemma~5.3 of \cite{bakic-gan-savin-similitude} with source \(H_B\), target \(G_E\), and restriction multiplicity \(1\), we get 
\[
\Theta_{\mathrm{sim}}(\bm{\sigma}^{\dagger})|_{G_E} \simeq\bigoplus_{\kappa\in\Irr(R_{\bm\chi})}\Theta(\bm{\sigma}_\kappa)
\simeq\Theta\bigl(I(\bm\chi^\flat)\bigr)
\simeq I_{Q_E}^{G_E}(\bm\chi^\natural)\ne0,
\]
where the last isomorphism is the preceding theorem. In particular, \(\Theta(\bm{\sigma}_{\kappa_0})\ne0\) for some \(\kappa_0\).

Now let $\kappa\in \Irr(R_{\bm{\chi}})$ be arbitrary. Since \(\GL_2(E)\simeq M_E^{\#}\) (see \S\ref{subsec:unitary-packets}) acts transitively on the L-packet $\{\bm{\sigma}_{\kappa}\}$ by conjugation, there exists \(g\in\GL_2(E)\) such that, with \(\widetilde h=[g,1]\in\widetilde H_B\),
\[
\bm{\sigma}_\kappa\simeq{}^{\widetilde h}\!\bm{\sigma}_{\kappa_0}.
\]
Since \(\widetilde H_{B+}=\widetilde H_B\) (see Section~2.5 of \cite{bakic-gan-savin-similitude}), we may choose \(\widetilde g\in\widetilde G_E\) with
\[
\operatorname{sim}_{\widetilde G_E}(\widetilde g)\,
\operatorname{sim}_{\widetilde H_B}(\widetilde h)=1,
\]
then the action of $(\widetilde{h},\widetilde{g})$ on the minimal representation \(\Pi\) induces an isomorphism
\[
\Theta(\bm{\sigma}_\kappa)
\simeq\Theta\bigl({}^{\widetilde h}\bm{\sigma}_{\kappa_0}\bigr)
\simeq{}^{\widetilde g}\Theta(\bm{\sigma}_{\kappa_0})
\]
after taking \(H_B\)-coinvariants. This shows \(\Theta(\bm{\sigma}_\kappa)\ne0\) for each $\kappa\in \Irr(R_{\bm{\chi}})$.
\end{proof}

\section{A $\rG_2$-distinction result}
\label{sec:g2-distinction}
Recall that $P_E=M_EN_E$ is the Heisenberg parabolic of $G_E$, with
$M_E\simeq(\GL_2^3)^{\det}$ and $\delta_{P_E}=|\det|^5$.
For an irreducible smooth representation $(\bm{\sigma},V_{\bm{\sigma}})$ of $M_E$
and $s\in\CC$, we write
\[
 I_{P_E}(\bm{\sigma},s):=I_{P_E}^{G_E}(\bm{\sigma}\otimes|\det|^s).
\]
For the unitary principal-series constituents of \S\ref{sec:representations-me}, we shall show
that restriction to the closed orbit gives an isomorphism
\[
 \Hom_{\rG_2(F)}(I_{P_E}(\bm{\sigma},1/2),\mathbf1)
 \simeq\Hom_{\GL_2^\Delta(F)}(\bm{\sigma},\mathbf1).
\]
The computation is an application of the Mackey theory, combined with Jiang's computation on representatives for the double coset space $P_E\backslash G_E/\rG_2(F)$.  We start from a brief review of the Mackey theory, following Blanc-Delorme \cite{blanc-delorme}.

Let $G$ be an $\ell$-group (in the sense of Bernstein-Zelevinsky) countable at infinity, and $P,H\subset G$ be two closed subgroups. We assume that $P\backslash G/H$ is finite. Let $(\rho,V_\rho)$ be a smooth representation of $P$, and $\mathrm{ind}_P^G(\rho)$ be the unnormalized compact induction to $G$. For a section $f \in \mathrm{ind}_P^G(\rho)$, we define its support by 
\[\mathrm{supp}(f):=\text{ the closure of }\{x\in P\backslash G\mid f(x)\neq 0\} \text{ in }P\backslash G.\]

\begin{proposition}[Blanc--Delorme]
\label{prop:general-BD-Mackey}
In the above setting, the following hold.
\begin{enumerate}
    \item\label{item:mackey-orbit-filtration} There exists a filtration 
    \[\varnothing =:U_0\subset U_1\subset \cdots \subset U_r = P\backslash G\]
    consisting of $H$-stable open subsets $U_i\subset P\backslash G$, such that each $\cO_i:=U_i- U_{i-1}$ ($1\leq i\leq r$) forms a single $H$-orbit in $P\backslash G$. 
    \item\label{item:mackey-orbit-subquotients} We take a filtration $\{U_i\}_i$ as in~(\ref{item:mackey-orbit-filtration}) together with a representative $g_i\in G$ for the $H$-orbit $\cO_i$ (i.e. any $g_i\in G$ such that $Pg_i \in \cO_i$), and set \[S_i:=H\cap (g_i^{-1}P g_i),\qquad 1\leq i\leq r.\] We define \[V_i:=\{f\in \mathrm{ind}_{P}^G(\rho)\mid \mathrm{supp}(f)\subset U_i\},\] then \[0=:V_0\subset V_1\subset \cdots \subset V_r = \mathrm{ind}_P^G(\rho)\] gives a filtration of $H$-submodules, with subquotients 
    \[C_i:=V_i/V_{i-1}\simeq \mathrm{ind}_{S_i}^H(\rho_i),\qquad \rho_i(h):=\rho(g_i h g_i^{-1}),\quad h\in S_i,~1\leq i\leq r.\]
\end{enumerate}
\end{proposition}

\begin{proof}
Part~(\ref{item:mackey-orbit-filtration}) is Lemma~3.1 of the Appendix in \cite{blanc-delorme}.  For part~(\ref{item:mackey-orbit-subquotients}),
restriction to $\cO_i$ gives the map
\[
V_i\longrightarrow \mathrm{ind}_{S_i}^{H}(\rho_i),\qquad
f\longmapsto\bigl(h\longmapsto f(g_i h)\bigr),\quad h\in H
\]
with kernel $V_{i-1}$.  Its surjectivity is the extension-of-sections
argument of Proposition~1.17 in \S~1.8 of \cite{blanc-delorme}.
\end{proof}

Recall that we label the simple roots of $\bG_E$ by
$\alpha_0,\alpha_1,\alpha_2,\alpha_3$, where $\alpha_0$ is the central
node.  Let $\dot s_{\alpha_i}\in G_E$ ($0\leq i\leq 3$) be a representative for the corresponding
simple reflection along $\alpha_i$, and write
\[
 (ij):=\dot s_{\alpha_i}\dot s_{\alpha_j},\qquad 0\leq i<j\leq 3.
\]
For the embedded group $\mathrm{G}_2\subset \bG_E$, we write $\alpha$ (resp. $\beta$) for the long (resp. short)
simple root. Now we list the elements of the double-coset space $P_E\backslash G_E/\rG_2(F)$ and their stabilizers, which was first computed by Jiang in Lemma~2.1 and (2.4) of \cite{jiang-g2-periods}. We remark that the central isogeny from $\bG_E = \mathrm{Spin}_8$ to $\mathrm{PGSO}_8$ induces an isomorphism of the corresponding flag varieties, hence the calculation in \cite{jiang-g2-periods} for the adjoint form gives the same rational double-coset decomposition for $G_E$. (We also note that \cite{jiang-g2-periods} used Bourbaki label $\alpha_2,\alpha_1,\alpha_3,\alpha_4$ for our $\alpha_0,\alpha_1,\alpha_2,\alpha_3$.)

\begin{proposition}[Jiang]
\label{prop:Jiang-five-orbits}
The double-coset space $P_E\backslash G_E/\rG_2(F)$ has five elements, whose representatives can be chosen as
\[
 g_1=(02)u_{-1},\qquad
 g_2=(01),\qquad
 g_3=(02),\qquad
 g_4=(03),\qquad
 g_5=1,
\]
where $u_{-1}\in G_E$ is any nontrivial element in the root subgroup of $-\alpha_1$. For $1\leq i\leq 5$, we set
\[
 \cO_i:=P_E\backslash(P_E\cdot g_i\cdot\rG_2(F))\subset P_E\backslash G_E,
 \qquad
 S_i:=\rG_2(F)\cap(g_i^{-1}P_Eg_i).
\]
 Each stabilizer $S_i$ admits a Levi decomposition $S_i=L_i\ltimes R_i$, with unipotent radical $R_i$ and Levi $L_i\subset g_i^{-1}M_E g_i$. Let $\operatorname{pr}_{M_E}:P_E\twoheadrightarrow M_E$ be the Levi quotient map, and for $1\leq i\leq 5$ we write
 \begin{equation}
  \label{definition of iota i} \iota_i := \mathrm{pr}_{M_E}\circ \Ad(g_i):S_i \longrightarrow P_E\twoheadrightarrow M_E.
 \end{equation}

\begin{enumerate}
    \item For $i=1$, we have
    \[
    L_1\simeq F^\times,\qquad \dim R_1=4.
    \]
    The restriction $\iota_1|_{R_1}$ has one-dimensional kernel and its image is a maximal unipotent subgroup of $M_E$. Moreover, the character
    \[
    \det\circ(\iota_1|_{L_1}):L_1\longrightarrow M_E \longrightarrow  F^\times
    \]
    is nontrivial.

    \item For $2\leq i\leq4$, we have
    \[
    L_i\simeq\mathrm{GL}_2(F),\qquad \dim R_i=3.
    \]
    The restriction of $\iota_i|_{R_i}$ has two-dimensional kernel and one-dimensional image. Moreover, we have
    \[
    \iota_i(L_i^{\mathrm{der}}) = \SL_{2,\alpha_{i-1}}(F)
    \qquad 2\leq i\leq4.
    \]

    \item For $i=5$, the stabilizer
    \[
    S_5=P_E\cap\rG_2(F)=L_5\ltimes R_5,
    \]
    is a Heisenberg parabolic of $\rG_2(F)$, with $L_5\simeq\mathrm{GL}_2(F)$, $R_5\subset N_E$. Moreover, under our identification $M_E\simeq(\mathrm{GL}_2^3)^{\det}$ (see \S\ref{subsec:spin8-parabolics}), the restriction $\iota_5|_{L_5} = \operatorname{pr}_{M_E}|_{L_5}$ is the diagonal embedding
    \[
    \mathrm{GL}_2(F)\longrightarrow M_E,\qquad
    g\longmapsto(g,g,g).
    \]
\end{enumerate}
The closures of these orbits are
\[
 \overline{\cO_1}=P_E\backslash G_E,\qquad
 \overline{\cO_i}=\cO_i\sqcup\cO_5\quad(2\leq i\leq4),\qquad
 \overline{\cO_5}=\cO_5,
\]
so that $\cO_1$ (resp. $\cO_5$)
is the unique open (resp. closed) orbit.

\end{proposition}

Now we apply Proposition~\ref{prop:general-BD-Mackey} to
$(G,P,H)=(G_E,P_E,\rG_2(F))$ and $I_{P_E}({\bm{\sigma}},s)$, using the open sets
\[U_i:=\bigsqcup_{k=1}^i \cO_k,\qquad 1\leq i\leq 5\]
(and $U_0:=\varnothing$) in $P_E\backslash G_E$, and set 
\[V_i= V_i(\bm{\sigma},s):=\{f\in I_{P_E}(\bm{\sigma},s)\mid \mathrm{supp}(f)\subset U_i\},\qquad 1\leq i\leq 5.\]
The subquotients $C_i$ in Proposition~\ref{prop:general-BD-Mackey} are then given by
\begin{equation} \label{eq:Ci} C_i = C_i(\bm{\sigma},s):=\mathrm{ind}_{S_i}^{\rG_2(F)}(\tau_{i,s}),\qquad 1\leq i\leq 5,\end{equation}
where 
\begin{equation} \label{eq:tau_i,s}
\tau_{i,s}(h):=
 |\det(\iota_{i}(h))|^{s+\frac52}
 \bm{\sigma}(\iota_{i}(h)),
 \qquad h\in S_i,
\end{equation}
Note that the factor $|\det|^{5/2}$ comes from the modulus character in the normalized induction $I_{P_E}(\bm{\sigma},s)$, and the action of the unipotent radical $R_i$ of $S_i$ on $\tau_{i,s}$ is not trivial in general (see Table~\ref{tab:g2-orbit-data} and the computation below). The closure order in Proposition~\ref{prop:Jiang-five-orbits} then gives two short exact sequences 
\begin{align}
 0&\longrightarrow C_1(\bm{\sigma},s)
 \longrightarrow V_4(\bm{\sigma},s)
 \longrightarrow
 C_2(\bm{\sigma},s)\oplus C_3(\bm{\sigma},s)\oplus C_4(\bm{\sigma},s)
 \longrightarrow0,
 \label{eq:first-five-orbit-sequence}\\
 0&\longrightarrow V_4(\bm{\sigma},s)
 \longrightarrow I_{P_E}(\bm{\sigma},s)|_{\rG_2(F)}
 \longrightarrow C_5(\bm{\sigma},s)
 \longrightarrow0.
 \label{eq:second-five-orbit-sequence}
\end{align}

To express the contributions of these terms in local $\rG_2$-periods, we put
\[
 R_{i}':=R_{i}\cap g_{i}^{-1}N_E g_{i},\qquad
 N_{i}:=\iota_{i}(R_{i})\subset M_E,
\]
so that $R_i/R_i'\simeq N_i$ (and note that $N_5=\{1\}$) and the group $L_i$ acts on $N_i$ through
$\iota_i$. We define modulus characters
\[
 \delta_{R_{i}'}(l):=
 \left|\det\left(\operatorname{Ad}(l);
 \operatorname{Lie}R_{i}'\right)\right|,
 \qquad
 \delta_{N_{i}}(l):=
 \left|\det\left(\operatorname{Ad}(\iota_{i}(l));
 \operatorname{Lie}N_{i}\right)\right|,\qquad l\in L_i,
\]
so that
\[
 \left.\delta_{S_{i}}\right|_{L_{i}}
 =
 \delta_{R_{i}'}\delta_{N_{i}}.
\]
Finally, we introduce a notation
\[
 d_{i}:=\det\circ (\iota_{i}|_{L_{i}}):L_{i}\longrightarrow F^\times
\]
for the character $\det\circ (\iota_{i}|_{L_{i}})$. With these preparations, we can evaluate the contributions of each $C_i(\bm{\sigma},s)$ as follows.

\begin{proposition}
\label{prop:orbitwise-period-spaces}
For $1\leq i\leq 5$, we have an isomorphism
\[
 \operatorname{Hom}_{\rG_2(F)}(C_{i}(\bm{\sigma},s),\mathbf{1})
 \simeq
 \operatorname{Hom}_{L_{i}}
 \left(\bm{\sigma}_{N_i},\Delta_{i,s}\right),
\]
where $\bm{\sigma}_{N_i}$ is the $N_i$-coinvariant, and 
\[
 \Delta_{i,s}
 =
 (\delta_{S_i}|_{L_i})\cdot |d_i|^{-s-\frac52}
 =\delta_{R_{i}'}\delta_{N_{i}}
 |d_{i}|^{-s-\frac52}.
\]
The relevant groups and characters are listed in Table~\ref{tab:g2-orbit-data}.
\begin{table}[htbp]
\centering
\normalfont\small
\renewcommand{\arraystretch}{1.3}
\(
\begin{array}{|c||c|c|c|c|c|} \hline 
 i & L_{i} & (\dim R_{i}',\dim N_{i})
 & \delta_{R_{i}'} & \delta_{N_{i}} & \Delta_{i,s}\\ \hline
 1 & F^\times & (1,3)
   & |d_1|^2 & |d_1|^3 & |d_1|^{\frac52-s} \\
 2,3,4 & \mathrm{GL}_2(F) & (2,1)
   & |d_{i}|^3 & |d_{i}| & |d_{i}|^{\frac32-s}\\
   5 & \mathrm{GL}_2(F) & (5,0)
   & |d_5|^3 & 1 & |d_5|^{\frac12-s}\\
  \hline
\end{array}
\)
\par\vspace{6pt}
\caption{Levi subgroups and characters for the five orbits.}
\label{tab:g2-orbit-data}
\end{table}
\end{proposition}

\begin{proof}
The Frobenius reciprocity (for unnormalized compact induction) gives
\[
 \operatorname{Hom}_{\rG_2(F)}(C_{i}(\bm{\sigma},s),\mathbf{1})
 \simeq
 \operatorname{Hom}_{S_{i}}(\tau_{i,s},\delta_{S_{i}}).
\]
The character $\delta_{S_i}$ is
trivial on $R_i$, whose action on $\bm{\sigma}$ factors through $N_i$, hence the asserted isomorphism. Table~\ref{tab:g2-orbit-data} follows by direct computation (also see the computation in Lemma 2.1 of \cite{jiang-g2-periods}). 
\begin{itemize}
  \item On the open-orbit Levi $L_1\simeq F^\times$, parametrized by $d_1(t)=t$, the four
weights on $\operatorname{Lie}R_1$ are $t,t,t,t^2$; the kernel
$\operatorname{Lie}R_1'$ is the weight-$t^2$ line.
\item For $2\leq i\leq 4$, the roots appearing in $R_i$ are $\alpha+2\beta,\alpha+3\beta,2\alpha+3\beta$. The first one is exactly the restriction of $d_i$, whose root space gives $N_i$, while root spaces of the other two give $R_i'$ and have sum $3(\alpha+2\beta)$.
\item For the closed orbit, $d_5$ restricts to $2\alpha+3\beta$ and
the five roots of $R_5$ have sum $3(2\alpha+3\beta)$.
\end{itemize}
These weights give the columns $\delta_{R_i'},\delta_{N_i}$ of the above table, and the last column follows from the definition of $\Delta_{i,s}$.
\end{proof}

We note that for the closed orbit, $N_5=\{1\}$ and $\iota_5(L_5)=\GL_2^\Delta(F)$.
The last row of Table~\ref{tab:g2-orbit-data} gives
\begin{equation}
 \operatorname{Hom}_{\rG_2(F)}(C_5(\bm{\sigma},s),\mathbf{1})
 \simeq
 \operatorname{Hom}_{\GL_2^{\Delta}(F)}
 \left(\bm{\sigma},|\det|^{\frac12-s}\right),\qquad s\in\CC.
 \label{eq:closed-orbit-period}
\end{equation}
At this point we recall that the derived subgroup of $M_E$ is the product of three root $\SL_2$ associated to $\alpha_1,\alpha_2,\alpha_3$, i.e.
\[
 M_E^{\mathrm{der}}
 \simeq
 \mathrm{SL}_{2,\alpha_1}(F)\times
 \mathrm{SL}_{2,\alpha_2}(F)\times
 \mathrm{SL}_{2,\alpha_3}(F).
\]
The following corollary is also immediate.

\begin{corollary}
\label{lem:middle-orbit-vanishing}
Let $\bm{\sigma}\in \Irr(M_E)$ be an irreducible representation of $M_E$. Then we have 
\[
 \operatorname{Hom}_{\mathrm{SL}_{2,\alpha_{i-1}}(F)}
 (\bm{\sigma},\mathbf{1})=0 \quad \Longrightarrow \quad \operatorname{Hom}_{\rG_2(F)}(C_{i}(\bm{\sigma},s),\mathbf{1})=0
 \qquad s\in \CC,~2\leq i \leq 4.
\]
\end{corollary}

\begin{proof}

By Proposition~\ref{prop:orbitwise-period-spaces}, a nonzero contribution from $C_{i}(\bm{\sigma},s)$ gives a nonzero functional $\bm{\sigma}_{N_{i}}\to\Delta_{i,s}$.
Since $\Delta_{i,s}$ is trivial on $L_{i}^{\mathrm{der}}$, its composite
with $\bm{\sigma}\twoheadrightarrow\bm{\sigma}_{N_{i}}$ would be invariant under
$\iota_{i}(L_{i}^{\mathrm{der}}) = \SL_{2,\alpha_{i-1}}(F)$, which contradicts the hypothesis.
\end{proof}

If $\bm{\sigma}\in \Irr(M_E)$ is restricted from $\bm{\pi}^{\#} = \pi_1\boxtimes \pi_2\boxtimes \pi_3$ for $\pi_i \in \Irr(\GL_2(F))$ (i.e. $\bm{\sigma}$ is a direct summand of the restriction $\bm{\pi}^{\#}|_{M_E}$, see \S\ref{sec:representations-me}), then the formal condition $\operatorname{Hom}_{\mathrm{SL}_{2,\alpha_{i-1}}(F)}(\bm{\sigma},\mathbf{1})=0$ simply means $\pi_{i-1}$ is infinite dimensional, for $2\leq i\leq4$. 

Now we are ready to state a closed orbit reduction for $\Hom_{\rG_2(F)}(I_{P_E}(\bm{\sigma},s),\mathbf{1})$.

\begin{lemma}
\label{lem:degree-zero-reduction}
Let $\bm{\sigma}\in \Irr(M_E)$. If
\[
 \Hom_{\rG_2(F)}(C_{i}(\bm{\sigma},s),\mathbf{1})=0,
 \qquad 1\leq i\leq 4,
\]
then the quotient map $I_{P_E}(\bm{\sigma},s)|_{\rG_2(F)}\twoheadrightarrow C_5(\bm{\sigma},s)$ in \eqref{eq:second-five-orbit-sequence} induces an isomorphism
\[
 \operatorname{Hom}_{\rG_2(F)}(C_5(\bm{\sigma},s),\mathbf{1})
 \xrightarrow{\ \sim\ }
 \operatorname{Hom}_{\rG_2(F)}(I_{P_E}(\bm{\sigma},s),\mathbf{1}).
\]
\end{lemma}

\begin{proof}
Apply $\Hom_{\rG_2(F)}(-,\mathbf{1})$ to the exact sequence \eqref{eq:first-five-orbit-sequence}, 
the assumptions imply
\[
\Hom_{\rG_2(F)}(V_4(\bm{\sigma},s),\mathbf{1})=0.
\]
Then the stated isomorphism follows from applying $\Hom_{\rG_2(F)}(-,\mathbf{1})$ again to the exact sequence \eqref{eq:second-five-orbit-sequence}.
\end{proof}

For the open orbit $\cO_1$, the unipotent subgroup $N_1$ is a maximal
unipotent subgroup of $M_E$, hence $\bm{\sigma}_{N_1}$ is of finite dimension.
We set
\[
 \mathcal E_{1}(\bm{\sigma})
 :=
 \left\{
 s\in\mathbb{R}\mid 
 \operatorname{Hom}_{L_1}
 \left(\bm{\sigma}_{N_1},|d_1|^{\frac52-s}\right)\ne0
 \right\},
\]
which is a finite set. Combining all the previous results, we get the following closed orbit reduction.

\begin{theorem}
\label{thm:closed-orbit-reduction}
Suppose $\bm{\sigma}\in\operatorname{Irr}(M_E)$ satisfies $\Hom_{\SL_{2,\alpha_i}(F)}(\bm{\sigma}, \bm{1})=0~(1\leq i\leq 3)$. Then the closed-orbit quotient induces a natural isomorphism
\[
 \operatorname{Hom}_{\rG_2(F)}(I_{P_E}(\bm{\sigma},s),\mathbf{1})
 \simeq
 \operatorname{Hom}_{\mathrm{GL}_2^{\Delta}(F)}
 \left(
 \bm{\sigma},|\det|^{\frac12-s}
 \right),\qquad s\in\mathbb{R} - \mathcal E_{1}(\bm{\sigma}).
\]
If moreover $1/2\notin\mathcal E_{1}(\bm{\sigma})$, then
\[
 \operatorname{Hom}_{\rG_2(F)}
 \left(I_{P_E}(\bm{\sigma},1/2),\mathbf{1}\right)
 \simeq
 \operatorname{Hom}_{\mathrm{GL}_2^{\Delta}(F)}
 (\bm{\sigma},\mathbf{1}).
\]
\end{theorem}

Now we consider the case we care about. Suppose $\bm{\sigma}\in \Irr(M_E)$ is a constituent of $I(\bm{\chi})$ for some unitary character $\bm{\chi}:T_M\longrightarrow \CC^1$, 
then every composition factor of the normalized Jacquet module $\bm{\sigma}_{N_1}\delta_{N_1}^{-1/2}$ is unitarizable. Since $\delta_{N_1}^{1/2}|_{L_1}=|d_1|^{3/2}$, we find that 
\begin{equation}\label{eq:vanishing-for-s-not-1} s\in\mathbb R\setminus\{1\}\quad\Longrightarrow \quad\Hom_{L_1}(\bm{\sigma}_{N_1},|d_1|^{5/2 - s})=0,\end{equation}
that is $\mathcal{E}_1(\bm{\sigma}) \subset \{1\}$. Suppose in addition that the central character of $\bm{\sigma}$ is trivial on $Z^\Delta \subset\mathrm{GL}_2^{\Delta}(F)$, then the closed-orbit Hom-space vanishes for real $s\ne1/2$, since $|\det(aI_2)|^{1/2-s}=|a|^{1-2s}$. Then as a special case of the above Theorem~\ref{thm:closed-orbit-reduction}, we get the following Corollary, which is the $\rG_2$-distinction result needed for determining the big theta in the next section.

\begin{corollary}
\label{cor:unitary-principal-series-reduction}
Let $\bm{\sigma}\in \Irr(M_E)$ be a constituent of $I(\bm{\chi})$ for some unitary character $\bm{\chi}:T_M\longrightarrow \CC^1$. Then for
$s\in \RR - \{1\}$, we have an isomorphism
\[
 \operatorname{Hom}_{\rG_2(F)}(I_{P_E}(\bm{\sigma},s),\mathbf{1})
 \simeq
 \operatorname{Hom}_{\mathrm{GL}_2^{\Delta}(F)}
 \left(
 \bm{\sigma},|\det|^{\frac12-s}
 \right).
\]
If the central character of $\bm{\sigma}$ is trivial on $Z^\Delta\subset \GL_2^{\Delta}(F)$, then we get
\[
 \operatorname{Hom}_{\rG_2(F)}(I_{P_E}(\bm{\sigma},s),\mathbf{1})
 \simeq
 \begin{cases}
 \operatorname{Hom}_{\mathrm{GL}_2^{\Delta}(F)}
 (\bm{\sigma},\mathbf{1}),&s=1/2,\\[4pt]
 0,&s\in\mathbb{R} - \left\{1/2,1\right\}.
 \end{cases}
\]
\end{corollary}

This is the $\rG_2(F)$-distinction input for our main results in the next section.

\section{Main results on big theta}
\label{sec:main-theta-results}
In this section, we determine the big theta $\Theta(\bm{\sigma})$ of a constituent $\bm{\sigma}$ of any unitary principal series, in terms of the Langlands classification. Based on the computation in \S\ref{sec:full-principal-series}, this is obtained essentially by the triality structure and the $\rG_2(F)$-distinction result established before.

\subsection{Langlands classification of the target}
\label{subsec:target-langlands}

Let $\bm\chi^\flat:T_H\longrightarrow\CC^1$ be a unitary character, with $\bm\chi:T_M\longrightarrow \CC^1$ its pullback to $T_M$, and 
\[ I(\bm\chi):=I_{\overline{B_M}}^{M_E}(\bm\chi)
 =\bigoplus_{\kappa\in\Irr(R_{\bm\chi})}\bm{\sigma}_\kappa.\]
 For $\kappa\in \Irr(R_{\bm{\chi}})$, we write
\[
 D(\bm\chi):=I_{Q_E}^{G_E}(\bm\chi^\natural),\qquad X(\kappa):= 
I_{P_E}(\bm{\sigma}_\kappa,1/2)= I_{P_E}^{G_E}
 \bigl(\bm{\sigma}_\kappa\otimes|\det|^{1/2}\bigr),
\]
and denote by $J(\kappa):=J_{P_E}(\bm{\sigma}_\kappa,1/2)$ the Langlands quotient of our standard module $X(\kappa)$. The main result of this subsection is the following.

\begin{theorem}
\label{thm:unitary-target-degenerate-series}
There is an isomorphism of $G_E$-modules
\[
 D(\bm\chi)\simeq
 \bigoplus_{\kappa\in\Irr(R_{\bm\chi})}J(\kappa).
\]
In particular, the length of $D(\bm\chi)$ is $|R_{\bm\chi}|$.
\end{theorem}

We first bound the length of $D({\bm{\chi}})$ using the theory of R-groups and Aubert dual. Let $\mathrm{St}_{L_E}$ be the Steinberg representation of $L_E$. We set
\[
 \delta_{\bm\chi}:=\operatorname{St}_{L_E}\otimes~\bm{\chi^\natural},
 \qquad
 T(\bm\chi):=I_{Q_E}^{G_E}(\delta_{\bm\chi}).
\]
To compute the R-group of $\delta_{\bm\chi}$, we let
\[ W(\bG_E,\bL_E):=N_W(W^{\bL_E})/W^{\bL_E}\]
and put
\begin{equation}\label{definition of W delta chi} W_{\delta_{\bm \chi}}:=\{w\in W(\bG_E,\bL_E) \mid ~{}^{w}\!\delta_{\bm{\chi}}\simeq \delta_{\bm{\chi}}\}. \end{equation}
To compute this stabilizer, consider the three roots
\[
 \beta_1=\alpha_0+\alpha_2+\alpha_3,\qquad
 \beta_2=\alpha_0+\alpha_1+\alpha_3,\qquad
 \beta_3=\alpha_0+\alpha_1+\alpha_2,
\]
which are pairwise orthogonal and orthogonal to $\alpha_0$, and denote by $s_{\beta_i}\in W = W^{\bG_E}$ the corresponding reflection. Then we have
\[
 W(\bG_E,\bL_E)
 =\langle w_{\beta_1},w_{\beta_2},w_{\beta_3}\rangle\simeq(\mathbb Z/2\mathbb Z)^3,
\]
where $w_{\beta_i}$ denotes the class of $s_{\beta_i}$. We identify each element of $W(\bG_E,\bL_E)$ with its unique representative fixing $\alpha_0$. Since $W^{\bL_E}$ acts trivially on $L_E/L_E^{\der}$, the relative Weyl group $W(\bG_E,\bL_E)$ acts naturally on this quotient.

Recall that we normalize the isomorphism $\bL_E\simeq (\GL_2\times \GG_m^3)^{\det}$ in \S\ref{subsec:spin8-parabolics} such that the induced isomorphism between $\bL_E/\bL_E^{\der}$ and $\GG_m^3$ is given by
\begin{equation}
  \label{normalize isom of LE}
  \bm{\omega}:=(\omega_1,\omega_2,\omega_3): \bL_E/\bL_E^{\der}\overset{\sim}{\longrightarrow} \GG_m^3,
\end{equation}
where $\omega_i$ is the $i$-th fundamental weight. Using the coordinates 
\[ t = t(a_1,a_2,a_3,c)\]
given in \eqref{coordinate of t} and the formula $\omega_i(t)=a_i~(1\leq i\leq 3)$ in \eqref{fundamental weights}, we have 
\[ w_{\beta_1}: t(a_1,a_2,a_3,c)\longmapsto t(a_1,a_1a_3^{-1},a_1a_2^{-1},ca_1a_2^{-1}a_3^{-1}),\]
and similarly for $w_{\beta_2},w_{\beta_3}$. Now we write our character $\bm{\chi}^{\natural}:L_E\longrightarrow \CC^1$ as
\[ \bm{\chi}^{\natural}: L_E\twoheadrightarrow L_E/L_E^{\der}\overset{\bm{\omega}}{\longrightarrow} (F^\times)^3 \xrightarrow{\chi_1\boxtimes \chi_2\boxtimes \chi_3} \CC^1, \]
then direct computation gives
\[ w_{\beta_1}(\bm{\chi}^{\natural}): L_E\twoheadrightarrow L_E/L_E^{\der}\overset{\bm{\omega}}{\longrightarrow} (F^\times)^3 \xrightarrow{(\chi_1\chi_2\chi_3)\boxtimes \chi_3^{-1}\boxtimes \chi_2^{-1}} \CC^1, \]
and similarly for $w_{\beta_2},w_{\beta_3}$. With these computations we can explicate the group $W_{\delta_{\bm{\chi}}}$ defined in \eqref{definition of W delta chi} as follows:
\begin{itemize}
  \item we set 
  \[ \eta_1=\chi_2\chi_3,\qquad \eta_2=\chi_1\chi_3,\qquad \eta_3=\chi_1\chi_2,\]
  then 
  \begin{equation}\label{formula of W delta chi}
 W_{\delta_{\bm\chi}}
 =\left\{w_{\beta,S}:=\prod_{i\in S}w_{\beta_i} \mid \eta_i^2=1\ (i\in S),\quad\prod_{i\in S}\eta_i=1\right\}.
\end{equation}
\end{itemize}
For each $1\leq i\leq 3$, the rank-one extension of $L_E$ in the direction
$\beta_i$ has derived root system
$\{\pm\alpha_0,\pm\beta_i\}$ of type $A_1\times A_1$.
The Steinberg factor in the $\alpha_0$-direction does not affect the rank-one Plancherel factor in the $\beta_i$-direction, whose inducing character is exactly $\bm\chi^\natural\circ\beta_i^\vee=\eta_i$. The split rank-one calculation (see Chapter~I, Sections~1 and~3 of \cite{keys-principal-series}, for example) for the definition of the R-group then gives
\[
 W^0_{\delta_{\bm\chi}}=\langle w_{\beta_i}\mid \eta_i=1\rangle,\qquad R_{\delta_{\bm\chi}}:
 =W_{\delta_{\bm\chi}}/W^0_{\delta_{\bm\chi}}.
\]

\begin{lemma}
\label{lem:target-commutant-bound}
We have
\[
 \operatorname{length}(D(\bm\chi))
 \leq\dim_{\CC}\End_{G_E}(D(\bm\chi))
 =|R_{\bm\chi}|.
\]
\end{lemma}

\begin{proof}
The Aubert dual operation exchanges $\bm\chi^\natural$ and $\delta_{\bm\chi}$ (up to sign). By Corollary~3.4 in \cite{ban-aubert-r-groups} on compatibility of R-groups and Aubert duality, we have an isomorphism
\[ \End_{G_E}(D(\bm\chi))\simeq \End_{G_E}(T(\bm\chi)),\]
and hence 
\[
 \dim\End_{G_E}(D(\bm\chi))
 =\dim\End_{G_E}(T(\bm\chi))=|R_{\delta_{\bm\chi}}|
\]
by the theory of R-groups. Since $D(\bm{\chi})$ is unitarizable and thus semisimple, the length of $D(\bm{\chi})$ is no larger than $\dim\End_{G_E}(D(\bm\chi))$. It remains to show $|R_{\delta_{\bm\chi}}|=|R_{\bm\chi}|$, and in fact the two R-groups are canonically isomorphic.

Recall that $\chi_1,\chi_2,\chi_3$ are the $\gamma$-coordinates of $\bm\chi^\flat$. Choose an extension $\bm\chi^\#=(\mu_1,\nu_1;\mu_2,\nu_2;\mu_3,\nu_3)$ of $\bm\chi$ as in \S\ref{subsec:coordinates}, then \eqref{overline Lambda coordinate} and the descent condition \eqref{descent condition} give
\[
 \eta_i=\chi_j\chi_k
 =\left(\prod_{r=1}^3\mu_r\nu_r\right)\mu_i\nu_i^{-1}
 =\xi_i,
 \qquad \{i,j,k\}=\{1,2,3\}.
\]
Comparing \eqref{formula of W chi} with \eqref{formula of W delta chi}, it is clear that the correspondence $w_S\mapsto w_{\beta,S}$ identifies $W_{\bm\chi}$ with $W_{\delta_{\bm\chi}}$ and carries $W_{\bm\chi}^0$ onto $W_{\delta_{\bm\chi}}^0$, hence an isomorphism
\[
 R_{\bm\chi}\xrightarrow{\sim}R_{\delta_{\bm\chi}},
 \qquad [w_S]\longmapsto[w_{\beta,S}].
\]
This completes the proof.
\end{proof}

By this lemma, in order to prove the theorem it suffices to show $\Hom_{G_E}(J(\kappa), D(\bm{\chi}))\neq 0$ for each $\kappa \in \Irr(R_{\bm{\chi}})$. This is a standard computation using geometric lemma. We let $w_0^{\bG_E}\in W$ (resp. $w_0^{\bL_E}\in W^{\bL_E}$) be the longest element in the Weyl group of $\bG_E$ (resp. $\bL_E$), and set
$$w_{\bQ_E} :=w_0^{\bG_E}w_0^{\bL_E}.$$
Since $\bm\chi^\natural$ is by definition $W^{\bL_E}$-invariant and $w_0^{\bG_E}(\bm{\chi}^{\natural}) = (\bm{\chi}^{\natural})^{-1}$, conjugation by $w_{\bQ_E}$ gives an isomorphism
\[
 D(\bm\chi)\simeq
 I_{\overline{Q_E}}^{G_E}\bigl((\bm\chi^\natural)^{-1}\bigr).
\]
Similarly, we also have an isomorphism 
\[ X(\kappa) := I_{P_E}(\bm{\sigma}_{\kappa}, 1/2)\simeq I_{\overline{P_E}}^{G_E}(\bm{\sigma}_{\kappa}\otimes |\det|^{-1/2})\]
since each $\bm{\sigma}_{\kappa}$ is self-dual (see \S\ref{subsec:unitary-packets}). Then by the second adjointness we have 
\begin{align*}
  \Hom_{G_E}(X(\kappa), D(\bm\chi)) & = \Hom_{G_E}(I^{G_E}_{\overline{P_E}}(\bm{\sigma}_{\kappa}\otimes|\det|^{-1/2}), D(\bm{\chi}))\\
  &\simeq \Hom_{M_E}(\bm{\sigma}_{\kappa}\otimes|\det|^{-1/2}, r_{P_E}\circ I_{Q_E}^{G_E}(\bm{\chi}^{\natural})).
\end{align*}
Note that for a standard module, its Langlands quotient is in fact the maximal semisimple quotient (i.e. the cosocle), hence
\[ \Hom_{G_E}(J(\kappa), D(\bm\chi))\simeq \Hom_{G_E}(X(\kappa), D(\bm\chi))\]
by semisimplicity of $ D(\bm\chi)$. In summary, we have an isomorphism
\begin{equation}
  \label{Hom J(kappa) D(chi) isomorphism}
  \Hom_{G_E}(J(\kappa), D(\bm\chi))\simeq\Hom_{M_E}(\bm{\sigma}_{\kappa}\otimes|\det|^{-1/2}, r_{P_E}\circ I_{Q_E}^{G_E}(\bm{\chi}^{\natural})).
\end{equation}

For the application of the geometric lemma
(\S 5.1 of \cite{renard}), we need double coset representatives for $W^{\bM_E}\backslash W/W^{\bL_E}$. Table~\ref{tab:weyl-double-cosets} lists the minimal representatives and their action on the simple root $\alpha_0$. 
\begin{table}[htbp]
\centering
\normalfont\small
\renewcommand{\arraystretch}{1.3}
\begin{tabular}{|c|c||c|c||c|c|}
\hline
\(w\)&\(w\alpha_0\)&\(w\)&\(w\alpha_0\)&\(w\)&\(w\alpha_0\)\\ \hline
\(1\)&\(\alpha_0\)
&\(01\)&\(\alpha_1\)
&\(02\)&\(\alpha_2\)\\
\(03\)&\(\alpha_3\)
&\(012\)&\(\alpha_0+\alpha_1+\alpha_2\)
&\(013\)&\(\alpha_0+\alpha_1+\alpha_3\)\\
\(023\)&\(\alpha_0+\alpha_2+\alpha_3\)
&\(0123\)&\(\beta_0\)
&\(01203\)&\(\alpha_0+\alpha_3\)\\
\(01302\)&\(\alpha_0+\alpha_2\)
&\(02301\)&\(\alpha_0+\alpha_1\)
&\(0120301\)&\(\alpha_2\)\\
\(0120302\)&\(\alpha_1\)
&\(0123012\)&\(\alpha_3\)
&\(01203012\)&
\(\alpha_0+\alpha_1+\alpha_2+\alpha_3\)\\ \hline
\end{tabular}
\par\vspace{6pt}
\caption{Weyl double coset representatives and $w\alpha_0$.}
\label{tab:weyl-double-cosets}
\end{table}
In Table~\ref{tab:weyl-double-cosets}, a word $i_1\cdots i_k$ denotes the product $s_{\alpha_{i_1}}\cdots s_{\alpha_{i_k}}$. 

\begin{proof}[Proof of Theorem~\ref{thm:unitary-target-degenerate-series}]
By \eqref{Hom J(kappa) D(chi) isomorphism}, it suffices to locate $\bm\sigma_\kappa\otimes|\det|^{-1/2}$ as a submodule of $r_{P_E}(D(\bm\chi))$. Applying the geometric lemma directly to $D(\bm\chi)=I_{Q_E}^{G_E}(\bm\chi^\natural)$, the graded pieces are
\begin{equation}\label{Vw}
 V_w=
 I_{M_E\cap wQ_Ew^{-1}}^{M_E}\circ w\circ  r_{L_E\cap w^{-1}P_Ew}^{L_E}
       (\bm\chi^\natural),
\end{equation}
where $w$ runs over the representatives in Table~\ref{tab:weyl-double-cosets}.

We put $z(a)=(aI_2,aI_2,aI_2)$ for $a\in F^\times$, and let $m(w)$ be
the coefficient of $\alpha_0$ in $w\alpha_0$. Then the action of $z(a)$ on
$V_w$ is the scalar
\[
 c_w(a)=(w\bm\chi^\natural)(z(a))
              |(w\alpha_0)(z(a))|^{-1/2}.
\]
 Indeed, we have two cases:
\begin{itemize}
  \item if $w\alpha_0\notin\Phi(\bM_E,\bT_M) = \{\pm \alpha_1,\pm \alpha_2,\pm \alpha_3\}$, then the inner Jacquet module in \eqref{Vw} is taken along the standard Borel of $L_E$, and hence contributes $|\alpha_0|^{-1/2}$;
  \item if $w\alpha_0=\alpha_i$, this Jacquet module step
is absent and the displayed modulus factor is $1$ on $z(a)$.
\end{itemize}
In particular, we get
\[|c_w(a)|=|a|^{-m(w)/2}\]
by unitarity of $\bm{\chi}^{\natural}$ and $\alpha_0(z(a))=a$, $\alpha_i(z(a))=1~(1\leq i\leq 3)$. 

Table~\ref{tab:weyl-double-cosets} shows that $m(w)\in \{0,1\}$ except for $w_{\star}=0123$, where $m(w_{\star})=2$. On the other hand, $z(a)$ acts on every $\bm\sigma_\kappa\otimes|\det|^{-1/2}$ by
$|a|^{-1}$. Thus only $w_{\star}$ can contribute to the required Hom space in \eqref{Hom J(kappa) D(chi) isomorphism}. For $w_{\star}$, direct calculations using \eqref{fundamental weights} and \eqref{gammai} give
\[
 M_E\cap w_{\star}Q_Ew_{\star}^{-1}=B_M,
 \qquad
 (w_{\star}\bm\chi^\natural)(t)
 =\prod_{i=1}^3\chi_i(\gamma_i(t))=\bm\chi(t).
\]
Since
$w_{\star}\alpha_0=\beta_0$ and $\beta_0(t)=\det(t)$, we obtain
\[
 V_{w_{\star}}\simeq I_{B_M}^{M_E}(\bm\chi)\otimes|\det|^{-1/2}
 \simeq I(\bm\chi)\otimes|\det|^{-1/2}.
\]
Since $\bm\chi(z(a))=1$, we have $c_{w_{\star}}(a)=|a|^{-1}$. Thus we get
\begin{equation}
 \label{eq:target-localized-jacquet}
r_{P_E}(D(\bm\chi))[z(a)=|a|^{-1}]
 \simeq I(\bm\chi)\otimes|\det|^{-1/2}\simeq\bigoplus_{\kappa\in\Irr(R_{\bm\chi})}
       \bm\sigma_\kappa\otimes|\det|^{-1/2},
\end{equation}
where $r_{P_E}(D(\bm\chi))[z(a)=|a|^{-1}]$ is the subspace of $r_{P_E}(D(\bm\chi))$ on which $z(a)$ acts by $|a|^{-1}$ for each $a\in F^\times$. This shows $\Hom_{G_E}(J(\kappa),D(\bm\chi))\ne0$ for every $\kappa$ and hence completes the proof.
\end{proof}

\subsection{The main results}
\label{subsec:maximal-order-four-matching}
Now we are ready to deduce our main results for big theta. Let $\bm\chi^\flat:T_H\longrightarrow\CC^1$ be a unitary character with  $\bm\chi:T_M\longrightarrow \CC^1$ its pullback to $T_M$, and we keep the notations introduced at the beginning of the previous subsection. Combining Theorem~\ref{thm:full-principal-series-theta}, Proposition~\ref{prop:full-theta-packet-consequences} and Theorem~\ref{thm:unitary-target-degenerate-series}, we first obtain the following.
\begin{proposition}
\label{prop:individual-theta-permutation}
There is a unique bijection
\[
 \Irr(R_{\bm\chi})\longrightarrow\Irr(R_{\bm\chi}),\qquad \kappa\longmapsto \kappa',
\]
such that 
\[
 \Theta(\bm{\sigma}_\kappa)
 \simeq J(\kappa')
 =J_{P_E}(\bm{\sigma}_{\kappa'},1/2),\qquad \kappa\in\Irr(R_{\bm\chi}).
\]
In particular, each big theta $\Theta(\bm{\sigma}_\kappa)$ is irreducible, self-dual and unitarizable.
\end{proposition}

\begin{proof}
By Theorem~\ref{thm:full-principal-series-theta} we have 
\[ \Theta(I(\bm{\chi}^{\flat}))\simeq I_{Q_E}^{G_E}(\bm{\chi}^{\natural})=D(\bm{\chi}),\]
and 
\[ \Theta(I(\bm{\chi}^{\flat}))\simeq \bigoplus_{\kappa\in\Irr(R_{\bm\chi})} \Theta(\bm{\sigma}_\kappa),\qquad D(\bm{\chi})\simeq  \bigoplus_{\kappa\in\Irr(R_{\bm\chi})} J(\kappa)\]
by additivity of big theta and Theorem~\ref{thm:unitary-target-degenerate-series}. Now Proposition~\ref{prop:full-theta-packet-consequences} gives $\Theta(\bm{\sigma}_\kappa)\neq 0$ for each $\kappa$, hence the result by length comparison.
\end{proof}

Our task is to determine the bijection $\kappa\longmapsto\kappa'$ described in the above proposition. Recall that $S_3$ acts on $M_E$ 
by permuting the three $\GL_2$-factors, and this induces an $S_3$-action on $\Irr(M_E)$. First suppose our packet $\{\bm{\sigma}_{\kappa}\}_{\kappa}$ is of order 4, then it is $S_3$-stable and 
\[
 {}^{\tau}\!\bm{\sigma}_\kappa\simeq\bm{\sigma}_{\tau(\kappa)}
 \qquad\tau\in S_3,\ \kappa\in\Irr(R_{\bm\chi}).
\]

by Lemma~\ref{prop:order-four-source-triality}. As explained in \S\ref{subsec:trilinear-triality}, the $S_3$-action on $M_E$ is the restriction of the outer triality action on $G_E$ to the Levi $M_E$, so we get the following.

\begin{corollary}\label{cor:triality-langlands-quotients}
Assume $|R_{\bm\chi}|=4$, then we have ${}^{\tau}\!J(\kappa)\simeq J({\tau(\kappa)})$ for $\tau\in S_3$ and $\kappa\in\Irr(R_{\bm\chi})$.
\end{corollary}
\begin{proof}
Triality preserves $P_E$ and the character $|\det|$ of its Levi, and commutes with normalized induction. Hence we have 
\[
 {}^{\tau}\!X(\kappa) = {}^{\tau}\!\left[I_{P_E}^{G_E}\bigl(\bm{\sigma}_\kappa\otimes|\det|^{1/2}\bigr)\right]
 \simeq I_{P_E}^{G_E}\bigl(({}^{\tau}\!\bm{\sigma}_\kappa)\otimes 
                      |\det|^{1/2}\bigr) 
 \simeq X({\tau(\kappa)}).
\]
The assertion follows, after taking the unique irreducible quotients.
\end{proof}

For $n\in N_{G_{J_B}}(H_B)\cap N_{G_{J_B}}(G_E)$ and $\bm{\sigma}\in \Irr(H_B)$, $\pi \in \Irr(G_E)$, we then have ${}^n\!\bm{\sigma}\in \Irr(H_B)$, ${}^n\!\pi \in \Irr(G_E)$ given by
$${}^{n}\!\bm{\sigma}(h)=\bm{\sigma}(n^{-1}hn),\qquad {}^{n}\!\pi(g)=\pi(n^{-1}gn),\qquad h\in H_B,~g\in G_E.$$
The compatibility of this action with big theta is obvious, as the following Lemma explains.

\begin{lemma}\label{lem:theta-normalizer-equivariance}
For $\bm{\sigma}\in\Irr(H_B)$ and $n\in N_{G_{J_B}}(H_B)\cap N_{G_{J_B}}(G_E)$, there is a $G_E$-module isomorphism
\[
 \Theta({}^{n}\!\bm{\sigma})\simeq{}^{n}\!\Theta(\bm{\sigma}).
\]
\end{lemma}
\begin{proof}
The canonical isomorphism $({}^{n}\!\bm{\sigma})^\vee\simeq {}^{n}\!(\bm{\sigma}^\vee)$ induces 
\[
 \Pi\otimes ({}^n\! \bm{\sigma})^{\vee}\simeq \Pi\otimes {}^n\!(\bm{\sigma}^{\vee})\simeq {}^n\! (\Pi\otimes \bm{\sigma}^{\vee}),
\]
where the last isomorphism uses the fact ${}^n\! \Pi\simeq \Pi$. Since $n$ normalizes $H_B$, taking $H_B$-coinvariants commutes with the action of $n$, hence 
\[\Theta({}^n\!\bm{\sigma}) = \left[{}^n\!(\Pi\otimes \bm{\sigma}^{\vee})\right]_{H_B}\simeq {}^n\!\left[(\Pi\otimes\bm{\sigma}^{\vee})_{H_B}\right]= {}^n\!\Theta(\bm{\sigma}).\]
\end{proof}

\begin{theorem}
\label{thm:maximal-order-four-exact-matching}
Suppose $|R_{\bm\chi}|\neq 2$, then we have
\begin{equation}\label{eq:maximal-exact-matching}
 \Theta(\bm{\sigma}_\kappa)\simeq J(\kappa),\qquad \kappa\in\Irr(R_{\bm\chi}).
\end{equation}
\end{theorem}
\begin{proof}
The case $|R_{\bm\chi}|=1$ is trivial, and suppose $|R_{\bm\chi}| = 4$. Let $\kappa\longmapsto \kappa'$ be the bijection characterized by $\Theta(\bm{\sigma}_\kappa)\simeq J(\kappa')$. 
Then by Corollary~\ref{cor:triality-langlands-quotients} together with Lemmas~\ref{lem:maximal-ambient-triality} and~\ref{lem:theta-normalizer-equivariance}, we have 
\begin{align*}
 J(\tau(\kappa)')
 &\simeq\Theta(\bm{\sigma}_{\tau(\kappa)})
  \simeq\Theta({}^{\tau}\!\bm{\sigma}_\kappa)\\
 &\simeq{}^{\tau}\!\Theta(\bm{\sigma}_\kappa)
  \simeq{}^{\tau}\!J({\kappa'})
  \simeq J(\tau(\kappa')),\qquad \tau \in S_3,
\end{align*}
i.e. $\tau(\kappa')=\tau(\kappa)'$ for  $\tau\in S_3$. This means the bijection $\kappa\longmapsto \kappa'$ is $S_3$-equivariant. But by \eqref{eq:order-four-s3-action}, the $S_3$-action on $\Irr(R_{\bm\chi})$ has one fixed point and acts on the other three elements by full permutation, thus the only $S_3$-equivariant bijection is the identity. This proves the assertion.
\end{proof}

We now turn to the order-two case.

\begin{theorem}
\label{thm:order-two-exact-matching}
Suppose $|R_{\bm\chi}|=2$, and let $\bm\sigma_{\kappa_0}$ be the
unique $\GL_2^\Delta(F)$-distinguished member of the packet $\{\bm{\sigma}_{\kappa}\}_{\kappa}$. Then we have
\[
 \Theta(\bm\sigma_{\mathbf1})\simeq J(\kappa_0),\qquad \Theta(\bm\sigma_{-\mathbf1})\simeq J(-\kappa_0).
\]
\end{theorem}

\begin{proof}
By Proposition~\ref{prop:individual-theta-permutation} $\Theta(\bm\sigma_{\mathbf1})\simeq J(\kappa)$ for some $\kappa$, which is irreducible and self-dual. Now we use the local period comparison: since $\bm{\sigma}_{\mathbf1}$ is $\mathfrak{w}_M = (\overline{U_H}, \psi_{\overline{U}})$-generic, Corollary~\ref{cor:generic-theta-g2-distinction} shows that
$$\Hom_{\rG_2(F)}(\Theta(\bm{\sigma}_{\mathbf1})^\vee, \mathbf1) \simeq \Hom_{\rG_2(F)}(J(\kappa),\mathbf1)\neq 0.$$
Since $J(\kappa)$ is the Langlands quotient of the standard module $I_{P_E}(\bm{\sigma}_{\kappa},1/2)$, we then get
$$\Hom_{\rG_2(F)}(I_{P_E}(\bm{\sigma}_{\kappa},1/2), \mathbf1) \neq 0.$$
Now we apply Corollary~\ref{cor:unitary-principal-series-reduction}: there is an isomorphism 
$$0\neq \Hom_{\rG_2(F)}(I_{P_E}(\bm{\sigma}_{\kappa},1/2), \mathbf1) \simeq \Hom_{\GL_2^{\Delta}(F)}(\bm{\sigma}_{\kappa},\mathbf1),$$
thus $\bm{\sigma}_{\kappa}=\bm{\sigma}_{\kappa_0}$ is the unique $\GL_2^{\Delta}(F)$-distinguished member in the L-packet $\{\bm{\sigma}_{\kappa}\}_{\kappa}$.
\end{proof}

We can explicate this with the classification in \S\ref{sec:representations-me}. Identify $\Irr(R_{\bm\chi})$ with $\{\pm1\}$ by evaluation at the nontrivial element of $R_{\bm\chi}\simeq \ZZ/2\ZZ$, so that $\bm\sigma_{\mathbf1} = \bm\sigma_{+1}$ is the $\mathfrak{w}_M$-generic member. We have two cases:
\begin{itemize}
\item In type I, up to permutation $\xi_1=\xi_2=\xi\ne\mathbf1$, $\xi^2=\mathbf1$, and
$\xi_3\ne\xi$; we put $s=\xi(-1)$.
\item In type II, the three $\xi_i$ are distinct nontrivial quadratic
characters with $\xi_1\xi_2\xi_3=\mathbf1$; we put
\[
 s=\prod_{i=1}^3\varepsilon\left(\tfrac12,\xi_i,\psi\right)\in \{\pm 1\}.
\]
\end{itemize}
Then the main results of \cite{wang} (recalled in \S\ref{subsec:trilinear-triality}) state that the $\GL_2^\Delta(F)$-distinguished member is exactly $\bm\sigma_s$, and thus
\[
 \Theta(\bm\sigma_{\mathbf1})\simeq J(s),
 \qquad
 \Theta(\bm\sigma_{-\mathbf1})\simeq J(-s).
\]

\subsection{Supplements}
\label{subsec:spherical-supplements}
Recall in \S\ref{subsec:spin8-parabolics} we have fixed a pinning of the split group $\bG_E\simeq \Spin_8$. Taking the Chevalley model $\mathcal{G}_E$ (resp. $\mathcal{M}_E$) of $\bG_E$ (resp. $\bM_E$) corresponding to this pinning, we get a hyperspecial maximal compact $K_G$ (resp. $K_M$) of $G_E$ (resp. $M_E$), with the relation $K_G\cap M_E = K_M$. Since the identification $\bM_E= (\GL_2^3)^{\det}$ fixed in \S\ref{subsec:spin8-parabolics} is determined by the pinning, we have $K_M = (\GL_2^3(\cO_F))^{\det}$, and we set $K_H\subset H_B$ to be the image of $K_M$ under $H_B = M_E/\Delta F^\times$ (see \eqref{ME HB isomorphism}).

In the introduction, we have explained that the Sakellaridis--Venkatesh dual data \cite{sakellaridis-venkatesh} of the $\bG_E$-spherical variety $\bX= \rG_2\backslash \bG_E$ can be specified as follows. The dual group of $\bG_E$ is  $\widehat G=\PGSO_8$. The dual group of the $\bG_E$-spherical variety $\bX$ is
\[
 \widehat G_X=\widehat H=(\SL_2^{(1)}\times \SL_2^{(2)}\times \SL_2^{(3)})/\mu_2^2,\qquad
 \mu_2^2 :=\{(\varepsilon_1I_2,\varepsilon_2I_2,\varepsilon_3I_2)\mid 
       \varepsilon_i\in\{\pm1\},\ \varepsilon_1\varepsilon_2\varepsilon_3=1\},
\]
where the notation $\SL_2^{(i)}$ simply indicates ``the $i$-th factor". The distinguished morphism 
\[
 \iota=\iota_{\bX}:\widehat G_X\times\SL_2^A\longrightarrow\widehat G
\]
for $\bX$ is given by sending the Arthur $\SL_2^A$ to the root $\SL_2$ of $\beta_0^\vee$, and sending $\SL_2^{(i)}$ to the root $\SL_2$ for $\alpha_i^\vee$, which we denote by
\[ \iota(\SL_2^A) = \SL_{2,\beta_0^\vee},\qquad \iota(\SL_2^{(i)}) = \SL_{2,\alpha_i^\vee}~(1\leq i\leq 3).\]
(See for example, \S~9 and Table~3 in \cite{knop-schalke}, in the context of Lie algebras.) Here we recall  $$\beta_0=2\alpha_0+\alpha_1+\alpha_2+\alpha_3,$$ 
is the highest root of $\bG_E$, and we identify coroots of $\bG_E$ with roots of $\widehat{G}$ (via the fixed pinning).

Let $\phi:W_F\longrightarrow \widehat{G}_X$ be a tempered L-parameter. Then we get an induced Arthur parameter
\[ \iota_*(\phi):L_F\times \SL_2^A\longrightarrow \widehat{G}\]
defined by
\[
(w,h)\longmapsto \iota(\phi(w),h),\qquad w\in L_F,~h\in \SL_2^A.\]

\begin{proposition}\label{prop:spherical-theta-satake}
Let $\bm\sigma$ be an irreducible tempered $K_H$-spherical representation of $H_B$ with unramified L-parameter $\phi_{\bm\sigma}:W_F\longrightarrow \widehat{H}_B = \widehat{G}_{\bX}$. Then $\Theta(\bm\sigma)=\theta(\bm\sigma)\simeq J_{P_E}(\bm\sigma,1/2)$ is the $K_G$-spherical irreducible representation with Satake parameter
\[
\iota_{*}(\phi_{\bm{\sigma}})\bigl(\Frob,\diag(q^{-1/2},q^{1/2})\bigr),
\]
i.e. the spherical member in the conjectural A-packet for $\iota_{*}(\phi_{\bm{\sigma}})$.
\end{proposition}
\begin{proof}
Inflated to $M_E$, $\bm\sigma$ is the unique $K_M$-spherical constituent of an unramified unitary principal series. If the L-packet of $\phi_{\bm\sigma}$ is not of order two, then $\Theta(\bm{\sigma}) = J_{P_E}(\bm\sigma,1/2)$ by \eqref{eq:maximal-exact-matching}. Otherwise by the explanation in \S 3.3 of \cite{wang}, the unramified $\bm{\sigma}$ is indeed also $\mathfrak{w}_M$-generic. Then Theorem~\ref{thm:order-two-exact-matching} gives us $\Theta(\bm{\sigma}) = J_{P_E}(\bm{\sigma}_{\kappa_0},1/2)$, where $\bm{\sigma}_{\kappa_0}$ is the unique $\GL_2^{\Delta}(F)$-distinguished member in the L-packet. But by D. Prasad's theorem the $\GL_2^{\Delta}(F)$-distinguished $\bm{\sigma}_{\kappa_0}$ is unramified, hence equal to $\bm{\sigma}$. In summary, we do have $\Theta(\bm{\sigma}) = J_{P_E}(\bm{\sigma},1/2)$ for any spherical tempered $\bm{\sigma}$.

Since $K_G\cap M_E = K_M$ and $\bm{\sigma}$ is $K_M$-spherical, the Langlands quotient $\Theta(\bm{\sigma}) = J_{P_E}(\bm{\sigma},1/2)$ is $K_G$-spherical by Proposition~3.6.2 of \cite{labesse-unramified-quotients}. 

Choose unramified $\bm\chi:T_M\longrightarrow \CC^1$ with $\bm\sigma\hookrightarrow I_{B_M}^{M_E}(\bm\chi)$. The dual element $s_{\bm\chi}\in\widehat T_M$ represents the semisimple conjugacy class of $\phi_{\bm\sigma}(\Frob)\in \widehat{H}_B\subset \widehat M_E$.
Induction in stages gives
\[
 I_{P_E}(\bm\sigma,1/2)\hookrightarrow
 I_{B_G}(\bm\chi\,|\det|^{1/2}),
\]
where $B_G$ is the standard Borel of $G_E$. Now the point is that we have $\det|_{T_M}=\beta_0$ by \eqref{simple root coordinate}, while $\beta_0$ is the diagonal cocharacter of the highest-root $\SL_2^A$ in $\widehat G$. We then get
\[
 s_{\bm\chi}\,\beta_0(q^{-1/2})
 = \iota_*(\phi_{\bm\sigma})\bigl(\Frob,\diag(q^{-1/2},q^{1/2})\bigr),
\]
which is the associated L-parameter $w\mapsto\iota_*(\phi_{\bm\sigma})(w,\diag(|w|^{1/2},|w|^{-1/2}))$ evaluated at $\Frob$. 
\end{proof}

We also want to correct some errors in the paper \cite{weissman-d4}. Weissman worked with the dual pair $\SL_2^3\times \Spin_8$ in the simply connected $\rE_7$, and eventually he deduced that the small theta of a regular tempered unramified principal series of $\SL_2^3(F)$ is a tempered representation of $\Spin_8(F)$ (which he called ``centrifugal" in Definition 4.7 of \cite{weissman-d4}). His errors are twofold.
\begin{enumerate}
  \item First, let $\bm{\chi}=(\chi_1,\chi_2,\chi_3):(F^\times)^3\longrightarrow \CC^\times$ be a character of $(F^\times)^3$ and 
  \[ \bm{\chi}^{\natural}: L_E\twoheadrightarrow (F^\times)^3 \overset{\bm{\chi}}{\longrightarrow} \CC^\times\]
  its pullback to $L_E$ following our normalized isomorphism $\bL_E\simeq (\GL_2\times \GG_m^3)^{\det}$. Suppose $\bm{\chi}$ is unramified and unitary, we put
  \[ \bm{\lambda}=(\chi_2\chi_3,\chi_3\chi_1,\chi_1\chi_2)\]
  and denote by $\bm{\sigma}(\bm{\chi})$ the unramified principal series of $\SL_2^3(F)$ induced from $\bm{\lambda}$ in the usual sense (not $\bm{\chi}$ because the isomorphism between the maximal torus of $\SL_2^3$ or $\bH_B$ and $\GG_m^3$ is given by \eqref{gammai}; compare this with \eqref{bm eta flat} \eqref{bm eta natural}). Assume $\bm{\lambda}$ is regular, then Weissman essentially computed that the small theta $\theta(\bm{\sigma}(\bm{\chi}))$ is a quotient of $I_{Q_E}^{G_E}(\bm{\lambda}^{\natural}\delta_{Q_E}^{-3/2})$ in our notations (proof of Theorem 4.10 \cite{weissman-d4}; his notation was $\mathrm{Ind}_{{P}_{1,1,1}}^{G}(\chi_1(t_1)\chi_2(t_2)\chi_3(t_3)|t_1t_2t_3|^{-3})$).

  The correct result should be $I_{Q_E}^{G_E}(\bm{\chi}^{\natural})$, so neither the unitary part nor the real part is true. Without entering into details, we only point out that for the imaginary part all $\rho_1(t_1),\rho_2(t_2),\rho_3(t_3)$ in Table 2 \cite[p.~874]{weissman-d4} should be replaced by $\rho_1(t_2 t_3),\rho_2(t_3t_1),\rho_3(t_1 t_2)$, while for the real part  ``$-3$" should be replaced by ``$+3/2$" obtained in his fiber computation. The reader can compare pp. 872 - 874 of \cite{weissman-d4} with \eqref{gammai}, Proposition~\ref{Ccinfty(Omega S perp) as TH x GE module} and \eqref{BH QE modulus character relation} \eqref{bm eta flat} \eqref{bm eta natural} in this paper.
  \item  Next, in Definition 4.7 of \cite{weissman-d4} he defined the notion of ``centrifugal" spherical representation, which is tempered. Then in the forthcoming Proposition 4.8, he wrongly deduced that the spherical constituent of $I_{Q_E}^{G_E}(\bm{\chi}^{\natural}\delta_{Q_E}^{-3/2})$ is tempered, while the two-line proof of Proposition 4.8: ``this follows from inducing in stages, and an elementary computation of the modular character for $P_{1,1,1}$". (We should also mention that in Proposition 4.8 the ``$P_{1,1,1}$" was misprinted as ``$\overline{P}_{1,1,1}$"; otherwise Theorem 4.10 was talking about an induced module irrelevant to the previous context.)
\end{enumerate}

Finally, we remark that Theorem~\ref{thm:full-principal-series-theta} gives big theta $\Theta(I(\bm{\chi}^{\flat}))\simeq I_{Q_E}^{G_E}(\bm{\chi}^{\natural})$ for much more general characters $\bm{\chi}^{\flat}: T_H \longrightarrow \CC^\times$ (which form a Zariski dense open subset in the set of all characters). The remaining difficulties for a complete result are mainly distinction among L-packet members and the Langlands classification, which can be very technical in general but not quite essential.

\section{A multiplicity two example for $(\Spin_8,\rG_2)$}
\label{sec:counterexample}
Suppose $\bm{\sigma}\in \Irr(M_E)$ is a constituent of a unitary principal series, with central character trivial on $\Delta F^\times$. In \S\ref{sec:g2-distinction} we have got a thorough understanding of $\operatorname{Hom}_{\rG_2(F)}(I_{P_E}(\bm{\sigma},s),\mathbf{1})$ when $s\neq 1$. It turns out that the behavior of $\operatorname{Hom}_{\rG_2(F)}(I_{P_E}(\bm{\sigma},1),\mathbf{1})$ is particularly interesting. In this section, we shall give an example of $\bm{\sigma}$ such that 
\[ \dim \operatorname{Hom}_{\rG_2(F)}(I_{P_E}(\bm{\sigma},1),\mathbf{1}) = \dim \operatorname{Hom}_{\rG_2(F)}(J_{P_E}(\bm{\sigma},1),\mathbf{1}) =2,\]
so that the Langlands quotient $\pi = J_{P_E}(\bm{\sigma},1)\in \Irr(G_E)$ gives a counterexample to multiplicity one for the spherical pair $(\Spin_8,\rG_2)$.

We write algebraic characters additively for the convenience of Weyl group calculations.
\subsection{Construction of the example}
\label{subsec:example-construction}
Let $\bP = \bM\bN$ be the standard parabolic corresponding to the subset $\{\alpha_0,\alpha_1\}$ of simple roots (i.e. $\alpha_0,\alpha_1$ ``appear" in $\bM$). For $0\leq i\leq 3$, we denote by $\omega_i \in X^*(\bT_{M})$ the $i$-th fundamental weight. We fix an isomorphism 
\[ \bM\simeq \GL_3\times \GL_1,\]
normalized by the following:
\begin{itemize}
  \item the character $\GL_3\times \GL_1\ni (m,z)\longmapsto \det(m)$ corresponds to the character $\omega_2+\omega_3$ of $\bM$;
  \item the character $\GL_3\times \GL_1\ni (m,z)\longmapsto z$ corresponds to the character $\omega_3$ of $\bM$.
\end{itemize}
Here as usual, the inclusion $\bT_M \hookrightarrow \bM$ induces an injection $X^*(\bM)\hookrightarrow X^*(\bT_M)$, and for $\eta \in X^*(\bT_M)$ lying in the image of $X^*(\bM)\hookrightarrow X^*(\bT_M)$ we also regard $\eta$ as an element of $X^*(\bM)$.

For convenience, we write $d_{\bM}:=\omega_2 + \omega_3$. The modulus character of $P$ is then given by
\begin{equation}\label{eq:A2 modulus character}
  \delta_P=|d_{\bM}|^4.
\end{equation}
Now let $\chi:F^\times\to\CC^1$ be a unitary character, we introduce the character
\begin{equation}\label{eq:ce-lambda-chi}
 \lambda_{\chi}:= \chi \circ d_{\bM}: M \longrightarrow F^\times \longrightarrow \CC^1
\end{equation}
of $M$ and then set 
\[\pi_\chi=I_P^G(\lambda_\chi).\]
Note that through our normalized isomorphism $M\simeq \GL_3(F)\times F^\times$, this character reads
\[ \lambda_\chi: \GL_3(F)\times F^\times \ni (m,z)\longmapsto \chi(\det(m))\in \CC^1.\]
We shall first prove the following irreducibility result.

\begin{proposition}\label{prop:ce-irreducible}
If $\chi^2\neq \mathbf{1}$, then the representation $\pi_\chi$ is irreducible.
\end{proposition}

In order to do computations, we fix a standard choice of orthogonal weights $\varepsilon_i\in X^*(\bT_M)$ ($1\leq i\leq4$) characterized by
\[ \alpha_1 = \varepsilon_1-\varepsilon_2,\qquad \alpha_0 = \varepsilon_2 - \varepsilon_3,\qquad \alpha_2 = \varepsilon_3 - \varepsilon_4,\qquad \alpha_3 = \varepsilon_3 + \varepsilon_4,\]
so that the fundamental weights are 
\[ \omega_1 = \varepsilon_1,\qquad \omega_0 = \varepsilon_1 + \varepsilon_2,\qquad \omega_2 = \frac{1}{2}(\varepsilon_1 + \varepsilon_2 + \varepsilon_3 - \varepsilon_4),\qquad \omega_3 = \frac{1}{2}(\varepsilon_1 + \varepsilon_2 + \varepsilon_3 + \varepsilon_4).\] 
Given characters $\chi_i:F^\times \longrightarrow \CC^\times$, we use the notation
\[ (\chi_1,\chi_2,\chi_3,\chi_4): T_M\longrightarrow \CC^\times,\qquad t \longmapsto \prod_{i=1}^4 \chi_i(\varepsilon_i(t)).\]
\begin{remark}
  \setlength{\emergencystretch}{2em}Since $\langle \varepsilon_1,\varepsilon_2 , \varepsilon_3,\varepsilon_4\rangle$ is a sublattice of $X^*(\bT_M)$ of index 2, the above characters of the form $(\chi_1,\chi_2,\chi_3,\chi_4)$ do not exhaust all smooth characters 
(in particular, they are trivial on $(\bigcap_{i=1}^4\ker\varepsilon_i)(F)\simeq\mu_2(F)$). There is also an ambiguity on quadratic twists: for any $\eta$ with $\eta^2=\mathbf{1}$, we have $(\chi_1,\chi_2,\chi_3,\chi_4)=(\eta\chi_1,\eta\chi_2,\eta\chi_3,\eta\chi_4)$. But the advantage of such choice of coordinates (rather than fundamental weights) is that the Weyl group $W^{\bM} = W(\bM,\bT_{M})\simeq S_3$ then permutes the first three coordinates and fixes $\varepsilon_4$, which is convenient for our purposes.
\end{remark}

\begin{lemma}\label{stabilizer of theta}
   Let $\theta:=\lambda_{\chi}|_{T_M}$ be the restriction of $\lambda_{\chi}$ to the maximal torus $T_M$ and assume $\chi^2\ne\mathbf1$, then 
  \[ \theta=(\chi,\chi,\chi,\mathbf1)\qquad\text{and}\qquad \Stab_W(\theta)=W^{\bM}.\]
\end{lemma}
\begin{proof}
By definition 
$$ \lambda_{\chi} = \chi \circ d_{\bM}= \chi \circ (\omega_2+\omega_3) = \chi \circ (\varepsilon_1+\varepsilon_2+\varepsilon_3),$$
hence $\theta=(\chi,\chi,\chi,\mathbf1)$ in our coordinates. Since $W^{\bM}\simeq S_3$ permutes the first three coordinates, it is clear that $W^{\bM}$ fixes $\theta$. Now suppose $w\theta=\theta$ for some $w\in W$. We first write
\[
 wd_{\bM}= w(\varepsilon_1 + \varepsilon_2 + \varepsilon_3)=\sum_{i=1}^4 a_i\varepsilon_i,\qquad 
\]
where the coefficients $a_i$ consist of three signs and one zero. Evaluating
$w\theta=\theta$ on $\alpha_1^\vee$ (resp.$\alpha_0^\vee$) gives $\chi^{a_1-a_2}=\mathbf{1}$ (resp. $\chi^{a_2-a_3}=\mathbf1$). Since $a_1 - a_2, a_2- a_3\in \{0,\pm 1, \pm 2\}$ and by assumption $\chi^2\ne\mathbf1$, we get 
$$a_1=a_2=a_3=a\in\{\pm1\}\qquad \text{and}\qquad a_4=0.$$
Evaluating $w\theta=\theta$ on $\alpha_2^\vee$ now gives $\chi^a=\chi$, hence $a=1$. Thus $wd_{\bM}=d_{\bM}$, whose stabilizer among even signed permutations is precisely $W^{\bM}$.
\end{proof}

\begin{proof}[Proof of Proposition~\ref{prop:ce-irreducible}]
For a representative $w\in W^{\bM}\backslash W/W^{\bM}$, put
\[
 Q_w=M\cap wPw^{-1},\qquad R_w=M\cap w^{-1}Pw,\qquad
 L_w=M\cap wMw^{-1}.
\]
The geometric lemma gives a filtration of $r_P^G(\pi_\chi)=r_P^G\circ I_P^G(\lambda_\chi)$, whose graded piece associated to $w\in W^{\bM}\backslash W/W^{\bM}$ is
$$C_w=I_{Q_w}^{M}\circ w\circ r_{R_w}^{M}(\lambda_\chi).$$
Since $\lambda_\chi$ is a character, we have $r_{R_w}^{M}(\lambda_\chi) = \delta_{R_w}^{-1/2}\lambda_\chi$. Then by the second adjointness we have an isomorphism
\[
 \Hom_M(C_w,\lambda_\chi)\simeq
 \Hom_{L_w}\!\left(w(\delta_{R_w}^{-1/2}\lambda_\chi),\delta_{Q_w}^{1/2}\lambda_\chi\right).
\]
A necessary condition for the right Hom-space to be nonzero is 
$$w(\delta_{R_w}^{-1/2}\lambda_\chi)|_{T_M}= \delta_{Q_w}^{1/2}\lambda_\chi|_{T_M}.$$
Since $\lambda_\chi$ is unitary and $\delta_{R_w}^{-1/2}, \delta_{Q_w}^{1/2}$ are real valued, this further implies $w \lambda_\chi = \lambda_\chi$. Now by Lemma~\ref{stabilizer of theta}, we then find $w \in W^{\bM}$.

In summary, we have proved that if $w\in W^{\bM}\backslash W/W^{\bM}$ does not represent the trivial double coset $W^{\bM}$, then $\Hom_M(C_w,\lambda_\chi) = 0$. For $w= 1$, we have $R_w = Q_w = M$ and 
\[ \Hom_M(C_w,\lambda_\chi) = \Hom_M(\lambda_\chi,\lambda_\chi)\simeq \CC, \]
which then gives 
\[
 \dim\End_G(\pi_\chi)
 =\dim\Hom_M(r_P^G(\pi_\chi),\lambda_\chi)= \dim \Hom_M(\lambda_\chi,\lambda_\chi) = 1.
\]
Since $\pi_{\chi}$ is unitarizable of 
finite length, it is semisimple and hence irreducible.
\end{proof}

Now we suppose our unitary character $\chi: F^\times \longrightarrow \CC^1$ satisfies $\chi^2\neq \mathbf{1}$. We define 
\begin{equation}\label{eq:ce-Heisenberg-coefficient}
 \bm{\sigma}_\chi^{\#}:= (\chi^{-2}\times \mathbf{1})\boxtimes (\chi\times \mathbf{1})\boxtimes (\chi\times \mathbf{1}) \in \Irr(\GL_2^3(F)),\qquad \bm{\sigma}_{\chi}:=\bm{\sigma}_{\chi}^{\#}|_{M_E}.
\end{equation}
By the results recalled in \S\ref{subsec:unitary-packets}, the unitary principal series  $\bm{\sigma}_{\chi}^{\#}$ remains irreducible when restricted to $M_E$, i.e. $\bm{\sigma}_{\chi}\in \Irr(M_E)$. Note that the central character of  $\bm{\sigma}_{\chi}$ is trivial on $\Delta F^\times$. We also write 
\begin{equation}
  \label{eta chi}
  \eta_\chi:=(\chi\nu, \chi,\chi\nu^{-1},\mathbf{1}) = 
(\delta_{B\cap M}^{1/2} \lambda_\chi)|_{T_M}.
\end{equation}
Via induction in stages, we have 
\[ I_B^{G_E}(\eta_\chi) \simeq I_{P}^{G_E}\circ I_{B\cap M}^M(\eta_{\chi}),\]
and the representation $I_{B\cap M}^M(\eta_{\chi})$ of $M$ is very familiar to us. Under our normalized isomorphism $M\simeq \GL_3(F)\times F^\times$, let us denote by $B_3$ the standard upper triangular Borel of $\GL_3(F)$, then 
\begin{equation}\label{I GL(3) description} I_{B\cap M}^M(\eta_{\chi}) \simeq I_{B_3}^{\GL_3(F)}(\chi\nu\boxtimes \chi\boxtimes \chi\nu^{-1}) \boxtimes \mathbf{1}\end{equation}
and its unique irreducible quotient is exactly the character $\lambda_\chi$ of $M$. Thus we have a quotient map
\[ I_{B}^{G_E}(\eta_\chi) \twoheadrightarrow \pi_\chi \]
after applying induction $I_{P}^{G_E}(-)$. The following proposition shows that $I_{B}^{G_E}(\eta_\chi), \pi_\chi$ are just another realization of $I_{P_E}(\bm{\sigma}_\chi,1),J_{P_E}(\bm{\sigma}_{\chi},1)$.

\begin{proposition}\label{prop:ce-Langlands}
We have isomorphisms
\[
 I_{B}^{G_E}(\eta_\chi)\simeq I_{P_E}(\bm{\sigma}_\chi,1),\qquad \pi_\chi\simeq J_{P_E}(\bm{\sigma}_{\chi},1).
\]
\end{proposition}
\begin{proof}
Let $s_{\alpha_i}$ be the simple reflection associated to $\alpha_i$. Direct computation gives
\[
\begin{aligned}
\eta_1:=s_{\alpha_3}\eta_\chi
   &=(\chi\nu,\chi,\mathbf1,\chi^{-1}\nu), & \eta_2:=s_{\alpha_2}\eta_1
   &=(\chi\nu,\chi,\chi^{-1}\nu,\mathbf1),\\
\eta_3:=s_{\alpha_0}\eta_2
   &=(\chi\nu,\chi^{-1}\nu,\chi,\mathbf1), & \eta_\chi':=s_{\alpha_1}\eta_3
   &=(\chi^{-1}\nu,\chi\nu,\chi,\mathbf1).
\end{aligned}
\]
The standard Levi with roots $\{\pm\alpha_i\}$ is isomorphic
to $\GL_2\times\mathbb G_m^2$. For a character $\rho$ of $T_M$, if $\rho\circ\alpha_i^\vee\neq \nu^{\pm1}$, then the normalized rank 1 intertwining operator gives an isomorphism $I_B^G(\rho)\simeq I_B^G(s_{\alpha_i}\rho)$. In our current example, we have
\[
 \eta_\chi\circ\alpha_3^\vee=\chi\nu^{-1},
 \qquad
 \eta_1\circ\alpha_2^\vee=\chi\nu^{-1},
 \qquad
 \eta_2\circ\alpha_0^\vee=\chi^2\nu^{-1},
 \qquad
 \eta_3\circ\alpha_1^\vee=\chi^2.
\]
Since $\chi$ is unitary and $\chi^2\ne\mathbf1$, none of these characters is $\nu^{\pm1}$, so the composite gives an isomorphism $I_B^G(\eta_\chi')\simeq I_B^G(\eta_\chi)$.

Now we can show that $I_B^G(\eta_\chi')\simeq I_{P_E}(\bm{\sigma}_{\chi},1)$ by direct computation. For the coordinate $t=t(a_1,a_2,a_3,c)$ of an element in $T_M$ given in \eqref{coordinate of t}, the fundamental-weight formulae \eqref{fundamental weights} give
\[
 (\varepsilon_1(t),\varepsilon_2(t),\varepsilon_3(t),\varepsilon_4(t))
 =(a_1,c a_1^{-1},c^{-1}a_2a_3,a_2^{-1}a_3).
\]
Consequently, we get
\[
 \eta_\chi'(t)
 =(\chi^{-1}\nu)(a_1)(\chi\nu)(c/a_1)\chi(a_2a_3/c)
 =|c|\,\chi(a_1^{-2}a_2a_3).
\]
As $c=\det(t)$, this means 
$\eta'_\chi=\bm{\tau}|\det|$, where
\[
 \bm{\tau}=(\chi^{-2},\mathbf1;\chi,\mathbf1;\chi,\mathbf1)|_{T_M}.
\]
Thus the principal series $I_{B_M}^{M_E}(\bm{\tau})$ is exactly 
$\bm{\sigma}_{\chi}$ defined above. Now induction in stages yields
\[
I_B^G(\eta'_\chi)
 \simeq I_{P_E}^G\!\left(
 I_{B_M}^{M_E}(\bm{\tau})\otimes|\det|\right)\simeq I_{P_E}(\bm\sigma_\chi,1).
\]
Combining the above, we get a nonzero quotient map $I_{P_E}(\bm\sigma_\chi,1)\twoheadrightarrow\pi_\chi$. Since the standard module $I_{P_E}(\bm\sigma_\chi,1)$ has a unique irreducible quotient $J_{P_E}(\bm\sigma_\chi,1)$, the proof is complete.
\end{proof}

Let us denote our Langlands quotient map by
\[
 q_\chi:I_{P_E}(\bm{\sigma}_\chi,1)
       \twoheadrightarrow J_{P_E}(\bm{\sigma}_\chi,1).
\]
The above result also enables us to give a very handy description of the kernel of $q_{\chi}$. Based on the explicit description \eqref{I GL(3) description}, we first record the following fact.

\begin{lemma}\label{lem:ce-GL3-quotient}
The quotient of $I_{B_3}^{\GL_3(F)}(\nu\boxtimes \mathbf1\boxtimes \nu^{-1})$ by the submodule 
\[ I_{P_{2,1}}^{\GL_3(F)}\left((\mathrm{St}\otimes \nu^{1/2})\boxtimes \nu^{-1}\right)+ I_{P_{1,2}}^{\GL_3(F)}\left(\nu^{1}\boxtimes (\mathrm{St}\otimes \nu^{-1/2})\right)\]
is the trivial representation $\mathbf{1}$ of $\GL_3(F)$. Here $P_{2,1}$ (resp. $P_{1,2}$) is the standard parabolic of $\GL_3(F)$ corresponding to the partition $(2,1)$ (resp. $(1,2)$).
\end{lemma}

\begin{proof}
Write $I=I_{B_3}^{\GL_3(F)}(\nu\boxtimes \mathbf1\boxtimes \nu^{-1})$ and let $U_0,U_1$ be the two submodules in the statement. We have 
\[ r_{B_3}(I)=\bigoplus_{w\in S_3} w(\nu\boxtimes \mathbf{1}\boxtimes\nu^{-1}),\]
where $r_{B_3}(-)$ is the normalized Jacquet functor and $w\in S_3$ acts by permutation on the character. The characters appearing in $r_{B_3}(U_0)$ (resp. $r_{B_3}(U_1)$) are
the three shuffles preserving the order of $(\nu,\mathbf1)$ (resp. $(\mathbf1,\nu^{-1})$), and hence we have
\[
 r_{B_3}\bigl(I/(U_0+U_1)\bigr)
 \simeq\nu^{-1}\boxtimes\mathbf1\boxtimes\nu.
\]
Since $\mathbf1$ is the only constituent of $I$ whose (semisimplified) Jacquet module contains $\nu^{-1}\boxtimes\mathbf1\boxtimes\nu$, hence $I/(U_0+U_1)\simeq \mathbf1$.
\end{proof}

Through the isomorphism \eqref{I GL(3) description}, we denote the submodule 
\[
\begin{aligned}
 &\left[(\chi\circ\det)\otimes
 I_{P_{2,1}}^{\GL_3(F)}\left(
 (\mathrm{St}\otimes\nu^{1/2})\boxtimes\nu^{-1}\right)
 \right]\boxtimes\mathbf1\\
 &\left(\text{resp. }\left[(\chi\circ\det)\otimes
 I_{P_{1,2}}^{\GL_3(F)}\left(
 \nu\boxtimes(\mathrm{St}\otimes\nu^{-1/2})\right)
 \right]\boxtimes\mathbf1\right)
\end{aligned}
\]
of $I_{B\cap M}^{M}(\eta_\chi)$ by $W_1(\chi)$ (resp. $W_0(\chi)$), and then we get two submodules 
\begin{equation}\label{K_i}
  K_0(\chi):=I_P^{G_E}(W_0(\chi)),\qquad K_1(\chi):=I_P^{G_E}(W_1(\chi))
\end{equation}
of $I_B^{G_E}(\eta_\chi)\simeq I_{P_E}(\bm{\sigma}_\chi,1)$.

\begin{remark}
The indices refer to the simple reflections: for $i=0,1$, denote by 
\[ A_M(s_{\alpha_i},\eta_\chi):I_{B\cap M}^{M}(\eta_\chi)\longrightarrow I_{B\cap M}^{M}(s_{\alpha_i}\eta_\chi),\qquad A(s_{\alpha_i},\eta_\chi):I_{B}^{G_E}(\eta_\chi)\longrightarrow I_{B}^{G_E}(s_{\alpha_i}\eta_\chi)\]
the corresponding (normalized) intertwining operators associated to the simple reflection $s_{\alpha_i}$, then we have
\[
 W_i(\chi)=\ker A_M(s_{\alpha_i},\eta_\chi),\qquad
 K_i(\chi)=\ker A(s_{\alpha_i},\eta_\chi).
\]
We also note that $W_0(\chi)+ W_1(\chi)$ is not a direct sum, so that $K_0(\chi)+ K_1(\chi)$ is not a direct sum either. 
\end{remark}

Now the following description of the kernel of $q_\chi$ is immediate.

\begin{lemma}\label{lem:ce-Langlands-kernel}
The kernel of the Langlands quotient map $q_\chi$ is the submodule
\begin{equation}\label{eq:ce-second-kernel-sum}
K_{P_E}(\bm{\sigma}_{\chi},1) = K_0(\chi)+ K_1(\chi).
\end{equation}
\end{lemma}
\begin{proof}
Based on \eqref{I GL(3) description}, we tensor Lemma~\ref{lem:ce-GL3-quotient} by $\chi\circ\det$ and let the $F^\times$ factor of $M\simeq \GL_3(F)\times F^\times$ act trivially, then we get an exact sequence
\[
 0\longrightarrow W_0(\chi)+W_1(\chi)
 \longrightarrow I_{B\cap M}^{M}(\eta_\chi)
 \longrightarrow\lambda_\chi\longrightarrow0.
\]
Applying the induction functor $I_P^{G_E}(-)$, we get 
\[ 0 \longrightarrow K_0(\chi)+ K_1(\chi) \longrightarrow I_B^{G_E}(\eta_\chi)\simeq 
I_{P_E}(\bm{\sigma}_\chi,1)\longrightarrow \pi_\chi\simeq 
J_{P_E}(\bm{\sigma}_\chi,1)\longrightarrow 0\]
by Proposition~\ref{prop:ce-Langlands}, which gives the claim.
\end{proof}

The main theorem of this section is the following.

\begin{theorem}\label{thm:ce-period-two}
We have
\[
 \dim\Hom_{\rG_2(F)}
       \bigl(\pi_\chi,\mathbf1\bigr) = \dim\Hom_{\rG_2(F)}
       \bigl(J_{P_E}(\bm{\sigma}_\chi,1),\mathbf1\bigr)=2.
\]
\end{theorem}
\begin{remark}
  It is an easy exercise to check that the central character of $\pi_\chi$ is trivial if and only if $\chi(-1)=1$. In this case this is also a counterexample for the spherical pair $(\PGSO_8,\rG_2)$.
\end{remark}

Let us briefly explain the idea of the proof, which is quite direct and simple.
\begin{enumerate}
  \item\label{item:ce-standard-period} We first use Mackey filtration to compute $\dim \Hom_{\rG_2(F)}(I_{P_E}(\bm{\sigma}_\chi,1),\mathbf1) =2$.
  \item\label{item:ce-quotient-period} Then we show that the Langlands quotient map $q_\chi: I_{P_E}(\bm{\sigma}_\chi,1)\longrightarrow J_{P_E}(\bm{\sigma}_\chi,1)$ induces an isomorphism
  \[ \Hom_{\rG_2(F)}(J_{P_E}(\bm{\sigma}_\chi,1),\mathbf1)\simeq \Hom_{\rG_2(F)}(I_{P_E}(\bm{\sigma}_\chi,1),\mathbf1).\]
\end{enumerate}
Step~(\ref{item:ce-standard-period}) is similar to the computation in \S\ref{sec:g2-distinction}; the difference is that in the current case the contribution comes from the open orbit. 
For step~(\ref{item:ce-quotient-period}), it suffices to show that
$$\Hom_{\rG_2(F)}(K_{P_E}(\bm{\sigma}_\chi,1),\mathbf1)=0.$$
Since $K_{P_E}(\bm{\sigma}_\chi,1)=K_0(\chi)+K_1(\chi)$, it in turn suffices to prove
$\Hom_{\rG_2(F)}(K_i(\chi),\mathbf1)=0$ for $i=0,1$.

\subsection{Computation of the multiplicity}
\label{subsec:multiplicity-computation}
Recall that we have listed a set of representatives $\{g_i\}_{i=1}^5$ for $P_E\backslash G_E/\rG_2(F)$ in Proposition~\ref{prop:Jiang-five-orbits}, and denote by
\[ S_i:= \rG_2(F)\cap (g_i^{-1}P_E g_i)\]
the stabilizer in $\rG_2(F)$ of the point $P_E g_i$ on flag variety $P_E\backslash G_E$. This stabilizer admits a Levi decomposition $S_i = L_i \ltimes R_i$, where $R_i$ is the unipotent radical and $L_i$ is the Levi contained in $g_i^{-1}M_E g_i$. Let $\bm{\sigma}\in \Irr(M_E)$ and $s>0$, with $I_{P_E}(\bm{\sigma},s) = I_{P_E}^{G_E}(\bm{\sigma}\otimes |\det|^s)$ as before. The subquotient $C_i = C_i(\bm{\sigma},s)$ in the Mackey filtration of $I_{P_E}(\bm{\sigma},s)|_{\rG_2(F)}$ is given by 
\[ C_i(\bm{\sigma},s) = \mathrm{ind}_{S_i}^{\rG_2(F)}(\tau_{i,s}),\]
where the representation $\tau_{i,s}$ of $S_i$ is defined in \eqref{eq:tau_i,s} by
$$\iota_i=\operatorname{pr}_{M_E}\circ\operatorname{Ad}(g_i):S_i\rightarrow P_E\cap (g_i \rG_2(F)g_i^{-1})\subset P_E\twoheadrightarrow M_E$$
and 
$$\tau_{i,s}(h) = |\det(\iota_i(h))|^{s+5/2}\bm{\sigma}(\iota_i(h)),\qquad h\in S_i.$$

For a constituent $\bm{\sigma}$ of a unitary principal series and $s\in\RR\setminus\{1\}$, Corollary~\ref{cor:unitary-principal-series-reduction} identifies the period with the closed-orbit contribution $\Hom_{\GL_2^{\Delta}(F)}(\bm{\sigma},|\det|^{1/2-s})$. Now we consider the case $s=1$, and eventually only the open orbit contributes. For this we first record the following fact.

\begin{lemma}
  For $\bm{\sigma}\in \Irr(M_E)$, we have
  \begin{equation}\label{eq:ce-second-orbit-Ext}
 \operatorname{Ext}_{\rG_2(F)}^j(C_i(\bm{\sigma},1),\mathbf1)
 \simeq\operatorname{Ext}_{L_i}^j
 \bigl(\bm{\sigma}_{N_i},\Delta_{i,1}\bigr),
 \qquad 1\leq i\leq 5,\quad j\ge0.
\end{equation}
[See Proposition~\ref{prop:orbitwise-period-spaces} for the definition of $\Delta_{i,1}$.]
\end{lemma}
\begin{proof}
  When $j=0$ this is exactly Proposition~\ref{prop:orbitwise-period-spaces}. The case of higher Ext is the (derived) Shapiro lemma, see Proposition~4.4 in \cite{hong-sun}.
\end{proof}

In the rest of the section we write $\nu=|\cdot|_F$. For $2\leq i\leq 4$, we recall that $L_i\simeq \GL_2(F)$ and $\iota_i(L_i^{\der})=\SL_{2,\alpha_{i-1}}(F)$ is the root $\SL_2$ for $\alpha_{i-1}$ (since we label the outer roots by $1,2,3$).

\begin{proposition}\label{prop:ce-open-orbit-reduction}
Suppose $\bm{\sigma}\in\Irr(M_E)$ is unitarizable and satisfies the following condition:
\begin{equation}\label{eq:ce-root-conditions}
 \Hom_{\SL_{2,\alpha_i}(F)}(\bm{\sigma},\mathbf1)
 =\Hom_{\SL_{2,\alpha_i}(F)}
       (\bm{\sigma},\mathrm{St}_{2})=0,
 \qquad 1\leq i\leq3.
\end{equation}
Then we have
\begin{equation}\label{eq:ce-second-Ext-vanishing}
 \operatorname{Ext}_{\rG_2(F)}^j
 \bigl(C_i(\bm{\sigma},1),\mathbf1\bigr)=0,
 \qquad 2\leq i\leq5,\quad j\geq0,
\end{equation}
and restriction to the open orbit induces natural isomorphisms
\begin{equation}\label{eq:ce-second-open-reduction}
 \Hom_{\rG_2(F)}\bigl(I_{P_E}(\bm{\sigma},1),\mathbf1\bigr)
 \simeq\Hom_{\rG_2(F)}\bigl(C_1(\bm{\sigma},1),\mathbf1\bigr)
 \simeq\Hom_{L_1}
       \bigl(\bm{\sigma}_{N_1},|d_1|^{3/2}\bigr).
\end{equation}
\end{proposition}
\begin{proof}
For the closed orbit $i=5$, recall that the representative is $g_5=1$ and $L_5 = M_E\cap \rG_2(F)=\GL_2^{\Delta}(F)$ under our fixed isomorphism $M_E\simeq (\GL_2^3)^{\det}(F)$. By the computation in Proposition~\ref{prop:orbitwise-period-spaces}, we have $\Delta_{5,1}=|\det|^{-1/2}$ as a representation of $L_5\subset M_E$. Now the center $\Delta F^\times$ of $L_5$ acts on $\Delta_{5,1}$
by $|a|^{-1}$, but acts on $\bm{\sigma}$ via a unitary character by our assumption, hence $$\operatorname{Ext}_{\rG_2(F)}^j
 \bigl(C_5(\bm{\sigma},1),\mathbf1\bigr)=0,\qquad j\geq 0.$$

 For $2\leq i\leq4$, choose $\sigma_j \in \Irr(\GL_2(F))$ such that $\bm{\Sigma}=(\sigma_1\boxtimes\sigma_2\boxtimes\sigma_3)|_{M_E}$ contains $\bm\sigma$ as a direct summand. The derived subgroup of $\iota_i(L_i)\simeq \GL_2(F)$ is $\iota_i(L_i^{\der})= \SL_{2,\alpha_{i-1}}(F)$, while  $N_i = \iota_i(R_i)$ is a one dimensional unipotent subgroup lying in the product of the other two $\SL_2$ factors in $M_E$. Hence $\iota_i(L_i^{\der})$ commutes with $N_i$ and acts on $\sigma_j$ trivially for $j\neq i-1$. Thus $\bm\sigma_{N_i}|_{L_i}$ is a direct summand of
\[
 X_i:=\bm{\Sigma}_{N_i}|_{L_i}\simeq\sigma_{i-1}\otimes(V_i\circ\det)
\]
for some smooth $F^\times$-module $V_i$. By \eqref{eq:ce-root-conditions}, $\sigma_{i-1}$ is either cuspidal or an irreducible principal series.
\begin{itemize}
\item If $\sigma_{i-1}$ is cuspidal, $X_i$ has no constituent in the Bernstein block of $\Delta_{i,1}=|\det|^{1/2}$.
\item If $\sigma_{i-1}=\mu_1\times\mu_2$, the second adjointness (derived version) gives
\[
 \operatorname{Ext}_{L_i}^j(X_i,\Delta_{i,1})
 \simeq \operatorname{Ext}_{T_2}^j\!\left(
 (\mu_1\boxtimes\mu_2)\otimes(V_i\circ\det),\,\nu\boxtimes\mathbf1\right),
\]
where $T_2$ (resp. $\overline{B}_2$) is the diagonal torus (resp. lower triangular Borel) of $\GL_2(F)$ and $\nu\boxtimes\mathbf1=r_{\overline B_2}(\Delta_{i,1})$. Now $\diag(a,a^{-1})$ acts on the two modules by $\mu_1\mu_2^{-1}(a)$ and $\nu(a)$, which are distinct by irreducibility of $\mu_1\times \mu_2$.
\end{itemize}
We thus get $\operatorname{Ext}_{L_i}^j(X_i,\Delta_{i,1})=0$ for $2\leq i\leq 4$, $j\geq0$, so that $\operatorname{Ext}_{L_i}^j(\bm{\sigma}_{N_i},\Delta_{i,1})=0$ and $$\operatorname{Ext}_{\rG_2(F)}^j
 \bigl(C_i(\bm{\sigma},1),\mathbf1\bigr)=0,\qquad 2\leq i\leq 4,~j\geq 0.$$

Finally, the first isomorphism of \eqref{eq:ce-second-open-reduction} follows immediately from the vanishing \eqref{eq:ce-second-Ext-vanishing} and the Mackey filtration (the exact sequences \eqref{eq:first-five-orbit-sequence}\eqref{eq:second-five-orbit-sequence}); the last isomorphism of \eqref{eq:ce-second-open-reduction} is Proposition~\ref{prop:orbitwise-period-spaces}.
\end{proof}

We now choose the unitary principal series for which the open-orbit space in \eqref{eq:ce-second-open-reduction} has dimension two.
Let $\chi:F^\times\longrightarrow\CC^1$ be a unitary character with $\chi^2\ne\mathbf1$, and $\bm{\sigma}_{\chi}\in \Irr(M_E)$ as defined in \eqref{eq:ce-Heisenberg-coefficient}. We then have the following corollary, which is the key computation for the final multiplicity two.

\begin{corollary}\label{cor:ce-open-orbit-two}
We have
\[
 \dim\Hom_{\rG_2(F)}\bigl(C_1(\bm{\sigma}_\chi,1),\mathbf1\bigr)
 =\dim\Hom_{L_1}
       \bigl((\bm{\sigma}_\chi)_{N_1},|d_1|^{3/2}\bigr)=2,
\]
and consequently,
\begin{equation}\label{eq:ce-second-standard-period}
 \dim\Hom_{\rG_2(F)}
       \bigl(I_{P_E}(\bm{\sigma}_\chi,1),\mathbf1\bigr)=2.
\end{equation}
\end{corollary}
\begin{proof}
The first equality follows from Proposition~\ref{prop:orbitwise-period-spaces} and explicit computation in \cite{jiang-g2-periods}, though the detail is a little technical.

Recall that the representative for $i=1$ is $g_1 = (02)u_{-1}$, where $(02)$ is any representative of $s_{\alpha_0}s_{\alpha_2}$ and $u_{-1}$ is any nontrivial element in the root subgroup of $-\alpha_1$ (see Proposition~\ref{prop:Jiang-five-orbits}). Let $\alpha$ and $\beta$ be the long and short simple roots of
$\rG_2$, respectively. Let us denote by $T_{\rG_2}:=T_M\cap \rG_2(F)$, which is a maximal torus of $\rG_2(F)$, then we have $\alpha_0|_{T_{\rG_2}}=\alpha$ and $\alpha_1 |_{T_{\rG_2}}=\beta$. The key point of Jiang's computation in (2.2) and Lemma~2.1 of \cite{jiang-g2-periods} is: if we suitably normalize the choice of $(02)$ and $u_{-1}$, then we would get the following:
\begin{enumerate}
  \item the Lie algebra of the unipotent radical $R_1$ is given by
  \[ \operatorname{Lie}R_1
 ={}FX_\alpha\oplus FX_{\alpha+3\beta}
       \oplus FX_{2\alpha+3\beta}\oplus F(X_{\alpha+\beta}+X_{\alpha+2\beta}),\]
   and the Levi factor is given by
  \[
   L_1=\{\beta_0^\vee(a)\mid a\in F^\times\}.
  \]
  Here the $\beta_0^\vee$ is the coroot corresponding to the highest root $\beta_0$. In particular, $\alpha(\beta_0^\vee(a))=a$ and $\beta(\beta_0^\vee(a))=1$.
  \item the map $\operatorname{pr}_{M_E}\circ\Ad(g_1):R_1\longrightarrow M_E$
  has kernel $U_{2\alpha+3\beta}$ and image
  \[
   N_1=U_{\alpha_1}\times U_{\alpha_2}\times U_{\alpha_3},
  \]
  the upper maximal unipotent subgroup of $M_E$.
\end{enumerate}

Suppose we normalize our choice of $(02)$ and $u_{-1}$ such that the above results hold, and put $w=s_{\alpha_0}s_{\alpha_2}$. Since $\alpha_1|_{T_{\rG_2}}=\beta$ and
$\beta(\beta_0^\vee(a))=1$, the element $\beta_0^\vee(a)$
commutes with $u_{-1}$ and hence
\[
 \iota_1(\beta_0^\vee(a))=(w\beta_0)^\vee(a),\qquad a\in F^\times.
\]
In our coordinates,
$\beta_0=\varepsilon_1+\varepsilon_2$ and
$w\beta_0=\varepsilon_1+\varepsilon_3$, so
$\langle\omega_i,(w\beta_0)^\vee\rangle=1$ for $0\leq i\leq3$.
Then our choice of coordinates \eqref{coordinate of t}--\eqref{fundamental weights} gives
\begin{equation}\label{iota 1 coordinates}
 \iota_1(\beta_0^\vee(a))=t(a,a,a,a)
 =\bigl(\diag(a,1),\diag(a,1),\diag(a,1)\bigr)\in M_E.
\end{equation}
Thus $d_1(\beta_0^\vee(a))=a$, and $\delta_{N_1}(\beta_0^\vee(a))=|a|^3$.

After explicating the embedding of $L_1$ into $M_E$ as above, we can now easily compute the dimension of our Hom space. Since $\bm{\sigma}_{\chi}$ is the irreducible restriction of the unitary principal series 
\[ \bm{\sigma}_{\chi}^{\#} = (\chi^{-2} \times \mathbf1)\boxtimes (\chi \times \mathbf1)\boxtimes (\chi \times \mathbf1)\in \Irr(\GL_2^3(F)),\]
the normalized Jacquet module $r_{N_1}(\bm{\sigma}_\chi^{\#})$ is the direct sum of the eight characters
\[ r_{N_1}(\bm{\sigma}_\chi^{\#}) =\delta_{N_1}^{-1/2} (\bm{\sigma}_\chi^{\#})_{N_1} = \bigoplus_{w\in (\ZZ/2)^3} w\left[(\chi^{-2} \boxtimes \mathbf1)\boxtimes (\chi \boxtimes \mathbf1)\boxtimes (\chi \boxtimes \mathbf1)\right], \]
where the action of $w\in (\ZZ/2)^3$ is the obvious one on the three $\GL_2$ factors. Then restriction to $L_1$ gives a direct sum of eight characters
\[
 (\bm{\sigma}_\chi)_{N_1}|_{L_1}
 \simeq\nu^{3/2}\cdot 
 (\chi^{-2}\oplus\mathbf1)\otimes
 (\chi\oplus\mathbf1)\otimes(\chi\oplus\mathbf1).
\]
Among the eight tensor characters, the target $|d_1|^{3/2}=\nu^{3/2}$ occurs precisely for the choices $(\mathbf1,\mathbf1,\mathbf1)$ and $(\chi^{-2},\chi,\chi)$ since $\chi^2\ne\mathbf1$. We thus get 
\[\dim\Hom_{L_1}
       \bigl((\bm{\sigma}_\chi)_{N_1},|d_1|^{3/2}\bigr)=2.\]
Now $\bm{\sigma}_{\chi}\in \Irr(M_E)$ obviously satisfies the condition \eqref{eq:ce-root-conditions}, thus \eqref{eq:ce-second-standard-period} follows from Proposition~\ref{prop:ce-open-orbit-reduction}.
\end{proof}

Now we can complete the proof of Theorem~\ref{thm:ce-period-two}.

\begin{proof}[Proof of Theorem~\ref{thm:ce-period-two}]
  The exact sequence 
  \[ 0 \longrightarrow K_0(\chi)+K_1(\chi) \longrightarrow I_{P_E}(\bm{\sigma}_\chi,1) \overset{q_\chi}{\longrightarrow} J_{P_E}(\bm{\sigma}_\chi,1)\longrightarrow 0 \]
  obtained in Lemma~\ref{lem:ce-Langlands-kernel} gives an exact sequence
  \[ 0\longrightarrow \Hom_{\rG_2(F)}(J_{P_E}(\bm{\sigma}_\chi,1),\mathbf1)\overset{q_\chi^*}{\longrightarrow} \Hom_{\rG_2(F)}(I_{P_E}(\bm{\sigma}_\chi,1),\mathbf1) \longrightarrow \Hom_{\rG_2(F)}(K_0(\chi)+K_1(\chi),\mathbf1) \]
By Corollary~\ref{cor:ce-open-orbit-two}, it suffices to show that
\[
 \Hom_{\rG_2(F)}(K_i(\chi),\mathbf1)=0,\qquad i=0,1.
\]
Indeed, $K_0(\chi)\oplus K_1(\chi)$ surjects onto
$K_0(\chi)+K_1(\chi)$.

In our coordinates \eqref{coordinate of t},
$\eta_\chi$ has outer ratios $(\nu,\chi \nu^{-1},\chi \nu^{-1})$ and residual
determinant character $\nu$. The definition \eqref{K_i} of $K_1(\chi)$ and the inclusion $\mathrm{St}_2\otimes\nu^{1/2}\subset\nu\times\mathbf1$ then give an isomorphism
\begin{equation}\label{eq:ce-second-Steinberg-generator}
 K_1(\chi)\simeq I_{P_E}^{G_E}(\bm{\rho}_{\chi}\otimes|\det|^{3/2}),\qquad 
 \bm{\rho}_{\chi}:=
 [\,\mathrm{St}_2\boxtimes(\chi \nu^{-1}\times\mathbf1)
             \boxtimes(\chi \nu^{-1}\times\mathbf1)\,]|_{M_E}.
\end{equation}
We compute the contributions of the five Mackey subquotients of
$K_1(\chi)|_{\rG_2(F)}$.
\begin{itemize}
\item For the open orbit, the same computation as that for $(\bm{\sigma}_{\chi})_{N_1}|_{L_1}$ shows that $(\bm{\rho}_{\chi})_{N_1}|_{L_1}$ is the restriction of 
\[
 \delta_{N_1}^{1/2}\otimes
 \left[(\nu^{1/2}\boxtimes\nu^{-1/2})\boxtimes
 \bigoplus_{w\in(\ZZ/2)^2}
 w\left[(\chi\nu^{-1}\boxtimes\mathbf1)
       \boxtimes(\chi\nu^{-1}\boxtimes\mathbf1)\right]\right]
\]
as a representation of $T_M^{\#}\simeq (F^\times)^6\subset \GL_2^3(F)$ to $L_1$ (embedded via \eqref{iota 1 coordinates}), so that 
\[
 (\bm{\rho}_{\chi})_{N_1}|_{L_1}\simeq \nu \otimes(\chi \nu^{-1/2}\oplus \nu^{1/2})\otimes(\chi \nu^{-1/2}\oplus \nu^{1/2})\simeq \chi^2 \oplus \chi\nu \oplus \chi \nu \oplus \nu^2. 
\]
By the computation in the previous proof, $|d_1|=\nu$ as a character on $L_1\simeq F^\times$, hence Proposition~\ref{prop:orbitwise-period-spaces} gives
\[ \Hom_{\rG_2(F)}(C_1(\bm{\rho}_\chi,3/2),\mathbf1)\simeq \Hom_{L_1}((\bm{\rho}_{\chi})_{N_1},|d_1|^{5/2-3/2})=\Hom_{L_1}((\bm{\rho}_{\chi})_{N_1},\nu) = 0. \]
\item All three $\GL_2$ factors defining $\bm{\rho}_\chi$ are irreducible
and infinite dimensional: $\chi\nu^{-1}\ne\nu^{\pm1}$ since
$\chi$ is unitary and $\chi^2\ne\mathbf1$. Thus
\[ \Hom_{\rG_2(F)}(C_i(\bm{\rho}_\chi,3/2),\mathbf1)=0,\qquad 2\leq i\leq 4\]
by Corollary~\ref{lem:middle-orbit-vanishing}.
\item For the closed orbit, the character $\Delta_{5,3/2} = |\det|^{-1}$ of $\GL_2^\Delta(F)$ has value $|a|^{-2}$ on $aI_2$, while $aI_2$ acts on $\bm{\rho}_{\chi}$ by $\chi(a)^2|a|^{-2}$, hence Proposition~\ref{prop:orbitwise-period-spaces} gives
\[ \Hom_{\rG_2(F)}(C_5(\bm{\rho}_\chi,3/2),\mathbf1)\simeq \Hom_{\GL_2^{\Delta}(F)}(\bm{\rho}_{\chi}, |\det|^{-1})=0\]
since $\chi^2\ne\mathbf1$. 
\end{itemize}
The Mackey filtration therefore gives
\[
 \Hom_{\rG_2(F)}(K_1(\chi),\mathbf1)=0.
\]

For $K_0(\chi)$ we can use essentially the same approach to deduce $\Hom_{\rG_2(F)}(K_0(\chi),\mathbf1)=0$, but a more pleasant proof is to show that $K_0(\chi)\simeq K_1(\chi^{-1})$. Let $w_0^{\bM}\in W^{\bM}$ (resp. $w_0\in W$) be the longest element in $W^{\bM}$ (resp. in $W$), and put $w_{\bP}:=w_0 w_0^{\bM}\in W$. Then by direct computation we have 
\[
 w_{\bP}\alpha_0=\alpha_1,\qquad
 w_{\bP}\alpha_1=\alpha_0,\qquad
 w_{\bP}\eta_{\chi} = \eta_{\chi^{-1}}.
 \]
Since $w_{\bP}s_{\alpha_0}=s_{\alpha_1}w_{\bP}$ and 
\[ \mathrm{length}(w_{\bP} s_{\alpha_0}) = \mathrm{length}(s_{\alpha_1}w_{\bP}) =\mathrm{length}(w_{\bP}) + 1,\]
we have an intertwining operator equality (in the sense of meromorphic continuation)
\[
 A(s_{\alpha_1},w_{\bP}\eta_\chi)A(w_{\bP},\eta_\chi)
   =A(w_{\bP},s_{\alpha_0}\eta_\chi)A(s_{\alpha_0},\eta_\chi).
\]
For either $\lambda=\eta_\chi$ or $\lambda=s_{\alpha_0}\eta_\chi$ and $\alpha$ in 
\[
 \{\alpha\in\Phi^+(\bG_E,\bT_M)\mid w_{\bP}\alpha<0\}
 =\Phi^+(\bG_E,\bT_M)\setminus\Phi^+(\bM,\bT_M),
\]
by direct computation the characters $\lambda\circ\alpha^\vee$  are
\[
 \chi^2\nu,\quad\chi^2,\quad\chi^2\nu^{-1},\quad
 \chi\nu\ \text{twice},\quad\chi\ \text{twice},\quad
 \chi\nu^{-1}\ \text{twice}.
\]
None of these is $\nu^{\pm1}$, so that the intertwining operators $A(w_{\bP},\eta_\chi),A(w_{\bP},s_{\alpha_0}\eta_\chi)$ are isomorphisms.

The kernel of $A(s_{\alpha_1},w_{\bP}\eta_\chi)$ (resp. $A(s_{\alpha_0},\eta_\chi)$) is $K_1(\chi^{-1})$ (resp. $K_0(\chi)$) by the remark following \eqref{K_i}, hence an isomorphism
\[
 K_0(\chi)\xrightarrow{\ \sim\ }K_1(\chi^{-1}).
\] 
Since $\chi^{-1}$ satisfies the same condition as that of $\chi$, the previous result for $K_1(\chi)$ then gives us $\Hom_{\rG_2(F)}(K_0(\chi),\mathbf1)=0$. This completes the proof.
\end{proof}

We then have two natural questions for the model $(\Spin_8, \rG_2)$:
\begin{enumerate}
  \item What happens over a finite field?
  \item Can we obtain a bound for $\dim \Hom_{\rG_2}(\pi,\mathbf{1})$ over either a finite field or a $p$-adic field?
\end{enumerate}
For finite fields (of characteristic $>3$), we note that the multiplicity one for $(\Spin_8,\rG_2)$ was a conjecture of D. Prasad and Loke \cite[Conjecture~1.2.2(i)]{loke-g2-invariants}. Although over a finite field there is no precise analogue of the notion ``Langlands quotient", the definition of $\pi_{\chi} = I_{P}^{G_E}(\lambda_\chi)$ works equally well. We can also verify its irreducibility (at least when characteristic $>3$) and prove $\dim \Hom_{\rG_2}(\pi_{\chi},\mathbf{1}) =2$, which will give a counterexample over finite fields. These problems will be discussed together in a subsequent paper.


\begin{thebibliography}{KMRT98}

\bibitem[AG19]{alsaody-gille}
S.~Alsaody and P.~Gille.
\newblock Isotopes of octonion algebras, {${\bf{G}}_2$}-torsors and triality.
\newblock {\em Adv. Math.}, 343:864--909, 2019.

\bibitem[Ban02]{ban-aubert-r-groups}
Dubravka Ban.
\newblock The {Aubert} involution and {$R$}-groups.
\newblock {\em Ann. Sci. \'Ecole Norm. Sup. (4)}, 35(5):673--693, 2002.

\bibitem[BD08]{blanc-delorme}
Philippe Blanc and Patrick Delorme.
\newblock Vecteurs distributions {$H$}-invariants de repr\'esentations
  induites, pour un espace sym\'etrique r\'eductif {$p$}-adique {$G/H$}.
\newblock {\em Ann. Inst. Fourier (Grenoble)}, 58(1):213--261, 2008.

\bibitem[BGS24]{bakic-gan-savin-similitude}
Petar Baki\'c, Wee~Teck Gan, and Gordan Savin.
\newblock Similitude exceptional theta correspondences.
\newblock {\em Rad Hrvat. Akad. Znan. Umjet. Mat. Znan.}, 28(558):193--222,
  2024.

\bibitem[Gan25]{gan-ihes}
Wee~Teck Gan.
\newblock Explicit constructions of automorphic forms: theta correspondence and
  automorphic descent.
\newblock In {\em The {L}anglands program. {III}. {P}eriods, {$L$}-functions,
  and the relative trace formula}, volume 112.3 of {\em Proc. Sympos. Pure
  Math.}, pages 139--200. Amer. Math. Soc., Providence, RI, [2025] \copyright
  2025.

\bibitem[GG06]{gan-gurevich-amj}
Wee~Teck Gan and Nadya Gurevich.
\newblock Nontempered {A}-packets of {$G_2$}: liftings from {$\widetilde{\rm
  SL}_2$}.
\newblock {\em Amer. J. Math.}, 128(5):1105--1185, 2006.

\bibitem[GG14]{gan-gomez}
Wee~Teck Gan and Raul Gomez.
\newblock A conjecture of {S}akellaridis-{V}enkatesh on the unitary spectrum of
  spherical varieties.
\newblock In {\em Symmetry: representation theory and its applications}, volume
  257 of {\em Progr. Math.}, pages 185--226. Birkh\"auser/Springer, New York,
  2014.

\bibitem[GS22]{gan-savin-triality}
Wee~Teck Gan and Gordan Savin.
\newblock Twisted composition algebras and {A}rthur packets for triality {$\rm
  Spin(8)$}.
\newblock {\em Pure Appl. Math. Q.}, 18(5):1951--2130, 2022.

\bibitem[GS23]{gan-savin-howe}
Wee~Teck Gan and Gordan Savin.
\newblock Howe duality and dichotomy for exceptional theta correspondences.
\newblock {\em Invent. Math.}, 232(1):1--78, 2023.

\bibitem[HS17]{hong-sun}
Jiuzu Hong and Binyong Sun.
\newblock Generalized semi-invariant distributions on {$p$}-adic spaces.
\newblock {\em Math. Ann.}, 367(3-4):1727--1776, 2017.

\bibitem[Jia98]{jiang-g2-periods}
Dihua Jiang.
\newblock {$G_2$}-periods and residual representations.
\newblock {\em J. Reine Angew. Math.}, 497:17--46, 1998.

\bibitem[Key82]{keys-principal-series}
Charles~David Keys.
\newblock On the decomposition of reducible principal series representations of
  {$p$}-adic {Chevalley} groups.
\newblock {\em Pacific J. Math.}, 101(2):351--388, 1982.

\bibitem[KMRT98]{knus}
Max-Albert Knus, Alexander Merkurjev, Markus Rost, and Jean-Pierre Tignol.
\newblock {\em The book of involutions}, volume~44 of {\em American
  Mathematical Society Colloquium Publications}.
\newblock American Mathematical Society, Providence, RI, 1998.
\newblock With a preface in French by J.\ Tits.

\bibitem[KS17]{knop-schalke}
Friedrich Knop and Barbara Schalke.
\newblock The dual group of a spherical variety.
\newblock {\em Trans. Moscow Math. Soc.}, 78:187--216, 2017.

\bibitem[KS25]{karasiewicz-savin}
Edmund Karasiewicz and Gordan Savin.
\newblock The dual pair {${\rm Aut}(C)\times F_4$} ({$p$}-adic case).
\newblock {\em Forum Math. Sigma}, 13:Paper No. e174, 32 pp., 2025.

\bibitem[Lab99]{labesse-unramified-quotients}
Jean-Pierre Labesse.
\newblock {\em Cohomologie, stabilisation et changement de base}.
\newblock Number 257 in Ast\'erisque. Soci\'et\'e Math\'ematique de France,
  Paris, 1999.
\newblock With appendices by Laurent Clozel and Jean-Pierre Labesse, and by
  Lawrence Breen.

\bibitem[LM02]{landsberg-manivel}
J.~M. Landsberg and L.~Manivel.
\newblock Triality, exceptional {L}ie algebras and {D}eligne dimension
  formulas.
\newblock {\em Adv. Math.}, 171(1):59--85, 2002.

\bibitem[Lok04]{loke}
Hung~Yean Loke.
\newblock Exceptional {L}ie algebras with {$S_4$} structures over {$\Bbb Z$}.
\newblock {\em Int. Math. Res. Not.}, (63):3391--3408, 2004.

\bibitem[Lok09]{loke-g2-invariants}
Hung~Yean Loke.
\newblock On {$G_2(\mathbb{F}_q)$}-invariants of representations of
  {$D_4(\mathbb{F}_q)$}.
\newblock {\em Journal of Algebra}, 321(1):1--17, 2009.

\bibitem[MS97]{magaard-savin}
K.~Magaard and G.~Savin.
\newblock Exceptional {$\Theta$}-correspondences. {I}.
\newblock {\em Compositio Math.}, 107(1):89--123, 1997.

\bibitem[Pol24]{pollack}
Aaron Pollack.
\newblock Modular forms on exceptional groups.
\newblock In {\em Automorphic forms beyond {$\rm GL_2$}}, volume 279 of {\em
  Math. Surveys Monogr.}, pages 113--146. Amer. Math. Soc., Providence, RI,
  [2024] \copyright 2024.

\bibitem[Ren10]{renard}
David Renard.
\newblock {\em Repr\'esentations des groupes r\'eductifs {$p$}-adiques},
  volume~17 of {\em Cours Sp\'ecialis\'es [Specialized Courses]}.
\newblock Soci\'et\'e{} Math\'ematique de France, Paris, 2010.

\bibitem[Rum97]{rumelhart}
Karl~E. Rumelhart.
\newblock Minimal representations of exceptional {$p$}-adic groups.
\newblock {\em Represent. Theory}, 1:133--181, 1997.

\bibitem[SV17]{sakellaridis-venkatesh}
Yiannis Sakellaridis and Akshay Venkatesh.
\newblock {\em Periods and harmonic analysis on spherical varieties}, volume
  396 of {\em Ast\'erisque}.
\newblock Soci\'et\'e{} Math\'ematique de France, Paris, 2017.

\bibitem[Tad92]{tadic}
Marko Tadi\'c.
\newblock Notes on representations of non-{A}rchimedean {${\rm SL}(n)$}.
\newblock {\em Pacific J. Math.}, 152(2):375--396, 1992.

\bibitem[Wan26]{wang}
Yiyang Wang.
\newblock A variation on local trilinear form, 2026.
\newblock arxiv:2610.21920.

\bibitem[Wei06]{weissman-d4}
Martin~H. Weissman.
\newblock {$D_4$} modular forms.
\newblock {\em Amer. J. Math.}, 128(4):849--898, 2006.

\end{thebibliography}
\end{document}